\documentclass[reqno]{amsart}
\usepackage{amsthm, amssymb, amsfonts}
\usepackage{lmodern}
\usepackage{color}
\usepackage{hyperref}
\usepackage[T5]{fontenc}
\usepackage{amscd,amssymb}
\usepackage[v2,cmtip]{xy}
\usepackage{mathrsfs}
\theoremstyle{plain}
\newtheorem{thm}{Theorem}[section]
\newtheorem{prop}[thm]{Proposition}
\newtheorem{lem}[thm]{Lemma}

\theoremstyle{definition}
\newtheorem{defn}[thm]{Definition}

\newtheorem{nota}[thm]{Notation}

\theoremstyle{plain}

\theoremstyle{definition}

\allowdisplaybreaks

\begin{document} 
\title[A monomial basis for the polynomial algebra]
{A monomial basis for the polynomial algebra\\ of five variables in a generic degree}

\author[N. K. Tin, T. N. D. Thanh]{Nguyen Khac Tin$^{\dag},$ Tran Nhat Duy Thanh$^{\dag\dag}$} \

\address{ $ \dag$ Faculty of Applied Sciences,} \

\medskip
\address{ Ho Chi Minh City University of Technology and Engineering (HCM-UTE), Vietnam.} \

\medskip

\email{tinnk@hcmute.edu.vn}

\medskip
\address{ $ \dag\dag$ Faculty of Mathematics and Computer Science,} \

\address{University of Science, Ho Chi Minh City, Vietnam.} \

\medskip
\address{ $ \dag\dag$ Vietnam National University Ho Chi Minh City, Vietnam. } \

\medskip
\email{trannhatduythanh@gmail.com}

\maketitle



\bigskip
\begin{abstract}
Denote by $P_k = \mathbb F_2[x_1,x_2,\ldots ,x_k]$ the graded polynomial algebra over the prime field of two elements, $\mathbb F_2$, with the degree of each generator $x_i$ being 1. We study the \textit{Peterson hit problem} of finding a minimal set of generators for $P_k$ as a module over the mod-$2$ Steenrod algebra, $\mathcal{A}.$ In this paper, we explicitly determine an admissible basis for $P_5$ in the case of the generic degree $n = 2^{d+2} + 2^{d+1} +2^d - 3$ for all $d \geqslant 4$.
\end{abstract}
\maketitle

\section{Introduction and statement of main results}\label{s1} 

Let $V_k$ be an elementary abelian 2-group of rank $k$ and let $BV_k$ be the classifying space of $V_k$. Then, 
$$P_k:= H^*(BV_k) \cong \mathbb F_2[x_1,x_2,\ldots ,x_k],$$ a polynomial algebra in  $k$ generators $x_1, x_2, \ldots , x_k$, each of degree 1. Here the cohomology is taken with coefficients in the prime field $\mathbb F_2$ of two elements. The algebra $P_k$ is a module over the mod-2 Steenrod algebra, $\mathcal A$.  The action of $\mathcal A$ on $P_k$ is determined by the elementary properties of the Steenrod squares $Sq^i$ and subject to the Cartan formula (see Steenrod and Epstein~\cite{st}).

An element $g$ in $P_k$ is called {\it hit} if it belongs to  $\mathcal{A}^+P_k$, where $\mathcal{A}^+$ is the augmentation ideal of $\mathcal A$. That means $g$ can be written as a finite sum $g = \sum_{u\geqslant 0}Sq^{2^u}(g_u)$ for suitable polynomials $g_u \in P_k$.  

We study the {\it Peterson hit problem} of determining a minimal set of generators for the polynomial algebra $P_k$ as a module over the Steenrod algebra. In other words, we want to determine a basis of the $\mathbb F_2$-vector space 
$$QP_k := P_k/\mathcal A^+P_k = \mathbb F_2 \otimes_{\mathcal A} P_k.$$ 

This problem was first studied by Peterson~\cite{pe}, Wood~\cite{wo}, Singer~\cite {si1}, and Priddy~\cite{pr}, who showed its relation to several classical problems in Algebraic Topology. Then, this problem  was investigated by Carlisle-Wood~\cite{cw}, Crabb-Hubbuck~\cite{ch}, Janfada-Wood~\cite{jw1}, Kameko~\cite{ka}, Mothebe \cite{mo}, Nam~\cite{na}, Repka-Selick~\cite{res}, Silverman~\cite{sl,sl2}, Silverman-Singer~\cite{ss}, Singer~\cite{si2},  Sum \cite{su1,su2}, Turgay \cite{tu14}, Walker and Wood~\cite{wa3}, Wood~\cite{wo2}, the present author \cite{Tij,tin21,tin22} and others. 

The hit problem was explicitly determined by 
Peterson~\cite{pe} for $k=1, 2,$ by Kameko~\cite{ka} for $k=3$ and  by Sum \cite{su2} for $k = 4$.  
Recently, the hit problem and its applications to representations of general linear groups have been presented in the monographs of Walker and Wood \cite{wa1,wa2}.

For any nonnegative integer $n$, set $\mu(n) = \min\{m \in \mathbb Z : \alpha (n+m)\leqslant m\}$ where $\alpha (a)$ denotes the number of one in dyadic expansion of a positive integer $a$. 
Denote by $(P_k)_n$ and  $(QP_k)_n$ the subspaces of degree $n$ homogeneous polynomials in the spaces $P_k$ and $QP_k$ respectively. The following is Peterson's conjecture, which was established by Wood.

\begin{thm}[See Wood~\cite{wo}]\label{dlmd1} 
If $\mu(n) > k$, then $(QP_k)_n = 0$.
\end{thm} 

An important tool in the study of the hit problem is Kameko's homomorphism 
$\widetilde{Sq}^0_*: QP_k \to QP_k$. 
This homomorphism is induced by the $\mathbb F_2$-linear map $\phi :P_k\to P_k$ given by
$$\phi (x) = 
\begin{cases}y, &\text{if }x=x_1x_2\ldots x_ky^2,\\  
0, & \text{otherwise,} \end{cases}$$
for any monomial $x \in P_k$. Note that $\phi $ is not an $\mathcal A$-homomorphism. However, 
$\phi Sq^{2t} = Sq^{t}\phi,$ and $\phi Sq^{2t+1} = 0$ for any non-negative integer $t$. 

\begin{thm}[See Kameko~\cite{ka}]\label{dlmd2} 
Let $n$ be a positive integer. If $\mu(n)=k$, then 
$$(\widetilde{Sq}^0_*)_{(k,n)}:= \widetilde{Sq}^0_*: (QP_k)_{n}\longrightarrow (QP_k)_{\frac{n-k}2}$$
is an isomorphism of the $\mathbb F_2$-vector spaces. 
\end{thm}

From Theorems \ref{dlmd1} and \ref{dlmd2}, the hit problem is reduced to the case of degree $n$ such that $\mu(n) < k$. For $\mu(n)=k-1$, the problem was partially studied by Crabb-Hubbuck~\cite{ch}, Nam~\cite{na}, Repka-Selick~\cite{res}, Walker-Wood \cite{wa3} and Sum ~\cite{su1,su2}. Recently, many authors study this problem for the case $k = 5$.

In this paper, we explicitly determine all the admissible monomials (see Section ~\ref{s2}) of $\mbox{\rm Ker}((\widetilde{Sq}^0_*)_{(5,n)})$ in the generic degree $n = 2^{d+2}+2^{d+1} +2^d - 3$ with $d \geqslant 4$. 

\begin{thm}\label{thm1}
For any integer $d \geqslant 4$, there exist exactly $1240$	
admissible monomials of degree $n = 2^{d+2}+2^{d+1} +2^d - 3$ in $\mbox{\rm Ker}((\widetilde{Sq}^0_*)_{(5,n)})$. Consequently 
$$\dim \mbox{\rm Ker}((\widetilde{Sq}^0_*)_{(5,n)}) = 1240.$$
\end{thm}

Following Sum \cite{su2}, we have $\dim (QP_4)_{\frac{n-5}2} = \dim (QP_4)_{10} = 70$ for $d \geqslant 2$ and $\dim (QP_5)_{\frac{n-5}2} = (2^5-1)\dim(QP_4)_{10} = 31 \times 70 = 2170$ for $d \geqslant 5$.
By combining this and Theorem \ref{thm1}, we obtain the following. 

\begin{thm}\label{hqdl2} For any integer $d \geqslant 5$, we have
$$\dim(QP_5)_{2^{d+2}+2^{d+1} +2^d - 3} = 3410.$$
\end{thm}

\medskip
The paper is organized as follows. In Section \ref{s2}, we recall some needed information on the admissible monomials in $P_k$, the criterions of Singer and Silverman on the hit monomials. The detailed proofs of Theorem \ref{thm1} is presented in Sections ~ \ref{s3}. Finally, in Section \ref{sect5} we list the needed admissible monomials of degrees $2^{d+2}+2^{d+1} +2^d - 3$ in $P_5$.
 
\section{Preliminaries}\label{s2}
\setcounter{equation}{0}

In this section, we recall some needed results from Kameko~\cite{ka}, Singer \cite{si2} and Sum \cite{su2,su4} which will be used in the next section.

\medskip
\begin{nota} We denote $\mathbb N_k = \{1,2, \ldots , k\}$ and
\begin{align*}
X_{\mathbb J} = X_{\{j_1,j_2,\ldots , j_s\}} = \prod_{j\in \mathbb N_k\setminus \mathbb J}x_j , \ \ \mathbb J = \{j_1,j_2,\ldots , j_s\}\subset \mathbb N_k,
\end{align*}
In particular, $X_{\mathbb N_k} =1,\
X_\emptyset = x_1x_2\ldots x_k,$ 
$X_j = x_1\ldots \hat x_j \ldots x_k, \ 1 \leqslant j \leqslant k,$ and $X:=X_k \in P_{k-1}.$
	
Let $\alpha_i(a)$ denote the $i$-th coefficient  in dyadic expansion of a non-negative integer $a$. That means
$a= \alpha_0(a)2^0+\alpha_1(a)2^1+\alpha_2(a)2^2+ \ldots ,$ for $ \alpha_i(a) =0$ or 1 with $i\geqslant 0$. 
	
Let $x=x_1^{a_1}x_2^{a_2}\ldots x_k^{a_k} \in P_k$. Denote $\nu_j(x) = a_j, 1 \leqslant j \leqslant k$ and $\nu(x) = \max\{\nu_j(x): 1 \leqslant j \leqslant k\}$.  
Set 
$$\mathbb J_t(x) = \{j \in \mathbb N_k :\alpha_t(\nu_j(x)) =0\},$$
for $t\geqslant 0$. Then, we have
$x = \prod_{t\geqslant 0}X_{\mathbb J_t(x)}^{2^t}.$ 
\end{nota}

\begin{defn} A weight vector $\omega$ is a sequence of non-negative integers $(\omega_1,\omega_2,\ldots $, $\omega_i, \ldots)$ such that $\omega_i = 0$ for $i \gg 0$.
	
For a monomial  $x$ in $P_k$, define two sequences associated with $x$ by
\begin{align*} 
\omega(x)&=(\omega_1(x),\omega_2(x),\ldots , \omega_i(x), \ldots),\\
\sigma(x) &= (\nu_1(x),\nu_2(x),\ldots ,\nu_k(x)),
\end{align*}
where
$\omega_i(x) = \sum_{1\leqslant j \leqslant k} \alpha_{i-1}(\nu_j(x))= \deg X_{\mathbb J_{i-1}(x)},\ i \geqslant 1.$
The sequences $\omega(x)$ and $\sigma(x)$ are respectively called the weight vector and the exponent vector of $x$. 
\end{defn}

The sets of all the weight vectors and the exponent vectors are given the left lexicographical order. 

For any weight vector $\omega = (\omega_1,\omega_2,\ldots)$, we define $\deg \omega = \sum_{i > 0}2^{i-1}\omega_i$ and the length $\ell(\omega) = \max\{i : \omega_i >0\}$. We write $\omega = (\omega_1,\omega_2,\ldots, \omega_r)$ if $\ell(\omega) = r$. Following Sum \cite{su4}, for a weight vector $\eta = (\eta_1,\eta_2, \ldots)$,  we define the concatenation of weight vectors 
\[\omega|\eta = (\omega_1,\ldots,\omega_r,\eta_1,\eta_2,\ldots)\] 
if $\ell(\omega) = r$ and $(a)|^b = (a)|(a)|\ldots|(a)$, ($b$ times of $(a)$'s), where $a,\, b$ are positive integers.  
Denote by   $P_k(\omega)$ the subspace of $P_k$ spanned by monomials $y$ such that
$\deg y = \deg \omega$ and $\omega(y) \leqslant \omega$, and by $P_k^-(\omega)$ the subspace of $P_k(\omega)$ spanned by monomials $y$  such that $\omega(y) < \omega$. 

\begin{defn}\label{dfn2} Let $\omega$ be a weight vector and $f, g$ two polynomials  of the same degree in $P_k$. 
	
i) $f \equiv g$ if and only if $f - g \in \mathcal A^+P_k$. If $f \equiv 0$ then $f$ is called {\it hit}.
	
ii) $f \equiv_{\omega} g$ if and only if $f - g \in \mathcal A^+P_k+P_k^-(\omega)$. 
\end{defn}

Obviously, the relations $\equiv$ and $\equiv_{\omega}$ are equivalence ones. Denote by $QP_k(\omega)$ the quotient of $P_k(\omega)$ by the equivalence relation $\equiv_\omega$. Then, we have 
$$QP_k(\omega)= P_k(\omega)/ ((\mathcal A^+P_k\cap P_k(\omega))+P_k^-(\omega)).$$  

For a  polynomial $f \in  P_k$, we denote by $[f]$ the class in $QP_k$ represented by $f$. If  $\omega$ is a weight vector and $f \in  P_k(\omega)$, then denote by $[f]_\omega$ the class in $QP_k(\omega)$ represented by $f$. Denote by $|S|$ the cardinal of a set $S$.

From Sum \cite{su3}, we have
\begin{equation}\label{ct2.1}
(QP_k)_n \cong \bigoplus_{\deg \omega = n}QP_k(\omega).
\end{equation}

\begin{defn}\label{defn3} 
Let $x, y$ be monomials of the same degree in $P_k$. We say that $x <y$ if and only if one of the following holds:  
	
i) $\omega (x) < \omega(y)$;
	
ii) $\omega (x) = \omega(y)$ and $\sigma(x) < \sigma(y).$
\end{defn}

\begin{defn}
A monomial $x$ in $P_k$ is said to be inadmissible if there exist monomials $y_1,y_2,\ldots, y_t$ such that $y_j<x$ for $j=1,2,\ldots , t$ and $x - \sum_{j=1}^ty_j \in \mathcal A^+P_k.$ 
A monomial $x$ is said to be admissible if it is not inadmissible.
\end{defn} 

Obviously, the set of all the admissible monomials of degree $n$ in $P_k$ is a minimal set of $\mathcal{A}$-generators for $P_k$ in degree $n$. 
\begin{defn} 
A monomial $x$ in $P_k$ is said to be strictly inadmissible if and only if there exist monomials $y_1,y_2,\ldots, y_t$ such that $y_j<x,$ for $j=1,2,\ldots , t$ and $x = \sum_{j=1}^t y_j + \sum_{u=1}^{2^s-1}Sq^u(h_u)$ with $s = \max\{i : \omega_i(x) > 0\}$ and suitable polynomials $h_u \in P_k$.
\end{defn}

It is easy to see that if $x$ is strictly inadmissible, then it is inadmissible.

\begin{thm}[See Kameko \cite{ka}, Sum \cite{su1}]\label{dlcb1}  
Let $x, y, w$ be monomials in $P_k$ such that $\omega_i(x) = 0$ for $i > r>0$, $\omega_s(w) \ne 0$ and $\omega_i(w) = 0$ for $i > s>0$.
	
{\rm i)}  If  $w$ is inadmissible, then  $xw^{2^r}$ is also inadmissible.
	
{\rm ii)}  If $w$ is strictly inadmissible, then $wy^{2^{s}}$ is also strictly inadmissible.
\end{thm} 

Now, we recall a result of Singer \cite{si2} on the hit monomials in $P_k$. 

\begin{defn}\label{spi}  A monomial $z$ in $P_k$   is called a spike if $\nu_j(z)=2^{d_j}-1$ for $d_j$ a non-negative integer and $j=1,2, \ldots , k$. If $z$ is a spike with $d_1>d_2>\ldots >d_{r-1}\geqslant d_r>0$ and $d_j=0$ for $j>r,$ then it is called the minimal spike.
\end{defn}

In \cite{si2}, Singer showed that if $\mu(n) \leqslant k$, then there exists uniquely a minimal spike of degree $n$ in $P_k$. 
The following is a criterion for the hit monomials in $P_k$.

\begin{thm}[See Singer~\cite{si2}]\label{dlsig} Suppose $x \in P_k$ is a monomial of degree $n$, where $\mu(n) \leqslant k$. Let $z$ be the minimal spike of degree $n$. If $\omega(x) < \omega(z)$, then $x$ is hit.
\end{thm}

We need Silverman's criterion for the hit polynomials in $P_k$.
\begin{thm}[{See Silverman~\cite[Theorem 1.2]{sl2}}]\label{dlsil} Let $p$ be a polynomial of the form $fg^{2^m}$ for some homogeneous  polynomials $f$ and $g$. If $\deg f < (2^m - 1)\mu(\deg g)$, then $p$ is hit.
\end{thm}

This result leads to a criterion in terms of minimal spike which is a stronger version of Theorem \ref{dlsig}.

\begin{thm}[{See Walker-Wood~\cite[Theorem 14.1.3]{wa1}}]\label{dlww} Let $x \in P_k$ be a monomial of degree $n$, where $\mu(n)\leqslant k$ and let $z$ be the minimal spike of degree $n$. If there is an index $h$ such that $\sum_{i=1}^{h}2^{i-1}\omega_i(x) < \sum_{i=1}^{h}2^{i-1}\omega_i(z),$ then $x$ is hit.
\end{thm}

We set 
\begin{align*} 
P_k^0 &=\langle\{x=x_1^{a_1}x_2^{a_2}\ldots x_k^{a_k} \ : \ a_1a_2\ldots a_k=0\}\rangle,\\ 
P_k^+ &= \langle\{x=x_1^{a_1}x_2^{a_2}\ldots x_k^{a_k} \ : \ a_1a_2\ldots a_k>0\}\rangle. 
\end{align*}

It is easy to see that $P_k^0$ and $P_k^+$ are the $\mathcal{A}$-submodules of $P_k$. Furthermore, we have the following.

\begin{prop}\label{2.7} We have a direct summand decomposition of the $\mathbb F_2$-vector spaces
$QP_k =QP_k^0 \oplus  QP_k^+.$
Here $QP_k^0 = P_k^0/\mathcal A^+P_k^0$ and  $QP_k^+ = P_k^+/\mathcal A^+P_k^+$.
\end{prop}

For $J= (j_1, j_2, \ldots, j_r) : 1 \leqslant j_1 <\ldots < j_r \leqslant k$, we define a monomorphism $\theta_J: P_r \to P_k$ of $\mathcal A$-algebras by substituting 
\begin{equation}\label{ctbs}
\theta_J(x_t) = x_{j_t} \ \mbox{ for } \ 1 \leqslant t \leqslant r.
\end{equation} 
It is easy to see that, for any weight vector $\omega$ of degree $n$, 
\[Q\theta_J(P_r^+)(\omega) \cong  QP_r^+(\omega)\mbox{ and } (Q\theta_J(P_r^+))_n \cong (QP_r^+)_n\] 
for $1 \leqslant r \leqslant k$, where $Q\theta_J(P_r^+) = \theta_J(P_r^+)/\mathcal A^+\theta_J(P_r^+)$.

For $1 \leqslant i \leqslant k$, define $J_i = (1,\ldots, \hat i,\ldots,k)$.

\begin{prop}[See Mothebe and Uys \cite{mo}]\label{mdmo} Let $i, d$ be positive integers such that $1 \leqslant i \leqslant k$. If $x$ is an admissible monomial in $P_{k-1}$, then so is $x_i^{2^d-1}\theta_{J_i}(x)$.
\end{prop}

\begin{nota} From now on, we denote by $B_{k}(n)$ the set of all admissible monomials of degree $n$  in $P_k$, 
$$B_{k}^0(n) = B_{k}(n)\cap P_k^0,\ B_{k}^+(n) = B_{k}(n)\cap P_k^+.$$ 
For a weight vector $\omega$ of degree $n$, we set $$B_k(\omega) = B_{k}(n)\cap P_k(\omega),\ B_k^+(\omega) = B_{k}^+(n)\cap P_k(\omega).$$
For a subset $S \subset P_k$, we denote $[S] = \{[f] : f \in S\}$. If $S \subset P_k(\omega)$, then we set $[S]_\omega = \{[f]_\omega : f \in S\}$. 
Then, $[B_k(\omega)]_\omega$ and $[B_k^+(\omega)]_\omega$, are respectively the basses of the $\mathbb F_2$-vector spaces $QP_k(\omega)$ and $QP_k^+(\omega) := QP_k(\omega)\cap QP_k^+$.
\end{nota}

\section{Proof of Theorem \ref{thm1}}\label{s3}
\setcounter{equation}{0}

Firstly, we determine the weight vectors of the admissible monomials of degree $2^{d+2} + 2^{d+1} + 2^d - 3$.
\begin{lem}[See Sum \cite{su4}]\label{bdd5} If $x$ be an admissible monomial of degree $2^{d+2} + 2^{d+1} + 2^d - 3$ in $P_5$, then $\omega(x) = (3)|^d|(2)|(1)$.
\end{lem}

We need a lemma for the proof of the proposition.

\begin{lem}\label{bda61}\
	
{\rm i)} The monomial $x_i^{15}\theta_{J_i}(x), \, 1 \leqslant i \leqslant 5,$ is strictly inadmissible for $x$ one of the following:
\begin{align*}
&x_1x_2^{6}x_3^{7}x_4^{8},\ x_1x_2^{7}x_3^{6}x_4^{8},\  x_1x_2^{7}x_3^{10}x_4^{4},\  x_1^{3}x_2^{3}x_3^{4}x_4^{12},\ x_1^{3}x_2^{3}x_3^{12}x_4^{4},\\ &x_1^{3}x_2^{5}x_3^{8}x_4^{6},\ x_1^{7}x_2x_3^{6}x_4^{8},\ x_1^{7}x_2x_3^{10}x_4^{4},\ x_1^{7}x_2^{9}x_3^{2}x_4^{4}. 
\end{align*}

{\rm ii)} The following monomials are strictly inadmissible:
			
\medskip
\centerline{\begin{tabular}{lllll}
$x_1x_2^{7}x_3^{10}x_4^{7}x_5^{12}$& $x_1x_2^{7}x_3^{10}x_4^{12}x_5^{7}$& $x_1x_2^{7}x_3^{14}x_4^{7}x_5^{8}$& $x_1x_2^{14}x_3^{7}x_4^{7}x_5^{8}$& $x_1^{3}x_2^{3}x_3^{12}x_4^{7}x_5^{12}$\cr  $x_1^{3}x_2^{3}x_3^{12}x_4^{12}x_5^{7}$& $x_1^{3}x_2^{5}x_3^{8}x_4^{7}x_5^{14}$& $x_1^{3}x_2^{5}x_3^{8}x_4^{14}x_5^{7}$& $x_1^{3}x_2^{5}x_3^{9}x_4^{6}x_5^{14}$& $x_1^{3}x_2^{5}x_3^{9}x_4^{14}x_5^{6}$\cr  $x_1^{3}x_2^{5}x_3^{14}x_4^{8}x_5^{7}$& $x_1^{3}x_2^{5}x_3^{14}x_4^{9}x_5^{6}$& $x_1^{3}x_2^{7}x_3^{11}x_4^{12}x_5^{4}$& $x_1^{3}x_2^{7}x_3^{13}x_4^{6}x_5^{8}$& $x_1^{3}x_2^{7}x_3^{13}x_4^{8}x_5^{6}$\cr  $x_1^{3}x_2^{12}x_3^{3}x_4^{5}x_5^{14}$& $x_1^{3}x_2^{12}x_3^{3}x_4^{13}x_5^{6}$& $x_1^{7}x_2x_3^{10}x_4^{7}x_5^{12}$& $x_1^{7}x_2x_3^{10}x_4^{12}x_5^{7}$& $x_1^{7}x_2^{3}x_3^{11}x_4^{12}x_5^{4}$\cr  $x_1^{7}x_2^{3}x_3^{13}x_4^{6}x_5^{8}$& $x_1^{7}x_2^{3}x_3^{13}x_4^{8}x_5^{6}$& $x_1^{7}x_2^{7}x_3^{8}x_4^{7}x_5^{8}$& $x_1^{7}x_2^{7}x_3^{8}x_4^{8}x_5^{7}$& $x_1^{7}x_2^{8}x_3^{3}x_4^{5}x_5^{14}$\cr  $x_1^{7}x_2^{9}x_3^{2}x_4^{7}x_5^{12}$& $x_1^{7}x_2^{9}x_3^{3}x_4^{14}x_5^{4}$& $x_1^{7}x_2^{9}x_3^{7}x_4^{2}x_5^{12}$& $x_1^{7}x_2^{9}x_3^{7}x_4^{10}x_5^{4}$& $x_1^{7}x_2^{11}x_3^{3}x_4^{12}x_5^{4}$\cr  $x_1^{7}x_2^{11}x_3^{5}x_4^{8}x_5^{6}$& & & &\cr  
\end{tabular}}
\end{lem}
\begin{proof} All of monomials in the lemma are of weight vector $(3)|^3|(2)$. We prove Part i) for $x = \theta_{J_5}(x_1x_2^{6}x_3^{7}x_4^{8}) = x_1x_2^{6}x_3^{7}x_4^{8}x_5^{15}$. By a direct computation we have
\begin{align*}
x &= x_1x_2^{4}x_3^{6}x_4^{11}x_5^{15} + x_1x_2^{4}x_3^{7}x_4^{10}x_5^{15} + x_1x_2^{6}x_3^{6}x_4^{9}x_5^{15} +  Sq^1\big(x_1x_2^{4}x_3^{7}x_4^{9}x_5^{15}\\ 
&\quad + x_1x_2^{4}x_3^{9}x_4^{7}x_5^{15} + x_1x_2^{5}x_3^{7}x_4^{8}x_5^{15} + x_1x_2^{5}x_3^{8}x_4^{7}x_5^{15} + x_1^{4}x_2^{3}x_3^{7}x_4^{7}x_5^{15}\big)\\ 
&\quad +  Sq^2\big(x_1x_2^{6}x_3^{6}x_4^{7}x_5^{15} + x_1^{2}x_2^{3}x_3^{7}x_4^{8}x_5^{15} + x_1^{2}x_2^{3}x_3^{8}x_4^{7}x_5^{15} + x_1^{2}x_2^{4}x_3^{7}x_4^{7}x_5^{15}\\ 
&\quad + Sq^4\big(x_1x_2^{4}x_3^{6}x_4^{7}x_5^{15}\big) \ 
\mbox{mod}(P_5^-((3)|^3|(2))).
\end{align*}
Hence, the monomial $x$ is strictly inadmissible. We prove Part ii) for $y = x_1^{3}x_2^{3}x_3^{12}x_4^{7}x_5^{12}$. By a direct computation we have
\begin{align*}
y &= x_1^{2}x_2x_3^{7}x_4^{13}x_5^{14} + x_1^{2}x_2x_3^{13}x_4^{7}x_5^{14} + x_1^{2}x_2^{3}x_3^{7}x_4^{12}x_5^{13} + x_1^{2}x_2^{3}x_3^{12}x_4^{7}x_5^{13}\\
&\quad + x_1^{2}x_2^{5}x_3^{7}x_4^{12}x_5^{11} + x_1^{2}x_2^{5}x_3^{12}x_4^{7}x_5^{11} + x_1^{3}x_2x_3^{7}x_4^{12}x_5^{14} + x_1^{3}x_2x_3^{12}x_4^{7}x_5^{14}\\
&\quad + x_1^{3}x_2^{2}x_3^{7}x_4^{12}x_5^{13} + x_1^{3}x_2^{2}x_3^{12}x_4^{7}x_5^{13} + x_1^{3}x_2^{3}x_3^{7}x_4^{12}x_5^{12} +  Sq^1\big(x_1^{3}x_2x_3^{7}x_4^{7}x_5^{18}\\
&\quad + x_1^{3}x_2x_3^{7}x_4^{11}x_5^{14} + x_1^{3}x_2x_3^{10}x_4^{11}x_5^{11} + x_1^{3}x_2x_3^{11}x_4^{7}x_5^{14} + x_1^{3}x_2x_3^{11}x_4^{10}x_5^{11}\\
&\quad + x_1^{3}x_2^{3}x_3^{7}x_4^{12}x_5^{11} + x_1^{3}x_2^{3}x_3^{12}x_4^{7}x_5^{11} + x_1^{3}x_2^{4}x_3^{7}x_4^{9}x_5^{13} + x_1^{3}x_2^{4}x_3^{9}x_4^{7}x_5^{13}\big)\\
&\quad +  Sq^2\big(x_1^{2}x_2x_3^{7}x_4^{11}x_5^{14} + x_1^{2}x_2x_3^{11}x_4^{7}x_5^{14} + x_1^{2}x_2^{3}x_3^{7}x_4^{12}x_5^{11} + x_1^{2}x_2^{3}x_3^{12}x_4^{7}x_5^{11}\\
&\quad + x_1^{5}x_2^{2}x_3^{7}x_4^{7}x_5^{14} + x_1^{5}x_2^{2}x_3^{7}x_4^{10}x_5^{11} + x_1^{5}x_2^{2}x_3^{10}x_4^{7}x_5^{11}\big) +  Sq^4\big(x_1^{3}x_2^{2}x_3^{7}x_4^{7}x_5^{14}\\
&\quad + x_1^{3}x_2^{2}x_3^{7}x_4^{10}x_5^{11} + x_1^{3}x_2^{2}x_3^{10}x_4^{7}x_5^{11}\big) \ 
\mbox{mod}(P_5^-((3)|^3|(2))).
\end{align*}
This equality implies the monomial $x$ is strictly inadmissible. The other monomials are carried out by a similar computation.
\end{proof}

\begin{lem}\label{bda62}\
	
The monomial $\theta_{J_i}(x)$ is strictly inadmissible for $x$ one of the following:
$$x_1^{7}x_2^{15}x_3^{15}x_4^{16},\ x_1^{15}x_2^{7}x_3^{15}x_4^{16},\ x_1^{15}x_2^{15}x_3^{7}x_4^{16},\ x_1^{15}x_2^{15}x_3^{16}x_4^{7},\ x_1^{15}x_2^{15}x_3^{17}x_4^{6}.$$

{\rm ii)} The following monomials are strictly inadmissible:
	
\medskip
\centerline{\begin{tabular}{lllll}
$x_1x_2^{6}x_3^{15}x_4^{15}x_5^{16}$& $x_1x_2^{7}x_3^{14}x_4^{15}x_5^{16}$& $x_1x_2^{7}x_3^{15}x_4^{14}x_5^{16}$& $x_1x_2^{7}x_3^{15}x_4^{18}x_5^{12}$& $x_1x_2^{14}x_3^{7}x_4^{15}x_5^{16}$\cr  $x_1x_2^{14}x_3^{15}x_4^{7}x_5^{16}$& $x_1x_2^{14}x_3^{15}x_4^{16}x_5^{7}$& $x_1x_2^{14}x_3^{15}x_4^{17}x_5^{6}$& $x_1x_2^{15}x_3^{6}x_4^{15}x_5^{16}$& $x_1x_2^{15}x_3^{7}x_4^{14}x_5^{16}$\cr  $x_1x_2^{15}x_3^{7}x_4^{18}x_5^{12}$& $x_1x_2^{15}x_3^{14}x_4^{7}x_5^{16}$& $x_1x_2^{15}x_3^{14}x_4^{16}x_5^{7}$& $x_1x_2^{15}x_3^{14}x_4^{17}x_5^{6}$& $x_1x_2^{15}x_3^{15}x_4^{6}x_5^{16}$\cr  $x_1x_2^{15}x_3^{15}x_4^{16}x_5^{6}$& $x_1x_2^{15}x_3^{15}x_4^{18}x_5^{4}$& $x_1x_2^{15}x_3^{18}x_4^{7}x_5^{12}$& $x_1x_2^{15}x_3^{19}x_4^{6}x_5^{12}$& $x_1^{3}x_2^{5}x_3^{14}x_4^{16}x_5^{15}$\cr $x_1^{3}x_2^{5}x_3^{14}x_4^{17}x_5^{14}$& $x_1^{3}x_2^{5}x_3^{15}x_4^{16}x_5^{14}$& $x_1^{3}x_2^{7}x_3^{8}x_4^{29}x_5^{6}$& $x_1^{3}x_2^{7}x_3^{13}x_4^{16}x_5^{14}$& $x_1^{3}x_2^{7}x_3^{24}x_4^{5}x_5^{14}$\cr $x_1^{3}x_2^{7}x_3^{24}x_4^{13}x_5^{6}$& $x_1^{3}x_2^{13}x_3^{6}x_4^{3}x_5^{28}$& $x_1^{3}x_2^{13}x_3^{6}x_4^{7}x_5^{24}$& $x_1^{3}x_2^{13}x_3^{6}x_4^{11}x_5^{20}$& $x_1^{3}x_2^{13}x_3^{6}x_4^{15}x_5^{16}$\cr  $x_1^{3}x_2^{13}x_3^{6}x_4^{19}x_5^{12}$& $x_1^{3}x_2^{13}x_3^{6}x_4^{23}x_5^{8}$& $x_1^{3}x_2^{13}x_3^{6}x_4^{27}x_5^{4}$& $x_1^{3}x_2^{13}x_3^{7}x_4^{6}x_5^{24}$& $x_1^{3}x_2^{13}x_3^{7}x_4^{10}x_5^{20}$\cr $x_1^{3}x_2^{13}x_3^{7}x_4^{14}x_5^{16}$& $x_1^{3}x_2^{13}x_3^{7}x_4^{18}x_5^{12}$& $x_1^{3}x_2^{13}x_3^{7}x_4^{22}x_5^{8}$& $x_1^{3}x_2^{13}x_3^{7}x_4^{26}x_5^{4}$& $x_1^{3}x_2^{13}x_3^{14}x_4^{3}x_5^{20}$\cr $x_1^{3}x_2^{13}x_3^{14}x_4^{7}x_5^{16}$& $x_1^{3}x_2^{13}x_3^{14}x_4^{16}x_5^{7}$& $x_1^{3}x_2^{13}x_3^{14}x_4^{17}x_5^{6}$& $x_1^{3}x_2^{13}x_3^{14}x_4^{19}x_5^{4}$& $x_1^{3}x_2^{13}x_3^{15}x_4^{6}x_5^{16}$\cr $x_1^{3}x_2^{13}x_3^{15}x_4^{16}x_5^{6}$& $x_1^{3}x_2^{13}x_3^{15}x_4^{18}x_5^{4}$& $x_1^{3}x_2^{13}x_3^{18}x_4^{7}x_5^{12}$& $x_1^{3}x_2^{13}x_3^{19}x_4^{6}x_5^{12}$& $x_1^{3}x_2^{13}x_3^{22}x_4^{3}x_5^{12}$\cr $x_1^{3}x_2^{13}x_3^{22}x_4^{7}x_5^{8}$& $x_1^{3}x_2^{13}x_3^{22}x_4^{11}x_5^{4}$& $x_1^{3}x_2^{13}x_3^{23}x_4^{6}x_5^{8}$& $x_1^{3}x_2^{13}x_3^{23}x_4^{10}x_5^{4}$& $x_1^{3}x_2^{13}x_3^{30}x_4^{3}x_5^{4}$\cr 
\end{tabular}}
\centerline{\begin{tabular}{lllll}  $x_1^{3}x_2^{15}x_3^{5}x_4^{16}x_5^{14}$& $x_1^{3}x_2^{15}x_3^{13}x_4^{6}x_5^{16}$& $x_1^{3}x_2^{15}x_3^{13}x_4^{16}x_5^{6}$& $x_1^{3}x_2^{15}x_3^{13}x_4^{18}x_5^{4}$& $x_1^{3}x_2^{15}x_3^{17}x_4^{6}x_5^{12}$\cr  $x_1^{3}x_2^{15}x_3^{21}x_4^{6}x_5^{8}$& $x_1^{3}x_2^{15}x_3^{21}x_4^{10}x_5^{4}$& $x_1^{3}x_2^{29}x_3^{6}x_4^{3}x_5^{12}$& $x_1^{3}x_2^{29}x_3^{6}x_4^{7}x_5^{8}$& $x_1^{3}x_2^{29}x_3^{6}x_4^{11}x_5^{4}$\cr  $x_1^{3}x_2^{29}x_3^{7}x_4^{6}x_5^{8}$& $x_1^{3}x_2^{29}x_3^{7}x_4^{10}x_5^{4}$& $x_1^{3}x_2^{29}x_3^{14}x_4^{3}x_5^{4}$& $x_1^{7}x_2x_3^{14}x_4^{7}x_5^{24}$& $x_1^{7}x_2x_3^{14}x_4^{15}x_5^{16}$\cr  $x_1^{7}x_2x_3^{14}x_4^{23}x_5^{8}$& $x_1^{7}x_2x_3^{15}x_4^{14}x_5^{16}$& $x_1^{7}x_2x_3^{15}x_4^{18}x_5^{12}$& $x_1^{7}x_2x_3^{30}x_4^{7}x_5^{8}$& $x_1^{7}x_2^{3}x_3^{8}x_4^{29}x_5^{6}$\cr  $x_1^{7}x_2^{3}x_3^{13}x_4^{16}x_5^{14}$& $x_1^{7}x_2^{3}x_3^{24}x_4^{5}x_5^{14}$& $x_1^{7}x_2^{3}x_3^{24}x_4^{13}x_5^{6}$& $x_1^{7}x_2^{9}x_3^{19}x_4^{6}x_5^{12}$& $x_1^{7}x_2^{11}x_3^{5}x_4^{16}x_5^{14}$\cr  $x_1^{7}x_2^{11}x_3^{16}x_4^{5}x_5^{14}$& $x_1^{7}x_2^{11}x_3^{17}x_4^{4}x_5^{14}$& $x_1^{7}x_2^{11}x_3^{17}x_4^{6}x_5^{12}$& $x_1^{7}x_2^{11}x_3^{17}x_4^{14}x_5^{4}$& $x_1^{7}x_2^{11}x_3^{19}x_4^{4}x_5^{12}$\cr  $x_1^{7}x_2^{15}x_3x_4^{14}x_5^{16}$& $x_1^{7}x_2^{15}x_3x_4^{18}x_5^{12}$& $x_1^{7}x_2^{15}x_3^{17}x_4^{2}x_5^{12}$& $x_1^{15}x_2x_3^{6}x_4^{15}x_5^{16}$& $x_1^{15}x_2x_3^{7}x_4^{14}x_5^{16}$\cr  $x_1^{15}x_2x_3^{7}x_4^{18}x_5^{12}$& $x_1^{15}x_2x_3^{14}x_4^{7}x_5^{16}$& $x_1^{15}x_2x_3^{14}x_4^{16}x_5^{7}$& $x_1^{15}x_2x_3^{14}x_4^{17}x_5^{6}$& $x_1^{15}x_2x_3^{15}x_4^{6}x_5^{16}$\cr  $x_1^{15}x_2x_3^{15}x_4^{16}x_5^{6}$& $x_1^{15}x_2x_3^{15}x_4^{18}x_5^{4}$& $x_1^{15}x_2x_3^{18}x_4^{7}x_5^{12}$& $x_1^{15}x_2x_3^{19}x_4^{6}x_5^{12}$& $x_1^{15}x_2^{3}x_3^{5}x_4^{16}x_5^{14}$\cr  $x_1^{15}x_2^{3}x_3^{13}x_4^{6}x_5^{16}$& $x_1^{15}x_2^{3}x_3^{13}x_4^{16}x_5^{6}$& $x_1^{15}x_2^{3}x_3^{13}x_4^{18}x_5^{4}$& $x_1^{15}x_2^{3}x_3^{17}x_4^{6}x_5^{12}$& $x_1^{15}x_2^{3}x_3^{21}x_4^{6}x_5^{8}$\cr  $x_1^{15}x_2^{3}x_3^{21}x_4^{10}x_5^{4}$& $x_1^{15}x_2^{7}x_3x_4^{14}x_5^{16}$& $x_1^{15}x_2^{7}x_3x_4^{18}x_5^{12}$& $x_1^{15}x_2^{7}x_3^{17}x_4^{2}x_5^{12}$& $x_1^{15}x_2^{15}x_3x_4^{6}x_5^{16}$\cr  $x_1^{15}x_2^{15}x_3x_4^{16}x_5^{6}$& $x_1^{15}x_2^{15}x_3x_4^{18}x_5^{4}$& $x_1^{15}x_2^{15}x_3^{16}x_4x_5^{6}$& $x_1^{15}x_2^{15}x_3^{17}x_4^{2}x_5^{4}$& $x_1^{15}x_2^{17}x_3^{2}x_4^{7}x_5^{12}$\cr  $x_1^{15}x_2^{17}x_3^{3}x_4^{6}x_5^{12}$& $x_1^{15}x_2^{17}x_3^{7}x_4^{2}x_5^{12}$& $x_1^{15}x_2^{19}x_3x_4^{6}x_5^{12}$& $x_1^{15}x_2^{19}x_3^{5}x_4^{2}x_5^{12}$& $x_1^{15}x_2^{19}x_3^{5}x_4^{6}x_5^{8}$\cr  $x_1^{15}x_2^{19}x_3^{5}x_4^{10}x_5^{4}$& & & & \cr  
\end{tabular}}
\end{lem}

\begin{proof} All of monomials in the lemma are of weight vector $(3)|^3|(2)|(1)$. We prove the lemma for $u = x_1^7x_2^{3}x_3^{24}x_4^{5}x_5^{14}$. By a direct computation we have
\begin{align*}
u &= x_1^{4}x_2^{3}x_3^{15}x_4^{5}x_5^{26} + x_1^{4}x_2^{3}x_3^{15}x_4^{9}x_5^{22} + x_1^{4}x_2^{3}x_3^{23}x_4^{9}x_5^{14} + x_1^{4}x_2^{3}x_3^{27}x_4^{5}x_5^{14}\\
&\quad + x_1^{5}x_2^{2}x_3^{15}x_4^{5}x_5^{26} + x_1^{5}x_2^{2}x_3^{15}x_4^{9}x_5^{22} + x_1^{5}x_2^{2}x_3^{23}x_4^{9}x_5^{14} + x_1^{5}x_2^{2}x_3^{27}x_4^{5}x_5^{14}\\
&\quad + x_1^{5}x_2^{3}x_3^{15}x_4^{6}x_5^{24} + x_1^{5}x_2^{3}x_3^{15}x_4^{10}x_5^{20} + x_1^{5}x_2^{3}x_3^{15}x_4^{12}x_5^{18} + x_1^{5}x_2^{3}x_3^{15}x_4^{16}x_5^{14}\\
&\quad + x_1^{5}x_2^{3}x_3^{19}x_4^{12}x_5^{14} + x_1^{5}x_2^{3}x_3^{21}x_4^{10}x_5^{14} + x_1^{5}x_2^{3}x_3^{25}x_4^{6}x_5^{14} + x_1^{7}x_2^{2}x_3^{15}x_4^{5}x_5^{24}\\
&\quad + x_1^{7}x_2^{2}x_3^{15}x_4^{9}x_5^{20} + x_1^{7}x_2^{2}x_3^{21}x_4^{9}x_5^{14} + x_1^{7}x_2^{2}x_3^{25}x_4^{5}x_5^{14} + x_1^{7}x_2^{3}x_3^{15}x_4^{8}x_5^{20}\\
&\quad + x_1^{7}x_2^{3}x_3^{15}x_4^{12}x_5^{16} + x_1^{7}x_2^{3}x_3^{17}x_4^{12}x_5^{14} + x_1^{7}x_2^{3}x_3^{20}x_4^{9}x_5^{14} + x_1^{7}x_2^{3}x_3^{21}x_4^{8}x_5^{14}\\
&\quad +  Sq^1\big(x_1^{7}x_2^{3}x_3^{15}x_4^{5}x_5^{22} + x_1^{7}x_2^{3}x_3^{15}x_4^{9}x_5^{18} + x_1^{7}x_2^{3}x_3^{19}x_4^{5}x_5^{18} + x_1^{7}x_2^{3}x_3^{19}x_4^{9}x_5^{14}\\
&\quad + x_1^{7}x_2^{3}x_3^{23}x_4^{5}x_5^{14}\big) +  Sq^2\big(x_1^{7}x_2^{2}x_3^{15}x_4^{5}x_5^{22} + x_1^{7}x_2^{2}x_3^{15}x_4^{9}x_5^{18} + x_1^{7}x_2^{2}x_3^{19}x_4^{9}x_5^{14}\\
&\quad + x_1^{7}x_2^{2}x_3^{23}x_4^{5}x_5^{14} + x_1^{7}x_2^{5}x_3^{15}x_4^{6}x_5^{18} + x_1^{7}x_2^{5}x_3^{15}x_4^{10}x_5^{14} + x_1^{7}x_2^{5}x_3^{19}x_4^{6}x_5^{14}\big)\\
&\quad +  Sq^4\big(x_1^{4}x_2^{3}x_3^{15}x_4^{5}x_5^{22} + x_1^{4}x_2^{3}x_3^{23}x_4^{5}x_5^{14} + x_1^{5}x_2^{2}x_3^{15}x_4^{5}x_5^{22} + x_1^{5}x_2^{2}x_3^{23}x_4^{5}x_5^{14}\\
&\quad + x_1^{5}x_2^{3}x_3^{15}x_4^{6}x_5^{20} + x_1^{5}x_2^{3}x_3^{15}x_4^{12}x_5^{14} + x_1^{5}x_2^{3}x_3^{21}x_4^{6}x_5^{14} + x_1^{11}x_2^{3}x_3^{15}x_4^{6}x_5^{14}\big)\\
&\quad +  Sq^8\big(x_1^{7}x_2^{3}x_3^{15}x_4^{6}x_5^{14}\big) \ 
\mbox{mod}(P_5^-((3)|^3|(2)|(1))).
\end{align*}
Hence, the monomial $u$ is strictly inadmissible. The other monomials are carried out by a similar computation.
\end{proof}

\begin{lem}\label{bda63} The following monomials are strictly inadmissible:
	
\medskip
\centerline{\begin{tabular}{llll}
$x_1x_2^{15}x_3^{15}x_4^{18}x_5^{28}$& $x_1^{3}x_2^{7}x_3^{8}x_4^{29}x_5^{30}$& $x_1^{3}x_2^{7}x_3^{24}x_4^{13}x_5^{30}$& $x_1^{3}x_2^{7}x_3^{24}x_4^{29}x_5^{14}$\cr  $x_1^{3}x_2^{13}x_3^{15}x_4^{18}x_5^{28}$& $x_1^{3}x_2^{15}x_3^{13}x_4^{18}x_5^{28}$& $x_1^{3}x_2^{15}x_3^{21}x_4^{10}x_5^{28}$& $x_1^{3}x_2^{15}x_3^{21}x_4^{26}x_5^{12}$\cr  $x_1^{7}x_2^{3}x_3^{8}x_4^{29}x_5^{30}$& $x_1^{7}x_2^{3}x_3^{24}x_4^{13}x_5^{30}$& $x_1^{7}x_2^{3}x_3^{24}x_4^{29}x_5^{14}$& $x_1^{7}x_2^{7}x_3^{9}x_4^{26}x_5^{28}$\cr  $x_1^{7}x_2^{7}x_3^{25}x_4^{10}x_5^{28}$& $x_1^{7}x_2^{7}x_3^{25}x_4^{26}x_5^{12}$& $x_1^{7}x_2^{11}x_3^{13}x_4^{16}x_5^{30}$& $x_1^{7}x_2^{11}x_3^{13}x_4^{30}x_5^{16}$\cr  $x_1^{7}x_2^{11}x_3^{29}x_4^{14}x_5^{16}$& $x_1^{7}x_2^{27}x_3^{13}x_4^{14}x_5^{16}$& $x_1^{15}x_2x_3^{15}x_4^{18}x_5^{28}$& $x_1^{15}x_2^{3}x_3^{13}x_4^{18}x_5^{28}$\cr  $x_1^{15}x_2^{3}x_3^{21}x_4^{10}x_5^{28}$& $x_1^{15}x_2^{3}x_3^{21}x_4^{26}x_5^{12}$& $x_1^{15}x_2^{3}x_3^{29}x_4^{14}x_5^{16}$& $x_1^{15}x_2^{15}x_3x_4^{18}x_5^{28}$\cr  $x_1^{15}x_2^{15}x_3^{15}x_4^{16}x_5^{16}$& $x_1^{15}x_2^{15}x_3^{17}x_4^{2}x_5^{28}$& $x_1^{15}x_2^{15}x_3^{17}x_4^{18}x_5^{12}$& $x_1^{15}x_2^{19}x_3^{5}x_4^{10}x_5^{28}$\cr
\end{tabular}}  
\end{lem}
\begin{proof} All of monomials in the lemma are of weight vector $(3)|^4|(2)$. We prove the lemma for $v = x_1^{15}x_2^{15}x_3^{17}x_4^{2}x_5^{28}$. By a direct computation we have
\begin{align*}
u &= x_1^{8}x_2^{15}x_3^{23}x_4^{3}x_5^{28} + x_1^{8}x_2^{23}x_3^{15}x_4^{3}x_5^{28} + x_1^{9}x_2^{15}x_3^{23}x_4^{2}x_5^{28} + x_1^{9}x_2^{23}x_3^{15}x_4^{2}x_5^{28}\\
&\quad + x_1^{11}x_2^{12}x_3^{23}x_4^{3}x_5^{28} + x_1^{11}x_2^{13}x_3^{23}x_4^{2}x_5^{28} + x_1^{11}x_2^{20}x_3^{15}x_4^{3}x_5^{28} + x_1^{11}x_2^{21}x_3^{15}x_4^{2}x_5^{28}\\
&\quad + x_1^{15}x_2^{12}x_3^{19}x_4^{3}x_5^{28} + x_1^{15}x_2^{13}x_3^{19}x_4^{2}x_5^{28} + x_1^{15}x_2^{15}x_3^{16}x_4^{3}x_5^{28}\\
&\quad +  Sq^1\big(x_1^{15}x_2^{15}x_3^{15}x_4^{3}x_5^{28}\big) +  Sq^2\big(x_1^{15}x_2^{15}x_3^{15}x_4^{2}x_5^{28}\big) +  Sq^4\big(x_1^{15}x_2^{12}x_3^{15}x_4^{3}x_5^{28}\\
&\quad + x_1^{15}x_2^{13}x_3^{15}x_4^{2}x_5^{28}\big) +  Sq^8\big(x_1^{8}x_2^{15}x_3^{15}x_4^{3}x_5^{28} + x_1^{9}x_2^{15}x_3^{15}x_4^{2}x_5^{28}\\
&\quad + x_1^{11}x_2^{12}x_3^{15}x_4^{3}x_5^{28} + x_1^{11}x_2^{13}x_3^{15}x_4^{2}x_5^{28}\big) \ 
\mbox{mod}(P_5^-((3)|^4|(2))).
	\end{align*}
Hence, the monomial $u$ is strictly inadmissible. The other monomials are proved by a similar computation.
\end{proof}
\begin{lem}\label{bda64} The monomial $x_1^{7}x_2^{11}x_3^{29}x_4^{30}x_5^{32}$ is strictly inadmissible:
\end{lem}

\begin{proof}[Proof of Theorem $\ref{thm1}$] Let $x$ be an admissible monomial of weight vector $(3)|^d|(2)|(1)$ in $P_5^+$ with $d \geqslant 5$. Then $x = \tilde xy^{2^d}$ with $\tilde x$ a monomial of weight vector $(3)|^d$ and $y$ a monomial of weight vector $(2,1)$. Since $x$ is admissible, by Theorem \ref{dlcb1}, so are $\tilde x$ and $y$. Hence, $\widetilde x$ is one of 155 admissible monomials as given in Sum \cite[Page 194]{su4}. Then, there exists uniquely $J_{\tilde x} = (j_1^{\tilde x},j_2^{\tilde x},j_2^{\tilde x})$ such that $1 \leqslant j_1^{\tilde x} < j_2^{\tilde x} < j_2^{\tilde x} \leqslant 5$ and $\nu_{j_u^{\tilde x}}(\tilde x) > 16$ for $u = 1, 2,\, 3$.   
	
By a direct computation we see that if there is $j \ne j_u^{\tilde x},\, u = 1,\, 2,\, 3,\, 1 \leqslant j \leqslant 5$ such that $\nu_j(y) \ne 0$, then there is a monomials $w$ as given in one of Lemmas \ref{bda61}-\ref{bda64} such that $x = \bar x w^{2^{d-r}}$ or $x = \bar x w^{2^{d-r}}x_t^{2^{d+1}}$ with $r = 3,\, 4$. By Theorem \ref{dlcb1}, $x$ is inadmissible. So, we get $y = \theta_{J_{\tilde x}}(z)$ with $z$ an admissible of weight vector $(2,1)$ in $P_3$. Hence, we obtain
$$B_5((3)|^d|(2)|(1))) \subset A_d := \{\tilde x\theta_{J_{\tilde x}}(z) : \tilde x\in B_5((3)|^d),\, z \in B_3(2,1)\}.$$

By a direct computation we see that $A_d = B_5^0((3)|^d|(2)|(1)))\cup B_d \cup C_d$, where $|B_5^0((3)|^d|(2)|(1)))| = 520$, $B_d = \{x_i^{2^{d+2}}\theta_{J_i}(x): x \in B^+((2)|^d|(1))\}$, $B_d = 130$ and $C_d = \{a_{d,j} : 1\leqslant j \leqslant 590\}$. Here, $A_{d,j}, 1\leqslant j \leqslant 590$ are determined as in Section \ref{sect5}. 

By Proposition \ref{mdmo}, $B_d \subset B_5^+((3)|^d|(2)|(1)))$. Since $\nu(x) = 2^{d+2}-1$ for all $x \in B_d$ and $\nu(x) < 2^{d+2}-1$ for all $x \in C_d$, we have $\langle [B_d]\rangle \cap \langle [B_d]\rangle = 0$> Hence, we need only to prove the set $[C_d]$ is linearly independent in $QP_5((3)|^d|(2)|(1)) \subset QP_5$. Suppose there is a linear relation

Suppose there is a linear relation
\begin{equation}\label{ctd61}
\mathcal S:= \sum_{1\leqslant t \leqslant 590}\gamma_ta_{d,t} \equiv 0,
\end{equation}
where $\gamma_t \in \mathbb F_2$. We denote $\gamma_{\mathbb J} = \sum_{t \in \mathbb J}\gamma_t$ for any $\mathbb J \subset \{t\in \mathbb N:1\leqslant t \leqslant 590\}$.

Let $w_{d,u},\, 1\leqslant u \leqslant 88$, be as in Section \ref{sect5} and the homomorphism $p_{(i;I)}:P_5\to P_4$ defined by
\begin{equation}\label{ct23}
p_{(i;I)}(x_j) =\begin{cases} x_j, &\text{ if } 1 \leqslant j < i,\\
\sum_{s\in I}x_{s-1}, &\text{ if }  j = i,\\  
x_{j-1},&\text{ if } i< j \leqslant 5.
\end{cases}
\end{equation}
where $I=(i_1,i_2,\ldots,i_r),\, 1 \leqslant  i < i_1 <  \ldots < i_r\leqslant  5,\ 0\leqslant r <5$.

From Ph\'uc and Sum \cite{sp}, we see that $p_{(i;I)}$ passes to a homomorphism from $QP_5((3)|^d|(2)|(1))$ to $QP_4((3)|^d|(2)|(1))$. By applying $p_{(1;2)}$ and $p_{(4;5)}$ to \eqref{ctd61}, we obtain 
\begin{align*}\label{c41}
p_{(1;2)}(\mathcal S) &\equiv \gamma_{19}w_{1} + \gamma_{20}w_{2} + \gamma_{27}w_{9} + \gamma_{30}w_{12} + \gamma_{31}w_{15} + \gamma_{32}w_{16} + \gamma_{39}w_{17}\\
&\quad + \gamma_{42}w_{20} + \gamma_{43}w_{21} + \gamma_{45}w_{22} + \gamma_{46}w_{23} + \gamma_{48}w_{24} + \gamma_{21}w_{25} + \gamma_{22}w_{26}\\
&\quad + \gamma_{23}w_{27} + \gamma_{24}w_{28} + \gamma_{25}w_{31} + \gamma_{26}w_{34} + \gamma_{28}w_{35} + \gamma_{29}w_{36} + \gamma_{33}w_{37}\\
&\quad + \gamma_{34}w_{40} + \gamma_{35}w_{41} + \gamma_{36}w_{42} + \gamma_{37}w_{43} + \gamma_{38}w_{44} + \gamma_{40}w_{45} + \gamma_{41}w_{46}\\
&\quad + \gamma_{44}w_{47} + \gamma_{47}w_{48} + \gamma_{\{101,277\}}w_{49} + \gamma_{\{102,278\}}w_{50} + \gamma_{\{103,279\}}w_{51}\\
&\quad + \gamma_{\{104,280\}}w_{52} + \gamma_{\{105,281\}}w_{53} + \gamma_{\{106,282\}}w_{54} + \gamma_{\{107,283\}}w_{55}\\
&\quad + \gamma_{\{108,284\}}w_{56} + \gamma_{133}w_{57} + \gamma_{134}w_{58} + \gamma_{135}w_{59} + \gamma_{136}w_{60} + \gamma_{137}w_{61}\\
&\quad + \gamma_{138}w_{62} + \gamma_{139}w_{63} + \gamma_{140}w_{64} + \gamma_{141}w_{65} + \gamma_{142}w_{68} + \gamma_{143}w_{69}\\
&\quad + \gamma_{144}w_{70} + \gamma_{145}w_{72} + \gamma_{159}w_{73} + \gamma_{160}w_{76} + \gamma_{161}w_{77} + \gamma_{162}w_{78}\\
&\quad + \gamma_{163}w_{79} + \gamma_{164}w_{80} + \gamma_{165}w_{81} + \gamma_{166}w_{82} + \gamma_{167}w_{83} + \gamma_{168}w_{84}\\
&\quad + \gamma_{169}w_{86} + \gamma_{170}w_{87} + \gamma_{171}w_{88}  \equiv 0,\\
p_{(4;5)}(\mathcal S) &\equiv \gamma_{139}w_{1} + \gamma_{140}w_{2} + \gamma_{145}w_{8} + \gamma_{156}w_{9} + \gamma_{157}w_{11} + \gamma_{158}w_{12} + \gamma_{169}w_{14}\\
&\quad + \gamma_{170}w_{15} + \gamma_{171}w_{16} + \gamma_{194}w_{17} + \gamma_{195}w_{19} + \gamma_{196}w_{20} + \gamma_{197}w_{21}\\
&\quad + \gamma_{198}w_{22} + \gamma_{199}w_{23} + \gamma_{200}w_{24} + \gamma_{363}w_{25} + \gamma_{364}w_{26} + \gamma_{365}w_{27}\\
&\quad + \gamma_{366}w_{28} + \gamma_{377}w_{31} + \gamma_{378}w_{33} + \gamma_{379}w_{34} + \gamma_{386}w_{35} + \gamma_{387}w_{36}\\
&\quad + \gamma_{410}w_{37} + \gamma_{411}w_{39} + \gamma_{412}w_{40} + \gamma_{413}w_{41} + \gamma_{414}w_{42} + \gamma_{415}w_{43}\\
&\quad + \gamma_{416}w_{44} + \gamma_{429}w_{45} + \gamma_{430}w_{46} + \gamma_{431}w_{47} + \gamma_{432}w_{48} + \gamma_{493}w_{49}\\
&\quad + \gamma_{494}w_{50} + \gamma_{501}w_{51} + \gamma_{502}w_{52} + \gamma_{515}w_{53} + \gamma_{516}w_{54} + \gamma_{517}w_{55}\\
&\quad + \gamma_{518}w_{56} + \gamma_{529}w_{65} + \gamma_{530}w_{67} + \gamma_{531}w_{68} + \gamma_{538}w_{69} + \gamma_{539}w_{70}\\
&\quad + \gamma_{540}w_{72} + \gamma_{563}w_{73} + \gamma_{564}w_{75} + \gamma_{565}w_{76} + \gamma_{566}w_{77} + \gamma_{567}w_{78}\\
&\quad + \gamma_{568}w_{79} + \gamma_{569}w_{80} + \gamma_{582}w_{81} + \gamma_{583}w_{82} + \gamma_{584}w_{83} + \gamma_{585}w_{84}\\
&\quad + \gamma_{586}w_{86} + \gamma_{587}w_{87} + \gamma_{588}w_{88}  \equiv 0.
\end{align*}
From the above equalities, we get
\begin{equation}\label{c411}
\gamma_t = 0 \mbox{ for } t \in \mathbb J_1, \mbox{ and } \gamma_{276+u} = \gamma_{100+u},\ 1 \leqslant u \leqslant 8,
\end{equation}
where $\mathbb J_1 = \{$19, \ldots, 48,133,\ldots, 145, 157,\ldots, 171, 194,\ldots, 200, 363, 364, 365, 366, 377, 378, 379, 386, 387, 410, \ldots, 416, 429, 430, 431, 432, 493, 494, 501, 502, 515, 516, 517, 518, 529, 530, 531, 538, 539, 540, 563, \ldots, 569, 582, \ldots, 588 $\}$.

Applying $p_{(1;3)}$ and $p_{(3;5)}$ to \eqref{ctd61} and using \eqref{c411} we obtain
\begin{align*}\label{c42}
p_{(1;3)}(\mathcal S) &\equiv \gamma_{\{1,55,201\}}w_{3} + \gamma_{\{2,57,202\}}w_{4} + \gamma_{\{3,58,203\}}w_{5} + \gamma_{\{4,60,204\}}w_{6}\\
&\quad + \gamma_{\{5,65,213\}}w_{9} + \gamma_{\{6,68,214\}}w_{12} + \gamma_{\{9,83,225\}}w_{17} + \gamma_{\{10,86,226\}}w_{20}\\
&\quad + \gamma_{\{11,87,227\}}w_{21} + \gamma_{\{12,89,228\}}w_{22} + \gamma_{\{13,90,229\}}w_{23} + \gamma_{\{14,92,230\}}w_{24}\\
&\quad + \gamma_{49}w_{25} + \gamma_{50}w_{26} + \gamma_{51}w_{27} + \gamma_{52}w_{28} + \gamma_{\{56,253\}}w_{29} + \gamma_{\{59,254\}}w_{30}\\
&\quad + \gamma_{61}w_{31} + \gamma_{62}w_{34} + \gamma_{\{66,259\}}w_{35} + \gamma_{\{67,260\}}w_{36} + \gamma_{73}w_{37} + \gamma_{74}w_{40}\\
&\quad + \gamma_{75}w_{41} + \gamma_{76}w_{42} + \gamma_{77}w_{43} + \gamma_{78}w_{44} + \gamma_{\{84,265\}}w_{45} + \gamma_{\{85,266\}}w_{46}\\
&\quad + \gamma_{\{88,267\}}w_{47} + \gamma_{\{91,268\}}w_{48} + \gamma_{109}w_{49} + \gamma_{110}w_{50} + \gamma_{115}w_{51}\\
&\quad + \gamma_{116}w_{52} + \gamma_{121}w_{53} + \gamma_{122}w_{54} + \gamma_{123}w_{55} + \gamma_{124}w_{56} + \gamma_{148}w_{65}\\
&\quad + \gamma_{151}w_{68} + \gamma_{149}w_{69} + \gamma_{150}w_{70} + \gamma_{176}w_{73} + \gamma_{179}w_{76} + \gamma_{180}w_{77}\\
&\quad + \gamma_{182}w_{78} + \gamma_{183}w_{79} + \gamma_{185}w_{80} + \gamma_{177}w_{81} + \gamma_{178}w_{82} + \gamma_{181}w_{83}\\
&\quad + \gamma_{184}w_{84}  \equiv 0,\\
p_{(3;5)}(\mathcal S) &\equiv \gamma_{\{146,153,380\}}w_{9} + \gamma_{\{147,155,382\}}w_{11} + \gamma_{151}w_{12} + \gamma_{\{172,187,417\}}w_{17}\\
&\quad + \gamma_{\{173,189,419\}}w_{19} + \gamma_{179}w_{20} + \gamma_{\{174,191,421\}}w_{21} + \gamma_{182}w_{22}\\
&\quad + \gamma_{\{175,193,423\}}w_{23} + \gamma_{185}w_{24} + \gamma_{\{351,360,487\}}w_{25} + \gamma_{355}w_{26}\\
&\quad + \gamma_{\{352,362,489\}}w_{27} + \gamma_{358}w_{28} + \gamma_{\{367,374,495\}}w_{31} + \gamma_{\{368,376,497\}}w_{33}\\
&\quad + \gamma_{372}w_{34} + \gamma_{381}w_{35} + \gamma_{383}w_{36} + \gamma_{\{388,403,503\}}w_{37} + \gamma_{\{389,405,505\}}w_{39}\\
&\quad + \gamma_{395}w_{40} + \gamma_{\{390,407,507\}}w_{41} + \gamma_{398}w_{42} + \gamma_{\{391,409,509\}}w_{43} + \gamma_{401}w_{44}\\
&\quad + \gamma_{418}w_{45} + \gamma_{420}w_{46} + \gamma_{422}w_{47} + \gamma_{424}w_{48} + \gamma_{488}w_{49} + \gamma_{490}w_{50}\\
&\quad + \gamma_{496}w_{51} + \gamma_{498}w_{52} + \gamma_{504}w_{53} + \gamma_{506}w_{54} + \gamma_{508}w_{55} + \gamma_{510}w_{56}\\
&\quad + \gamma_{\{519,526,532\}}w_{65} + \gamma_{\{520,528,534\}}w_{67} + \gamma_{524}w_{68} + \gamma_{533}w_{69} + \gamma_{535}w_{70}\\
&\quad + \gamma_{\{541,556,570\}}w_{73} + \gamma_{\{542,558,572\}}w_{75} + \gamma_{548}w_{76} + \gamma_{\{543,560,574\}}w_{77}\\
&\quad + \gamma_{551}w_{78} + \gamma_{\{544,562,576\}}w_{79} + \gamma_{554}w_{80} + \gamma_{571}w_{81} + \gamma_{573}w_{82}\\
&\quad + \gamma_{575}w_{83} + \gamma_{577}w_{84} \equiv 0.
\end{align*}
These relations imply
\begin{equation}\label{c421}
\gamma_t = 0 \mbox{ for } t \in \mathbb J_2 \mbox{ and } \gamma_i = \gamma_j \mbox{ for } (i,j) \in \mathbb K_2,
\end{equation}
where $\mathbb J_2 = \{$49, 50, 51, 52, 61, 62, 73, \ldots, 78, 109, 110, 115, 116, 121, 122, 123, 124, 148, 149, 150, 151, 176, \ldots, 185, 355, 358, 372, 381, 383, 395, 398, 401, 418, 420, 422, 424, 488, 490, 496, 498, 504, 506, 508, 510, 524, 533, 535, 548, 551, 554, 571, 573, 575, 577$\}$ and $\mathbb K_2 = \{$(56,253), (59,254), (66,259), (67,260), (84,265), (85,266), (88,267), (91,268)$\}$
By a direct computation using \eqref{c411} and \eqref{c421} we obtain
\begin{align*}\label{c43}
p_{(2;3)}(\mathcal S) &\equiv \gamma_{\{1,207,285,353\}}w_{3} + \gamma_{\{2,209,287\}}w_{4} + \gamma_{\{3,210,288,356\}}w_{5} + \gamma_{\{4,212,290\}}w_{6}\\
&\quad + \gamma_{\{5,217,295,369\}}w_{9} + \gamma_{\{6,220,298\}}w_{12} + \gamma_{\{9,235,305,392\}}w_{17}\\
&\quad + \gamma_{\{10,238,308\}}w_{20} + \gamma_{\{11,239,309,396\}}w_{21} + \gamma_{\{12,241,311\}}w_{22}\\
&\quad + \gamma_{\{13,242,312,399\}}w_{23} + \gamma_{\{14,244,314\}}w_{24} + \gamma_{201}w_{25} + \gamma_{202}w_{26}\\
&\quad + \gamma_{203}w_{27} + \gamma_{204}w_{28} + \gamma_{\{56,101,208,286,354\}}w_{29} + \gamma_{\{59,102,211,289,357\}}w_{30}\\
&\quad + \gamma_{213}w_{31} + \gamma_{214}w_{34} + \gamma_{\{66,103,218,296,370\}}w_{35} + \gamma_{\{67,104,219,297,371\}}w_{36}\\
&\quad + \gamma_{225}w_{37} + \gamma_{226}w_{40} + \gamma_{227}w_{41} + \gamma_{228}w_{42} + \gamma_{229}w_{43} + \gamma_{230}w_{44}\\
&\quad + \gamma_{\{84,105,236,306,393\}}w_{45} + \gamma_{\{85,106,237,307,394\}}w_{46}\\
&\quad + \gamma_{\{88,107,240,310,397\}}w_{47} + \gamma_{\{91,108,243,313,400\}}w_{48} + \gamma_{433}w_{49}\\
&\quad + \gamma_{434}w_{50} + \gamma_{439}w_{51} + \gamma_{440}w_{52} + \gamma_{445}w_{53} + \gamma_{446}w_{54} + \gamma_{447}w_{55}\\
&\quad + \gamma_{448}w_{56} + \gamma_{521}w_{65} + \gamma_{522}w_{69} + \gamma_{523}w_{70} + \gamma_{545}w_{73} + \gamma_{549}w_{77}\\
&\quad + \gamma_{552}w_{79} + \gamma_{546}w_{81} + \gamma_{547}w_{82} + \gamma_{550}w_{83} + \gamma_{553}w_{84} \equiv 0,\\
p_{(2;4)}(\mathcal S) &\equiv \gamma_{\{1,55,201\}}w_{1} + \gamma_{\{3,58,203\}}w_{2} + \gamma_{\{5,65,213\}}w_{7} + \gamma_{\{7,69,222,303\}}w_{10}\\
&\quad  + \gamma_{\{8,71,224,304\}}w_{12} + \gamma_{\{9,83,225\}}w_{13} + \gamma_{\{11,87,227\}}w_{15}\\
&\quad  + \gamma_{\{13,90,229\}}w_{16} + \gamma_{\{15,93,246,323\}}w_{18} + \gamma_{\{16,95,248,324\}}w_{20}\\
&\quad  + \gamma_{\{17,97,250,325\}}w_{22} + \gamma_{\{18,99,252,326\}}w_{24} + \gamma_{207}w_{25}\\
&\quad  + \gamma_{\{205,255,436,457\}}w_{26} + \gamma_{210}w_{27} + \gamma_{\{206,257,438,459\}}w_{28}\\
&\quad  + \gamma_{217}w_{31} + \gamma_{\{215,261,442,463\}}w_{32} + \gamma_{\{216,263,444,465\}}w_{34}\\
&\quad  + \gamma_{221}w_{35} + \gamma_{223}w_{36} + \gamma_{235}w_{37} + \gamma_{\{231,269,450,469\}}w_{38}\\
&\quad  + \gamma_{\{232,271,452,471\}}w_{40} + \gamma_{239}w_{41} + \gamma_{\{233,273,454,473\}}w_{42}\\
&\quad  + \gamma_{242}w_{43} + \gamma_{\{234,275,456,475\}}w_{44} + \gamma_{245}w_{45} + \gamma_{247}w_{46} + \gamma_{249}w_{47}\\
&\quad  + \gamma_{251}w_{48} + \gamma_{435}w_{49} + \gamma_{437}w_{50} + \gamma_{441}w_{51} + \gamma_{443}w_{52} + \gamma_{449}w_{53}\\
&\quad  + \gamma_{451}w_{54} + \gamma_{453}w_{55} + \gamma_{455}w_{56} + \gamma_{521}w_{65} + \gamma_{\{519,526,532\}}w_{66}\\
&\quad  + \gamma_{\{520,528,534\}}w_{68} + \gamma_{525}w_{69} + \gamma_{527}w_{70} + \gamma_{545}w_{73}\\
&\quad  + \gamma_{\{541,556,570\}}w_{74} + \gamma_{\{542,558,572\}}w_{76} + \gamma_{549}w_{77}\\
&\quad  + \gamma_{\{543,560,574\}}w_{78} + \gamma_{552}w_{79} + \gamma_{\{544,562,576\}}w_{80} + \gamma_{555}w_{81}\\
&\quad  + \gamma_{557}w_{82} + \gamma_{559}w_{83} + \gamma_{561}w_{84} \equiv 0.
\end{align*}
From these equalities, we have
\begin{equation}\label{c431}
\gamma_t = 0 \mbox{ for } t \in \mathbb J_3 \mbox{ and } \gamma_i = \gamma_j \mbox{ for } (i,j) \in \mathbb K_3,
\end{equation}
where $\mathbb J_3 = \{$201, 202, 203, 204, 207, 210, 213, 214, 217, 221, 223, 225, 226, 227, 228, 229, 230, 235, 239, 242, 245, 247, 249, 251, 433, 434, 435, 437, 439, 440, 441, 443, 445, 446, 447, 448, 449, 451, 453, 455, 521, 522, 523, 525, 527, 545, 546, 547, 549, 550, 552, 553, 555, 557, 559, 561$\}$ and $\mathbb K_3 = \{$(1,55), (2,57), (3,58), (4,60), (5,65), (6,68), (9,83), (10,86), (11,87), (12,89), (13,90), (14,92)$\}$

Based on \eqref{c411}, \eqref{c421} and \eqref{c431}, we get
\begin{align*}\label{c44}
p_{(2;5)}(\mathcal S) &\equiv \gamma_{\{7,70\}}w_{9} + \gamma_{\{8,72\}}w_{11} + \gamma_{\{15,94\}}w_{17} + \gamma_{\{16,96\}}w_{19} + \gamma_{\{17,98\}}w_{21}\\
&\quad + \gamma_{\{18,100\}}w_{23} + \gamma_{\{205,208,256,458,461\}}w_{25} + \gamma_{209}w_{26}\\
&\quad + \gamma_{\{206,211,258,460,462\}}w_{27} + \gamma_{212}w_{28} + \gamma_{\{215,218,262,464,467\}}w_{31}\\
&\quad + \gamma_{\{216,219,264,466,468\}}w_{33} + \gamma_{220}w_{34} + \gamma_{222}w_{35} + \gamma_{224}w_{36}\\
&\quad + \gamma_{\{231,236,270,470,477\}}w_{37} + \gamma_{\{232,237,272,472,478\}}w_{39} + \gamma_{238}w_{40}\\
&\quad + \gamma_{\{233,240,274,474,479\}}w_{41} + \gamma_{241}w_{42} + \gamma_{\{234,243,276,476,480\}}w_{43}\\
&\quad + \gamma_{244}w_{44} + \gamma_{246}w_{45} + \gamma_{248}w_{46} + \gamma_{250}w_{47} + \gamma_{252}w_{48} + \gamma_{436}w_{49}\\
&\quad + \gamma_{438}w_{50} + \gamma_{442}w_{51} + \gamma_{444}w_{52} + \gamma_{450}w_{53} + \gamma_{452}w_{54} + \gamma_{454}w_{55}\\
&\quad + \gamma_{456}w_{56} + \gamma_{\{519,536\}}w_{65} + \gamma_{\{520,537\}}w_{67} + \gamma_{526}w_{69} + \gamma_{528}w_{70}\\
&\quad + \gamma_{\{541,578\}}w_{73} + \gamma_{\{542,579\}}w_{75} + \gamma_{\{543,580\}}w_{77} + \gamma_{\{544,581\}}w_{79}\\
&\quad + \gamma_{556}w_{81} + \gamma_{558}w_{82} + \gamma_{560}w_{83} + \gamma_{562}w_{84} \equiv 0,\\
p_{(3;4)}(\mathcal S) &\equiv \gamma_{\{146,152,384\}}w_{10} + \gamma_{\{147,154,385\}}w_{12} + \gamma_{\{172,186,425\}}w_{18}\\
&\quad + \gamma_{\{173,188,426\}}w_{20} + \gamma_{\{174,190,427\}}w_{22} + \gamma_{\{175,192,428\}}w_{24}\\
&\quad + \gamma_{353}w_{25} + \gamma_{\{351,354,359,491\}}w_{26} + \gamma_{356}w_{27} + \gamma_{\{352,357,361,492\}}w_{28}\\
&\quad + \gamma_{369}w_{31} + \gamma_{\{367,370,373,499\}}w_{32} + \gamma_{\{368,371,375,500\}}w_{34} + \gamma_{380}w_{35}\\
&\quad + \gamma_{382}w_{36} + \gamma_{392}w_{37} + \gamma_{\{388,393,402,511\}}w_{38} + \gamma_{\{389,394,404,512\}}w_{40}\\
&\quad + \gamma_{396}w_{41} + \gamma_{\{390,397,406,513\}}w_{42} + \gamma_{399}w_{43} + \gamma_{\{391,400,408,514\}}w_{44}\\
&\quad + \gamma_{417}w_{45} + \gamma_{419}w_{46} + \gamma_{421}w_{47} + \gamma_{423}w_{48} + \gamma_{487}w_{49} + \gamma_{489}w_{50}\\
&\quad + \gamma_{495}w_{51} + \gamma_{497}w_{52} + \gamma_{503}w_{53} + \gamma_{505}w_{54} + \gamma_{507}w_{55} + \gamma_{509}w_{56}\\
&\quad + \gamma_{\{519,536\}}w_{66} + \gamma_{\{520,537\}}w_{68} + \gamma_{532}w_{69} + \gamma_{534}w_{70} + \gamma_{\{541,578\}}w_{74}\\
&\quad + \gamma_{\{542,579\}}w_{76} + \gamma_{\{543,580\}}w_{78} + \gamma_{\{544,581\}}w_{80} + \gamma_{570}w_{81} + \gamma_{572}w_{82}\\
&\quad + \gamma_{574}w_{83} + \gamma_{576}w_{84} \equiv 0.
\end{align*}
From these equalities we have 
\begin{equation}\label{c441}
\gamma_t = 0 \mbox{ for } t \in \mathbb J_4 \mbox{ and } \gamma_i = \gamma_j \mbox{ for } (i,j) \in \mathbb K_4,
\end{equation}
where $\mathbb J_4 = \{$209, 212, 220, 222, 224, 238, 241, 244, 246, 248, 250, 252, 353, 356, 369, 380, 382, 392, 396, 399, 417, 419, 421, 423, 436, 438, 442, 444, 450, 452, 454, 456, 487, 489, 495, 497, 503, 505, 507, 509, 519, 520, 526, 528, 532, 534, 536, 537, 541, 542, 543, 544, 556, 558, 560, 562, 570, 572, 574, 576, 578, 579, 580, 581$\}$ and $\mathbb K_4 = \{$(1,285), (2,287), (3,288), (4,290), (5,295), (6,298), (7,70), (8,72), (9,305), (10,308), (11,309), (12,311), (13,312), (14,314), (15,94), (16,96), (17,98), (18,100), (146,153), (147,155), (172,187), (173,189), (174,191), (175,193), (351,360), (352,362), (367,374), (368,376), (388,403), (389,405), (390,407)$\}$.

By a similar computation using \eqref{c411}, \eqref{c421}, \eqref{c431}, \eqref{c441}, we obtain
\begin{align*}\label{c45}
p_{(1;4)}(\mathcal S) &\equiv \gamma_{1}w_{25} + \gamma_{\{53,112,255,291,327,359\}}w_{26} + \gamma_{3}w_{27} + \gamma_{\{54,114,257,293,329,361\}}w_{28}\\
&\quad + \gamma_{5}w_{31} + \gamma_{\{63,118,261,299,333,373,402\}}w_{32}\\
&\quad + \gamma_{\{64,120,263,301,335,361,375,406\}}w_{34} + \gamma_{69}w_{35} + \gamma_{71}w_{36} + \gamma_{9}w_{37}\\
&\quad + \gamma_{\{79,126,269,315,339,402\}}w_{38} + \gamma_{\{80,128,271,317,341,359,404\}}w_{40} + \gamma_{11}w_{41}\\
&\quad + \gamma_{\{81,130,273,319,343,406\}}w_{42} + \gamma_{13}w_{43} + \gamma_{\{82,132,275,321,345,361,408\}}w_{44}\\
&\quad + \gamma_{93}w_{45} + \gamma_{95}w_{46} + \gamma_{97}w_{47} + \gamma_{99}w_{48} + \gamma_{111}w_{49} + \gamma_{113}w_{50}\\
&\quad + \gamma_{\{117,359,361,408\}}w_{51} + \gamma_{\{119,359,404\}}w_{52} + \gamma_{\{125,361\}}w_{53} + \gamma_{127}w_{54}\\
&\quad + \gamma_{\{129,359\}}w_{55} + \gamma_{131}w_{56} + \gamma_{152}w_{69} + \gamma_{154}w_{70} + \gamma_{186}w_{81} + \gamma_{188}w_{82}\\
&\quad + \gamma_{190}w_{83} + \gamma_{192}w_{84} \equiv 0.\\
p_{(1;5)}(\mathcal S) &\equiv \gamma_{\{7,69,303\}}w_{9} + \gamma_{\{8,71,304\}}w_{11} + \gamma_{\{15,93,323\}}w_{17} + \gamma_{\{16,95,324\}}w_{19}\\
&\quad + \gamma_{\{17,97,325\}}w_{21} + \gamma_{\{18,99,326\}}w_{23} + \gamma_{\{53,56,101,111,256,292,328,331,351\}}w_{25}\\
&\quad + \gamma_{2}w_{26} + \gamma_{\{54,59,102,113,258,294,330,332,352\}}w_{27} + \gamma_{4}w_{28}\\
&\quad + \gamma_{\{63,66,103,117,262,300,334,337,351,367,409\}}w_{31}\\
&\quad + \gamma_{\{64,67,104,119,264,302,336,338,368,389\}}w_{33} + \gamma_{6}w_{34} + \gamma_{7}w_{35} + \gamma_{8}w_{36}\\
&\quad + \gamma_{\{79,84,105,125,270,316,340,347,352,388\}}w_{37}\\
&\quad + \gamma_{\{80,85,106,127,272,318,342,348,389\}}w_{39} + \gamma_{10}w_{40}\\
&\quad + \gamma_{\{81,88,107,129,274,320,344,349,351,390\}}w_{41} + \gamma_{12}w_{42}\\
&\quad + \gamma_{\{82,91,108,131,276,322,346,350,409\}}w_{43} + \gamma_{14}w_{44} + \gamma_{15}w_{45} + \gamma_{16}w_{46}\\
&\quad + \gamma_{17}w_{47} + \gamma_{18}w_{48} + \gamma_{112}w_{49} + \gamma_{114}w_{50} + \gamma_{\{118,352,388\}}w_{51}\\
&\quad + \gamma_{\{120,351,352,390\}}w_{52} + \gamma_{126}w_{53} + \gamma_{\{128,351\}}w_{54} + \gamma_{130}w_{55}\\
&\quad + \gamma_{\{132,352\}}w_{56} + \gamma_{\{146,152,384\}}w_{65} + \gamma_{\{147,154,385\}}w_{67} + \gamma_{146}w_{69}\\
&\quad + \gamma_{147}w_{70} + \gamma_{\{172,186,425\}}w_{73} + \gamma_{\{173,188,426\}}w_{75} + \gamma_{\{174,190,427\}}w_{77}\\
&\quad + \gamma_{\{175,192,428\}}w_{79} + \gamma_{172}w_{81} + \gamma_{173}w_{82} + \gamma_{174}w_{83} + \gamma_{175}w_{84} \equiv 0.
\end{align*}
From the above equalities we get 
\begin{equation}\label{c4511}
\gamma_t = 0 \mbox{ for } t \in \mathbb J_5 \mbox{ and } \gamma_i = \gamma_j \mbox{ for } (i,j) \in \mathbb K_5,
\end{equation}
where $\mathbb J_5 = \{$1, \ldots, 18, 55, 57, 58, 60, 65, 68, 69, 70, 71, 72, 83, 86, 87, 89, 90, 92, 93, 94, 95, 96, 97, 98, 99, 100, 111, 112, 113, 114, 126, 127, 130, 131, 146, 147, 152, 153, 154, 155, 172, 173, 174, 175, 186, \ldots, 193, 285, 287, 288, 290, 295, 298, 303, 304, 305, 308, 309, 311, 312, 314, 323, 324, 325, 326, 384, 385, 425, 426, 427, 428$\}$ and $\mathbb K_5 = \{$(125,361), (128,351), (129,359), (132,352), (391,409)$\}$.

By a direct computation using \eqref{c411}-\eqref{c4511}, we have
\begin{align*}
p_{(1;(2,3))}&(\mathcal S) \equiv \gamma_{208}w_{29} + \gamma_{211}w_{30} + \gamma_{218}w_{35} + \gamma_{219}w_{36} + \gamma_{236}w_{45} + \gamma_{237}w_{46}\\
& + \gamma_{240}w_{47} + \gamma_{243}w_{48} + \gamma_{286}w_{49} + \gamma_{289}w_{50} + \gamma_{296}w_{51} + \gamma_{297}w_{52}\\
& + \gamma_{306}w_{53} + \gamma_{307}w_{54} + \gamma_{310}w_{55} + \gamma_{313}w_{56} + \gamma_{354}w_{61} + \gamma_{357}w_{62}\\
& + \gamma_{370}w_{69} + \gamma_{371}w_{70} + \gamma_{393}w_{81} + \gamma_{394}w_{82} + \gamma_{397}w_{83} + \gamma_{400}w_{84} \equiv 0,\\
p_{(1;(2,4))}&(\mathcal S) \equiv \gamma_{\{53,101,129,205,255,291,292,327,457\}}w_{26}\\
& + \gamma_{\{54,102,125,206,257,293,294,329,459\}}w_{28}\\
& + \gamma_{\{63,103,118,215,261,299,300,333,373,402,463\}}w_{32}\\
& + \gamma_{\{64,104,120,125,216,263,301,302,335,375,406,465\}}w_{34}\\
& + \gamma_{\{79,105,231,269,315,316,339,402,469\}}w_{38}\\
& + \gamma_{\{80,106,128,129,232,271,317,318,341,404,471\}}w_{40}\\
& + \gamma_{\{81,107,233,273,319,320,343,406,473\}}w_{42}\\
& + \gamma_{\{82,108,125,132,234,275,321,322,345,408,475\}}w_{44}\\
& + \gamma_{291}w_{49} + \gamma_{293}w_{50} + \gamma_{\{117,125,129,299,408\}}w_{51} + \gamma_{\{119,129,301,404\}}w_{52}\\
& + \gamma_{315}w_{53} + \gamma_{317}w_{54} + \gamma_{319}w_{55} + \gamma_{321}w_{56} + \gamma_{129}w_{61} + \gamma_{125}w_{62}\\
& + \gamma_{373}w_{69} + \gamma_{375}w_{70} + \gamma_{402}w_{81} + \gamma_{404}w_{82} + \gamma_{406}w_{83} + \gamma_{408}w_{84} \equiv 0,\\
p_{(1;(3,4))}&(\mathcal S) \equiv \gamma_{\{205,208,256,458,461\}}w_{4} + \gamma_{\{206,211,258,460,462\}}w_{6}\\
& + \gamma_{\{215,218,262,464,467\}}w_{10} + \gamma_{\{216,219,264,466,468\}}w_{12}\\
& + \gamma_{\{231,236,270,470,477\}}w_{18} + \gamma_{\{232,237,272,472,478\}}w_{20}\\
& + \gamma_{\{233,240,274,474,479\}}w_{22} + \gamma_{\{234,243,276,476,480\}}w_{24}\\
& + \gamma_{\{53,56,128,129,255,286,291,327,328,354,457,481,491\}}w_{26}\\
& + \gamma_{\{54,59,125,132,257,289,293,329,330,357,459,482,492\}}w_{28}\\
& + \gamma_{\{255,331,457\}}w_{29} + \gamma_{\{257,332,459\}}w_{30}\\
& + \gamma_{\{63,66,118,261,296,299,333,334,367,370,373,388,393,402,463,499,511,590\}}w_{32}\\
& + \gamma_{\{64,67,120,125,132,263,297,301,335,336,357,368,371,375,390,397,406,465,492,500,513\}}w_{34}\\
& + \gamma_{\{261,337,463\}}w_{35} + \gamma_{\{263,338,465\}}w_{36}\\
& + \gamma_{\{79,84,269,306,315,339,340,388,393,402,469,483,511\}}w_{38}\\
& + \gamma_{\{80,85,129,271,307,317,341,342,354,389,394,404,471,484,491,512\}}w_{40}\\
& + \gamma_{\{81,88,273,310,319,343,344,390,397,406,473,485,513\}}w_{42}\\
& + \gamma_{\{82,91,125,275,313,321,345,346,357,391,400,408,475,486,492,514\}}w_{44}\\
& + \gamma_{\{269,347,469\}}w_{45} + \gamma_{\{271,348,471\}}w_{46} + \gamma_{\{273,349,473\}}w_{47}\\
& + \gamma_{\{275,350,475\}}w_{48} + \gamma_{327}w_{49} + \gamma_{329}w_{50}\\
& + \gamma_{\{117,125,128,129,132,333,354,357,391,400,408,491,492,514\}}w_{51}\\
& + \gamma_{\{119,128,129,335,354,389,394,404,491,512\}}w_{52} + \gamma_{\{132,339,357,492\}}w_{53}\\
& + \gamma_{341}w_{54} + \gamma_{\{128,343,354,491\}}w_{55} + \gamma_{345}w_{56} \equiv 0.
\end{align*}
From the above equalities we obtain 
\begin{equation}\label{c4512}
\gamma_t = 0 \mbox{ for } t \in \mathbb J_6 \mbox{ and } \gamma_i = \gamma_j \mbox{ for } (i,j) \in \mathbb K_6,
\end{equation}
where $\mathbb J_6 = \{$117, 119, 125, 129, 208, 211, 218, 219, 236, 237, 240, 243, 286, 289, 291, 293, 296, 297, 299, 301, 306, 307, 310, 313, 315, 317, 319, 321, 327, 329, 333, 335, 339, 341, 343, 345, 354, 357, 359, 361, 370, 371, 373, 375, 393, 394, 397, 400, 402, 404, 406, 408$\}$ and $\mathbb K_5 = \{$(53,255), (54,257), (56,101), (59,102), (66,103), (67,104), (79,269), (81,273), (84,105), (85,106), (88,107), (91,108), (128,491), (132,492), (367,499), (368,500), (388,511), (389,512), (390,513), (391,514)$\}$.
By a direct computation using \eqref{c411}-\eqref{c4511}, we have
\begin{align*}
p_{(1;(2,5))}&(\mathcal S) \equiv \gamma_{\{53,56,128,205,256,292,328,331,458,461,481\}}w_{25}\\
& + \gamma_{\{54,59,132,206,258,294,330,332,460,462,482\}}w_{27}\\
& + \gamma_{\{63,66,128,215,262,300,334,337,367,391,464,467,590\}}w_{31}\\
& + \gamma_{\{64,67,216,264,302,336,338,368,389,466,468,589\}}w_{33}\\
& + \gamma_{\{79,84,132,231,270,316,340,347,388,470,477,483\}}w_{37}\\
& + \gamma_{\{80,85,232,272,318,342,348,389,472,478,484\}}w_{39}\\
& + \gamma_{\{81,88,128,233,274,320,344,349,390,474,479,485\}}w_{41}\\
& + \gamma_{\{82,91,234,276,322,346,350,391,476,480,486\}}w_{43}\\
& + \gamma_{292}w_{49} + \gamma_{294}w_{50} + \gamma_{\{118,132,300,388\}}w_{51} + \gamma_{\{120,128,132,302,390\}}w_{52}\\
& + \gamma_{316}w_{53} + \gamma_{318}w_{54} + \gamma_{320}w_{55} + \gamma_{322}w_{56} + \gamma_{128}w_{61} + \gamma_{132}w_{62} + \gamma_{367}w_{69}\\
& + \gamma_{368}w_{70} + \gamma_{388}w_{81} + \gamma_{389}w_{82} + \gamma_{390}w_{83} + \gamma_{391}w_{84} \equiv 0,\\
p_{(1;(3,5))}&(\mathcal S) \equiv \gamma_{\{53,205,457\}}w_{3} + \gamma_{\{54,206,459\}}w_{5} + \gamma_{\{215,261,463\}}w_{9}\\
& + \gamma_{\{216,263,465\}}w_{11} + \gamma_{\{79,231,469\}}w_{17} + \gamma_{\{232,271,471\}}w_{19}\\
& + \gamma_{\{81,233,473\}}w_{21} + \gamma_{\{234,275,475\}}w_{23} + \gamma_{\{53,56,256,292,328,331,458\}}w_{25}\\
& + \gamma_{\{54,59,258,294,330,332,460\}}w_{27} + \gamma_{\{256,331,458\}}w_{29} + \gamma_{\{258,332,460\}}w_{30}\\
& + \gamma_{\{63,66,262,300,334,337,464\}}w_{31} + \gamma_{\{64,67,264,302,336,338,466\}}w_{33}\\
& + \gamma_{\{262,337,464\}}w_{35} + \gamma_{\{264,338,466\}}w_{36} + \gamma_{\{79,84,270,316,340,347,470\}}w_{37}\\
& + \gamma_{\{80,85,272,318,342,348,472\}}w_{39} + \gamma_{\{81,88,274,320,344,349,474\}}w_{41}\\
& + \gamma_{\{82,91,276,322,346,350,476\}}w_{43} + \gamma_{\{270,347,470\}}w_{45} + \gamma_{\{272,348,472\}}w_{46}\\
& + \gamma_{\{274,349,474\}}w_{47} + \gamma_{\{276,350,476\}}w_{48} + \gamma_{328}w_{49} + \gamma_{330}w_{50}\\
& + \gamma_{\{118,334\}}w_{51} + \gamma_{\{120,336\}}w_{52} + \gamma_{340}w_{53} + \gamma_{\{128,342\}}w_{54} + \gamma_{344}w_{55}\\
& + \gamma_{\{132,346\}}w_{56} \equiv 0,\\
p_{(1;(4,5))}&(\mathcal S) \equiv \gamma_{\{256,292,328,331,461,481\}}w_{25} + \gamma_{\{256,292,328,461,481\}}w_{26}\\
& + \gamma_{\{258,294,330,332,462,482\}}w_{27} + \gamma_{\{258,294,330,462,482\}}w_{28}\\
& + \gamma_{\{63,261,262,300,334,337,467,590\}}w_{31} + \gamma_{\{63,118,261,262,300,334,467,590\}}w_{32}\\
& + \gamma_{\{64,263,264,302,336,338,468,589\}}w_{33} + \gamma_{\{64,120,263,264,302,336,468,589\}}w_{34}\\
& + \gamma_{\{270,316,340,347,477,483\}}w_{37} + \gamma_{\{270,316,340,477,483\}}w_{38}\\
& + \gamma_{\{80,271,272,318,342,348,478,484\}}w_{39} + \gamma_{\{80,128,271,272,318,342,478,484\}}w_{40}\\
& + \gamma_{\{274,320,344,349,479,485\}}w_{41} + \gamma_{\{274,320,344,479,485\}}w_{42}\\
& + \gamma_{\{82,275,276,322,346,350,480,486\}}w_{43} + \gamma_{\{82,132,275,276,322,346,480,486\}}w_{44}\\
& + \gamma_{331}w_{49} + \gamma_{332}w_{50} + \gamma_{\{118,337\}}w_{51} + \gamma_{\{120,338\}}w_{52} + \gamma_{347}w_{53}\\
& + \gamma_{\{128,348\}}w_{54} + \gamma_{349}w_{55} + \gamma_{\{132,350\}}w_{56} \equiv 0.
\end{align*}
From the above equalities we get $\gamma_t =0$ for all $t, \ 1 \leqslant t \leqslant 590$. The proof is completed.
\end{proof}

\section{The lists of the admissible monomials}\label{sect5}

In this section, we list all needed admissible monomials which are used in the proofs of the main results.

Following Sum \cite{su2}, $B_4^+((3)|^d|(2)|(1)) = \{w_{d,t} : 1 \leqslant t \leqslant 88\}$, where

\medskip
\centerline{\begin{tabular}{lll}
$w_{d,1} = x_1x_2^{2^{d+2}-2}x_3^{2^d-1}x_4^{2^{d+1}-1}$&$w_{d,2} = x_1x_2^{2^{d+2}-2}x_3^{2^{d+1}-1}x_4^{2^d-1}$\cr  $w_{d,3} = x_1x_2^{2^{d+2}-1}x_3^{2^d-2}x_4^{2^{d+1}-1}$&$w_{d,4} = x_1x_2^{2^{d+2}-1}x_3^{2^d-1}x_4^{2^{d+1}-2}$\cr  $w_{d,5} = x_1x_2^{2^{d+2}-1}x_3^{2^{d+1}-2}x_4^{2^d-1}$&$w_{d,6} = x_1x_2^{2^{d+2}-1}x_3^{2^{d+1}-1}x_4^{2^d-2}$\cr  $w_{d,7} = x_1x_2^{2^d-2}x_3^{2^{d+2}-1}x_4^{2^{d+1}-1}$&$w_{d,8} = x_1x_2^{2^d-2}x_3^{2^{d+1}-1}x_4^{2^{d+2}-1}$\cr  $w_{d,9} = x_1x_2^{2^d-1}x_3^{2^{d+2}-2}x_4^{2^{d+1}-1}$&$w_{d,10} = x_1x_2^{2^d-1}x_3^{2^{d+2}-1}x_4^{2^{d+1}-2}$\cr  $w_{d,11} = x_1x_2^{2^d-1}x_3^{2^{d+1}-2}x_4^{2^{d+2}-1}$&$w_{d,12} = x_1x_2^{2^d-1}x_3^{2^{d+1}-1}x_4^{2^{d+2}-2}$\cr  $w_{d,13} = x_1x_2^{2^{d+1}-2}x_3^{2^{d+2}-1}x_4^{2^d-1}$&$w_{d,14} = x_1x_2^{2^{d+1}-2}x_3^{2^d-1}x_4^{2^{d+2}-1}$\cr  $w_{d,15} = x_1x_2^{2^{d+1}-2}x_3^{2^{d+1}-1}x_4^{3.2^d-1}$&$w_{d,16} = x_1x_2^{2^{d+1}-2}x_3^{3.2^d-1}x_4^{2^{d+1}-1}$\cr  $w_{d,17} = x_1x_2^{2^{d+1}-1}x_3^{2^{d+2}-2}x_4^{2^d-1}$&$w_{d,18} = x_1x_2^{2^{d+1}-1}x_3^{2^{d+2}-1}x_4^{2^d-2}$\cr  $w_{d,19} = x_1x_2^{2^{d+1}-1}x_3^{2^d-2}x_4^{2^{d+2}-1}$&$w_{d,20} = x_1x_2^{2^{d+1}-1}x_3^{2^d-1}x_4^{2^{d+2}-2}$\cr  $w_{d,21} = x_1x_2^{2^{d+1}-1}x_3^{2^{d+1}-2}x_4^{3.2^d-1}$&$w_{d,22} = x_1x_2^{2^{d+1}-1}x_3^{2^{d+1}-1}x_4^{3.2^d-2}$\cr  $w_{d,23} = x_1x_2^{2^{d+1}-1}x_3^{3.2^d-2}x_4^{2^{d+1}-1}$&$w_{d,24} = x_1x_2^{2^{d+1}-1}x_3^{3.2^d-1}x_4^{2^{d+1}-2}$\cr  $w_{d,25} = x_1^{3}x_2^{2^{d+2}-3}x_3^{2^d-2}x_4^{2^{d+1}-1}$&$w_{d,26} = x_1^{3}x_2^{2^{d+2}-3}x_3^{2^d-1}x_4^{2^{d+1}-2}$\cr  $w_{d,27} = x_1^{3}x_2^{2^{d+2}-3}x_3^{2^{d+1}-2}x_4^{2^d-1}$&$w_{d,28} = x_1^{3}x_2^{2^{d+2}-3}x_3^{2^{d+1}-1}x_4^{2^d-2}$\cr  $w_{d,29} = x_1^{3}x_2^{2^{d+2}-1}x_3^{2^d-3}x_4^{2^{d+1}-2}$&$w_{d,30} = x_1^{3}x_2^{2^{d+2}-1}x_3^{2^{d+1}-3}x_4^{2^d-2}$\cr  $w_{d,31} = x_1^{3}x_2^{2^d-3}x_3^{2^{d+2}-2}x_4^{2^{d+1}-1}$&$w_{d,32} = x_1^{3}x_2^{2^d-3}x_3^{2^{d+2}-1}x_4^{2^{d+1}-2}$\cr  $w_{d,33} = x_1^{3}x_2^{2^d-3}x_3^{2^{d+1}-2}x_4^{2^{d+2}-1}$&$w_{d,34} = x_1^{3}x_2^{2^d-3}x_3^{2^{d+1}-1}x_4^{2^{d+2}-2}$\cr  $w_{d,35} = x_1^{3}x_2^{2^d-1}x_3^{2^{d+2}-3}x_4^{2^{d+1}-2}$&$w_{d,36} = x_1^{3}x_2^{2^d-1}x_3^{2^{d+1}-3}x_4^{2^{d+2}-2}$\cr  $w_{d,37} = x_1^{3}x_2^{2^{d+1}-3}x_3^{2^{d+2}-2}x_4^{2^d-1}$&$w_{d,38} = x_1^{3}x_2^{2^{d+1}-3}x_3^{2^{d+2}-1}x_4^{2^d-2}$\cr  $w_{d,39} = x_1^{3}x_2^{2^{d+1}-3}x_3^{2^d-2}x_4^{2^{d+2}-1}$&$w_{d,40} = x_1^{3}x_2^{2^{d+1}-3}x_3^{2^d-1}x_4^{2^{d+2}-2}$\cr  $w_{d,41} = x_1^{3}x_2^{2^{d+1}-3}x_3^{2^{d+1}-2}x_4^{3.2^d-1}$&$w_{d,42} = x_1^{3}x_2^{2^{d+1}-3}x_3^{2^{d+1}-1}x_4^{3.2^d-2}$\cr  $w_{d,43} = x_1^{3}x_2^{2^{d+1}-3}x_3^{3.2^d-2}x_4^{2^{d+1}-1}$&$w_{d,44} = x_1^{3}x_2^{2^{d+1}-3}x_3^{3.2^d-1}x_4^{2^{d+1}-2}$\cr  $w_{d,45} = x_1^{3}x_2^{2^{d+1}-1}x_3^{2^{d+2}-3}x_4^{2^d-2}$&$w_{d,46} = x_1^{3}x_2^{2^{d+1}-1}x_3^{2^d-3}x_4^{2^{d+2}-2}$\cr  $w_{d,47} = x_1^{3}x_2^{2^{d+1}-1}x_3^{2^{d+1}-3}x_4^{3.2^d-2}$&$w_{d,48} = x_1^{3}x_2^{2^{d+1}-1}x_3^{3.2^d-3}x_4^{2^{d+1}-2}$\cr  $w_{d,49} = x_1^{7}x_2^{2^{d+2}-5}x_3^{2^d-3}x_4^{2^{d+1}-2}$&$w_{d,50} = x_1^{7}x_2^{2^{d+2}-5}x_3^{2^{d+1}-3}x_4^{2^d-2}$\cr  $w_{d,51} = x_1^{7}x_2^{2^d-5}x_3^{2^{d+2}-3}x_4^{2^{d+1}-2}$&$w_{d,52} = x_1^{7}x_2^{2^d-5}x_3^{2^{d+1}-3}x_4^{2^{d+2}-2}$\cr  $w_{d,53} = x_1^{7}x_2^{2^{d+1}-5}x_3^{2^{d+2}-3}x_4^{2^d-2}$&$w_{d,54} = x_1^{7}x_2^{2^{d+1}-5}x_3^{2^d-3}x_4^{2^{d+2}-2}$\cr  $w_{d,55} = x_1^{7}x_2^{2^{d+1}-5}x_3^{2^{d+1}-3}x_4^{3.2^d-2}$&$w_{d,56} = x_1^{7}x_2^{2^{d+1}-5}x_3^{3.2^d-3}x_4^{2^{d+1}-2}$\cr  $w_{d,57} = x_1^{2^{d+2}-1}x_2x_3^{2^d-2}x_4^{2^{d+1}-1}$&$w_{d,58} = x_1^{2^{d+2}-1}x_2x_3^{2^d-1}x_4^{2^{d+1}-2}$\cr  $w_{d,59} = x_1^{2^{d+2}-1}x_2x_3^{2^{d+1}-2}x_4^{2^d-1}$&$w_{d,60} = x_1^{2^{d+2}-1}x_2x_3^{2^{d+1}-1}x_4^{2^d-2}$\cr   $w_{d,61} = x_1^{2^{d+2}-1}x_2^{3}x_3^{2^d-3}x_4^{2^{d+1}-2}$&$w_{d,62} = x_1^{2^{d+2}-1}x_2^{3}x_3^{2^{d+1}-3}x_4^{2^d-2}$\cr  $w_{d,63} = x_1^{2^{d+2}-1}x_2^{2^d-1}x_3x_4^{2^{d+1}-2}$&$w_{d,64} = x_1^{2^{d+2}-1}x_2^{2^{d+1}-1}x_3x_4^{2^d-2}$\cr   $w_{d,65} = x_1^{2^d-1}x_2x_3^{2^{d+2}-2}x_4^{2^{d+1}-1}$&$w_{d,66} = x_1^{2^d-1}x_2x_3^{2^{d+2}-1}x_4^{2^{d+1}-2}$\cr  $w_{d,67} = x_1^{2^d-1}x_2x_3^{2^{d+1}-2}x_4^{2^{d+2}-1}$&$w_{d,68} = x_1^{2^d-1}x_2x_3^{2^{d+1}-1}x_4^{2^{d+2}-2}$\cr  $w_{d,69} = x_1^{2^d-1}x_2^{3}x_3^{2^{d+2}-3}x_4^{2^{d+1}-2}$&$w_{d,70} = x_1^{2^d-1}x_2^{3}x_3^{2^{d+1}-3}x_4^{2^{d+2}-2}$\cr  $w_{d,71} = x_1^{2^d-1}x_2^{2^{d+2}-1}x_3x_4^{2^{d+1}-2}$&$w_{d,72} = x_1^{2^d-1}x_2^{2^{d+1}-1}x_3x_4^{2^{d+2}-2}$\cr  $w_{d,73} = x_1^{2^{d+1}-1}x_2x_3^{2^{d+2}-2}x_4^{2^d-1}$&$w_{d,74} = x_1^{2^{d+1}-1}x_2x_3^{2^{d+2}-1}x_4^{2^d-2}$\cr  $w_{d,75} = x_1^{2^{d+1}-1}x_2x_3^{2^d-2}x_4^{2^{d+2}-1}$&$w_{d,76} = x_1^{2^{d+1}-1}x_2x_3^{2^d-1}x_4^{2^{d+2}-2}$\cr  $w_{d,77} = x_1^{2^{d+1}-1}x_2x_3^{2^{d+1}-2}x_4^{3.2^d-1}$&$w_{d,78} = x_1^{2^{d+1}-1}x_2x_3^{2^{d+1}-1}x_4^{3.2^d-2}$\cr  
\end{tabular}}
\centerline{\begin{tabular}{lll} 
$w_{d,79} = x_1^{2^{d+1}-1}x_2x_3^{3.2^d-2}x_4^{2^{d+1}-1}$&$w_{d,80} = x_1^{2^{d+1}-1}x_2x_3^{3.2^d-1}x_4^{2^{d+1}-2}$\cr  $w_{d,81} = x_1^{2^{d+1}-1}x_2^{3}x_3^{2^{d+2}-3}x_4^{2^d-2}$&$w_{d,82} = x_1^{2^{d+1}-1}x_2^{3}x_3^{2^d-3}x_4^{2^{d+2}-2}$\cr  $w_{d,83} = x_1^{2^{d+1}-1}x_2^{3}x_3^{2^{d+1}-3}x_4^{3.2^d-2}$&$w_{d,84} = x_1^{2^{d+1}-1}x_2^{3}x_3^{3.2^d-3}x_4^{2^{d+1}-2}$\cr  $w_{d,85} = x_1^{2^{d+1}-1}x_2^{2^{d+2}-1}x_3x_4^{2^d-2}$&$w_{d,86} = x_1^{2^{d+1}-1}x_2^{2^d-1}x_3x_4^{2^{d+2}-2}$\cr $w_{d,87} = x_1^{2^{d+1}-1}x_2^{2^{d+1}-1}x_3x_4^{3.2^d-2}$&$w_{d,88} = x_1^{2^{d+1}-1}x_2^{3.2^d-1}x_3x_4^{2^{d+1}-2}$\cr  
\end{tabular}}
 
\medskip
For $d \geqslant 4$, by using a resut in Sum \cite{su2}, we have $|B_5^0((3)|^d|(2)|(1))| = 520$.
We set $\mathcal B_d = \{x_i^{2^{d+2}-1}\theta_{J_i}(u):u \in B_4((2)|^d|(1)) \}$. From Proposition \ref{mdmo} and a result in Sum \cite{su2}, we have $|\mathcal B_d| = 130$. Then.
$B_5((3)|^d|(2)|(1)) =  B_5^0((3)|^d|(2)|(1)) \cup \mathcal B_d \cup A(d)$, where $A(d) = \{a_{d,t}: 1 \leqslant t \leqslant 590\}$ is determined as follows: 

\medskip
\centerline{\begin{tabular}{lll}
$a_{d,1} = x_1x_2x_3^{2^{d+2}-2}x_4^{2^d-2}x_5^{2^{d+1}-1}$&$a_{d,2} = x_1x_2x_3^{2^{d+2}-2}x_4^{2^d-1}x_5^{2^{d+1}-2}$\cr  $a_{d,3} = x_1x_2x_3^{2^{d+2}-2}x_4^{2^{d+1}-2}x_5^{2^d-1}$&$a_{d,4} = x_1x_2x_3^{2^{d+2}-2}x_4^{2^{d+1}-1}x_5^{2^d-2}$\cr  $a_{d,5} = x_1x_2x_3^{2^d-2}x_4^{2^{d+2}-2}x_5^{2^{d+1}-1}$&$a_{d,6} = x_1x_2x_3^{2^d-2}x_4^{2^{d+1}-1}x_5^{2^{d+2}-2}$\cr  $a_{d,7} = x_1x_2x_3^{2^d-1}x_4^{2^{d+2}-2}x_5^{2^{d+1}-2}$&$a_{d,8} = x_1x_2x_3^{2^d-1}x_4^{2^{d+1}-2}x_5^{2^{d+2}-2}$\cr  $a_{d,9} = x_1x_2x_3^{2^{d+1}-2}x_4^{2^{d+2}-2}x_5^{2^d-1}$&$a_{d,10} = x_1x_2x_3^{2^{d+1}-2}x_4^{2^d-1}x_5^{2^{d+2}-2}$\cr  $a_{d,11} = x_1x_2x_3^{2^{d+1}-2}x_4^{2^{d+1}-2}x_5^{3.2^d-1}$&$a_{d,12} = x_1x_2x_3^{2^{d+1}-2}x_4^{2^{d+1}-1}x_5^{3.2^d-2}$\cr  $a_{d,13} = x_1x_2x_3^{2^{d+1}-2}x_4^{3.2^d-2}x_5^{2^{d+1}-1}$&$a_{d,14} = x_1x_2x_3^{2^{d+1}-2}x_4^{3.2^d-1}x_5^{2^{d+1}-2}$\cr  $a_{d,15} = x_1x_2x_3^{2^{d+1}-1}x_4^{2^{d+2}-2}x_5^{2^d-2}$&$a_{d,16} = x_1x_2x_3^{2^{d+1}-1}x_4^{2^d-2}x_5^{2^{d+2}-2}$\cr  $a_{d,17} = x_1x_2x_3^{2^{d+1}-1}x_4^{2^{d+1}-2}x_5^{3.2^d-2}$&$a_{d,18} = x_1x_2x_3^{2^{d+1}-1}x_4^{3.2^d-2}x_5^{2^{d+1}-2}$\cr  $a_{d,19} = x_1x_2^{2}x_3^{2^{d+2}-4}x_4^{2^d-1}x_5^{2^{d+1}-1}$&$a_{d,20} = x_1x_2^{2}x_3^{2^{d+2}-4}x_4^{2^{d+1}-1}x_5^{2^d-1}$\cr  $a_{d,21} = x_1x_2^{2}x_3^{2^{d+2}-3}x_4^{2^d-2}x_5^{2^{d+1}-1}$&$a_{d,22} = x_1x_2^{2}x_3^{2^{d+2}-3}x_4^{2^d-1}x_5^{2^{d+1}-2}$\cr  $a_{d,23} = x_1x_2^{2}x_3^{2^{d+2}-3}x_4^{2^{d+1}-2}x_5^{2^d-1}$&$a_{d,24} = x_1x_2^{2}x_3^{2^{d+2}-3}x_4^{2^{d+1}-1}x_5^{2^d-2}$\cr  $a_{d,25} = x_1x_2^{2}x_3^{2^d-3}x_4^{2^{d+2}-2}x_5^{2^{d+1}-1}$&$a_{d,26} = x_1x_2^{2}x_3^{2^d-3}x_4^{2^{d+1}-1}x_5^{2^{d+2}-2}$\cr  $a_{d,27} = x_1x_2^{2}x_3^{2^d-1}x_4^{2^{d+2}-4}x_5^{2^{d+1}-1}$&$a_{d,28} = x_1x_2^{2}x_3^{2^d-1}x_4^{2^{d+2}-3}x_5^{2^{d+1}-2}$\cr  $a_{d,29} = x_1x_2^{2}x_3^{2^d-1}x_4^{2^{d+1}-3}x_5^{2^{d+2}-2}$&$a_{d,30} = x_1x_2^{2}x_3^{2^d-1}x_4^{2^{d+1}-1}x_5^{2^{d+2}-4}$\cr  $a_{d,31} = x_1x_2^{2}x_3^{2^{d+1}-4}x_4^{2^{d+1}-1}x_5^{3.2^d-1}$&$a_{d,32} = x_1x_2^{2}x_3^{2^{d+1}-4}x_4^{3.2^d-1}x_5^{2^{d+1}-1}$\cr  $a_{d,33} = x_1x_2^{2}x_3^{2^{d+1}-3}x_4^{2^{d+2}-2}x_5^{2^d-1}$&$a_{d,34} = x_1x_2^{2}x_3^{2^{d+1}-3}x_4^{2^d-1}x_5^{2^{d+2}-2}$\cr  $a_{d,35} = x_1x_2^{2}x_3^{2^{d+1}-3}x_4^{2^{d+1}-2}x_5^{3.2^d-1}$&$a_{d,36} = x_1x_2^{2}x_3^{2^{d+1}-3}x_4^{2^{d+1}-1}x_5^{3.2^d-2}$\cr  $a_{d,37} = x_1x_2^{2}x_3^{2^{d+1}-3}x_4^{3.2^d-2}x_5^{2^{d+1}-1}$&$a_{d,38} = x_1x_2^{2}x_3^{2^{d+1}-3}x_4^{3.2^d-1}x_5^{2^{d+1}-2}$\cr  $a_{d,39} = x_1x_2^{2}x_3^{2^{d+1}-1}x_4^{2^{d+2}-4}x_5^{2^d-1}$&$a_{d,40} = x_1x_2^{2}x_3^{2^{d+1}-1}x_4^{2^{d+2}-3}x_5^{2^d-2}$\cr  $a_{d,41} = x_1x_2^{2}x_3^{2^{d+1}-1}x_4^{2^d-3}x_5^{2^{d+2}-2}$&$a_{d,42} = x_1x_2^{2}x_3^{2^{d+1}-1}x_4^{2^d-1}x_5^{2^{d+2}-4}$\cr  $a_{d,43} = x_1x_2^{2}x_3^{2^{d+1}-1}x_4^{2^{d+1}-4}x_5^{3.2^d-1}$&$a_{d,44} = x_1x_2^{2}x_3^{2^{d+1}-1}x_4^{2^{d+1}-3}x_5^{3.2^d-2}$\cr  $a_{d,45} = x_1x_2^{2}x_3^{2^{d+1}-1}x_4^{2^{d+1}-1}x_5^{3.2^d-4}$&$a_{d,46} = x_1x_2^{2}x_3^{2^{d+1}-1}x_4^{3.2^d-4}x_5^{2^{d+1}-1}$\cr  $a_{d,47} = x_1x_2^{2}x_3^{2^{d+1}-1}x_4^{3.2^d-3}x_5^{2^{d+1}-2}$&$a_{d,48} = x_1x_2^{2}x_3^{2^{d+1}-1}x_4^{3.2^d-1}x_5^{2^{d+1}-4}$\cr  $a_{d,49} = x_1x_2^{3}x_3^{2^{d+2}-4}x_4^{2^d-2}x_5^{2^{d+1}-1}$&$a_{d,50} = x_1x_2^{3}x_3^{2^{d+2}-4}x_4^{2^d-1}x_5^{2^{d+1}-2}$\cr  $a_{d,51} = x_1x_2^{3}x_3^{2^{d+2}-4}x_4^{2^{d+1}-2}x_5^{2^d-1}$&$a_{d,52} = x_1x_2^{3}x_3^{2^{d+2}-4}x_4^{2^{d+1}-1}x_5^{2^d-2}$\cr  $a_{d,53} = x_1x_2^{3}x_3^{2^{d+2}-3}x_4^{2^d-2}x_5^{2^{d+1}-2}$&$a_{d,54} = x_1x_2^{3}x_3^{2^{d+2}-3}x_4^{2^{d+1}-2}x_5^{2^d-2}$\cr  $a_{d,55} = x_1x_2^{3}x_3^{2^{d+2}-2}x_4^{2^d-4}x_5^{2^{d+1}-1}$&$a_{d,56} = x_1x_2^{3}x_3^{2^{d+2}-2}x_4^{2^d-3}x_5^{2^{d+1}-2}$\cr  $a_{d,57} = x_1x_2^{3}x_3^{2^{d+2}-2}x_4^{2^d-1}x_5^{2^{d+1}-4}$&$a_{d,58} = x_1x_2^{3}x_3^{2^{d+2}-2}x_4^{2^{d+1}-4}x_5^{2^d-1}$\cr  $a_{d,59} = x_1x_2^{3}x_3^{2^{d+2}-2}x_4^{2^{d+1}-3}x_5^{2^d-2}$&$a_{d,60} = x_1x_2^{3}x_3^{2^{d+2}-2}x_4^{2^{d+1}-1}x_5^{2^d-4}$\cr  
\end{tabular}}
\centerline{\begin{tabular}{lll} 
$a_{d,61} = x_1x_2^{3}x_3^{2^d-4}x_4^{2^{d+2}-2}x_5^{2^{d+1}-1}$&$a_{d,62} = x_1x_2^{3}x_3^{2^d-4}x_4^{2^{d+1}-1}x_5^{2^{d+2}-2}$\cr  $a_{d,63} = x_1x_2^{3}x_3^{2^d-3}x_4^{2^{d+2}-2}x_5^{2^{d+1}-2}$&$a_{d,64} = x_1x_2^{3}x_3^{2^d-3}x_4^{2^{d+1}-2}x_5^{2^{d+2}-2}$\cr  $a_{d,65} = x_1x_2^{3}x_3^{2^d-2}x_4^{2^{d+2}-4}x_5^{2^{d+1}-1}$&$a_{d,66} = x_1x_2^{3}x_3^{2^d-2}x_4^{2^{d+2}-3}x_5^{2^{d+1}-2}$\cr  $a_{d,67} = x_1x_2^{3}x_3^{2^d-2}x_4^{2^{d+1}-3}x_5^{2^{d+2}-2}$&$a_{d,68} = x_1x_2^{3}x_3^{2^d-2}x_4^{2^{d+1}-1}x_5^{2^{d+2}-4}$\cr  $a_{d,69} = x_1x_2^{3}x_3^{2^d-1}x_4^{2^{d+2}-4}x_5^{2^{d+1}-2}$&$a_{d,70} = x_1x_2^{3}x_3^{2^d-1}x_4^{2^{d+2}-2}x_5^{2^{d+1}-4}$\cr  $a_{d,71} = x_1x_2^{3}x_3^{2^d-1}x_4^{2^{d+1}-4}x_5^{2^{d+2}-2}$&$a_{d,72} = x_1x_2^{3}x_3^{2^d-1}x_4^{2^{d+1}-2}x_5^{2^{d+2}-4}$\cr  $a_{d,73} = x_1x_2^{3}x_3^{2^{d+1}-4}x_4^{2^{d+2}-2}x_5^{2^d-1}$&$a_{d,74} = x_1x_2^{3}x_3^{2^{d+1}-4}x_4^{2^d-1}x_5^{2^{d+2}-2}$\cr  $a_{d,75} = x_1x_2^{3}x_3^{2^{d+1}-4}x_4^{2^{d+1}-2}x_5^{3.2^d-1}$&$a_{d,76} = x_1x_2^{3}x_3^{2^{d+1}-4}x_4^{2^{d+1}-1}x_5^{3.2^d-2}$\cr  $a_{d,77} = x_1x_2^{3}x_3^{2^{d+1}-4}x_4^{3.2^d-2}x_5^{2^{d+1}-1}$&$a_{d,78} = x_1x_2^{3}x_3^{2^{d+1}-4}x_4^{3.2^d-1}x_5^{2^{d+1}-2}$\cr  $a_{d,79} = x_1x_2^{3}x_3^{2^{d+1}-3}x_4^{2^{d+2}-2}x_5^{2^d-2}$&$a_{d,80} = x_1x_2^{3}x_3^{2^{d+1}-3}x_4^{2^d-2}x_5^{2^{d+2}-2}$\cr  $a_{d,81} = x_1x_2^{3}x_3^{2^{d+1}-3}x_4^{2^{d+1}-2}x_5^{3.2^d-2}$&$a_{d,82} = x_1x_2^{3}x_3^{2^{d+1}-3}x_4^{3.2^d-2}x_5^{2^{d+1}-2}$\cr  $a_{d,83} = x_1x_2^{3}x_3^{2^{d+1}-2}x_4^{2^{d+2}-4}x_5^{2^d-1}$&$a_{d,84} = x_1x_2^{3}x_3^{2^{d+1}-2}x_4^{2^{d+2}-3}x_5^{2^d-2}$\cr  $a_{d,85} = x_1x_2^{3}x_3^{2^{d+1}-2}x_4^{2^d-3}x_5^{2^{d+2}-2}$&$a_{d,86} = x_1x_2^{3}x_3^{2^{d+1}-2}x_4^{2^d-1}x_5^{2^{d+2}-4}$\cr  $a_{d,87} = x_1x_2^{3}x_3^{2^{d+1}-2}x_4^{2^{d+1}-4}x_5^{3.2^d-1}$&$a_{d,88} = x_1x_2^{3}x_3^{2^{d+1}-2}x_4^{2^{d+1}-3}x_5^{3.2^d-2}$\cr  $a_{d,89} = x_1x_2^{3}x_3^{2^{d+1}-2}x_4^{2^{d+1}-1}x_5^{3.2^d-4}$&$a_{d,90} = x_1x_2^{3}x_3^{2^{d+1}-2}x_4^{3.2^d-4}x_5^{2^{d+1}-1}$\cr  $a_{d,91} = x_1x_2^{3}x_3^{2^{d+1}-2}x_4^{3.2^d-3}x_5^{2^{d+1}-2}$&$a_{d,92} = x_1x_2^{3}x_3^{2^{d+1}-2}x_4^{3.2^d-1}x_5^{2^{d+1}-4}$\cr  $a_{d,93} = x_1x_2^{3}x_3^{2^{d+1}-1}x_4^{2^{d+2}-4}x_5^{2^d-2}$&$a_{d,94} = x_1x_2^{3}x_3^{2^{d+1}-1}x_4^{2^{d+2}-2}x_5^{2^d-4}$\cr  $a_{d,95} = x_1x_2^{3}x_3^{2^{d+1}-1}x_4^{2^d-4}x_5^{2^{d+2}-2}$&$a_{d,96} = x_1x_2^{3}x_3^{2^{d+1}-1}x_4^{2^d-2}x_5^{2^{d+2}-4}$\cr  $a_{d,97} = x_1x_2^{3}x_3^{2^{d+1}-1}x_4^{2^{d+1}-4}x_5^{3.2^d-2}$&$a_{d,98} = x_1x_2^{3}x_3^{2^{d+1}-1}x_4^{2^{d+1}-2}x_5^{3.2^d-4}$\cr  $a_{d,99} = x_1x_2^{3}x_3^{2^{d+1}-1}x_4^{3.2^d-4}x_5^{2^{d+1}-2}$&$a_{d,100} = x_1x_2^{3}x_3^{2^{d+1}-1}x_4^{3.2^d-2}x_5^{2^{d+1}-4}$\cr  $a_{d,101} = x_1x_2^{6}x_3^{2^{d+2}-5}x_4^{2^d-3}x_5^{2^{d+1}-2}$&$a_{d,102} = x_1x_2^{6}x_3^{2^{d+2}-5}x_4^{2^{d+1}-3}x_5^{2^d-2}$\cr  $a_{d,103} = x_1x_2^{6}x_3^{2^d-5}x_4^{2^{d+2}-3}x_5^{2^{d+1}-2}$&$a_{d,104} = x_1x_2^{6}x_3^{2^d-5}x_4^{2^{d+1}-3}x_5^{2^{d+2}-2}$\cr  $a_{d,105} = x_1x_2^{6}x_3^{2^{d+1}-5}x_4^{2^{d+2}-3}x_5^{2^d-2}$&$a_{d,106} = x_1x_2^{6}x_3^{2^{d+1}-5}x_4^{2^d-3}x_5^{2^{d+2}-2}$\cr  $a_{d,107} = x_1x_2^{6}x_3^{2^{d+1}-5}x_4^{2^{d+1}-3}x_5^{3.2^d-2}$&$a_{d,108} = x_1x_2^{6}x_3^{2^{d+1}-5}x_4^{3.2^d-3}x_5^{2^{d+1}-2}$\cr  $a_{d,109} = x_1x_2^{7}x_3^{2^{d+2}-6}x_4^{2^d-3}x_5^{2^{d+1}-2}$&$a_{d,110} = x_1x_2^{7}x_3^{2^{d+2}-6}x_4^{2^{d+1}-3}x_5^{2^d-2}$\cr  $a_{d,111} = x_1x_2^{7}x_3^{2^{d+2}-5}x_4^{2^d-4}x_5^{2^{d+1}-2}$&$a_{d,112} = x_1x_2^{7}x_3^{2^{d+2}-5}x_4^{2^d-2}x_5^{2^{d+1}-4}$\cr  $a_{d,113} = x_1x_2^{7}x_3^{2^{d+2}-5}x_4^{2^{d+1}-4}x_5^{2^d-2}$&$a_{d,114} = x_1x_2^{7}x_3^{2^{d+2}-5}x_4^{2^{d+1}-2}x_5^{2^d-4}$\cr  $a_{d,115} = x_1x_2^{7}x_3^{2^d-6}x_4^{2^{d+2}-3}x_5^{2^{d+1}-2}$&$a_{d,116} = x_1x_2^{7}x_3^{2^d-6}x_4^{2^{d+1}-3}x_5^{2^{d+2}-2}$\cr  $a_{d,117} = x_1x_2^{7}x_3^{2^d-5}x_4^{2^{d+2}-4}x_5^{2^{d+1}-2}$&$a_{d,118} = x_1x_2^{7}x_3^{2^d-5}x_4^{2^{d+2}-2}x_5^{2^{d+1}-4}$\cr  $a_{d,119} = x_1x_2^{7}x_3^{2^d-5}x_4^{2^{d+1}-4}x_5^{2^{d+2}-2}$&$a_{d,120} = x_1x_2^{7}x_3^{2^d-5}x_4^{2^{d+1}-2}x_5^{2^{d+2}-4}$\cr  $a_{d,121} = x_1x_2^{7}x_3^{2^{d+1}-6}x_4^{2^{d+2}-3}x_5^{2^d-2}$&$a_{d,122} = x_1x_2^{7}x_3^{2^{d+1}-6}x_4^{2^d-3}x_5^{2^{d+2}-2}$\cr  $a_{d,123} = x_1x_2^{7}x_3^{2^{d+1}-6}x_4^{2^{d+1}-3}x_5^{3.2^d-2}$&$a_{d,124} = x_1x_2^{7}x_3^{2^{d+1}-6}x_4^{3.2^d-3}x_5^{2^{d+1}-2}$\cr  $a_{d,125} = x_1x_2^{7}x_3^{2^{d+1}-5}x_4^{2^{d+2}-4}x_5^{2^d-2}$&$a_{d,126} = x_1x_2^{7}x_3^{2^{d+1}-5}x_4^{2^{d+2}-2}x_5^{2^d-4}$\cr  $a_{d,127} = x_1x_2^{7}x_3^{2^{d+1}-5}x_4^{2^d-4}x_5^{2^{d+2}-2}$&$a_{d,128} = x_1x_2^{7}x_3^{2^{d+1}-5}x_4^{2^d-2}x_5^{2^{d+2}-4}$\cr  $a_{d,129} = x_1x_2^{7}x_3^{2^{d+1}-5}x_4^{2^{d+1}-4}x_5^{3.2^d-2}$&$a_{d,130} = x_1x_2^{7}x_3^{2^{d+1}-5}x_4^{2^{d+1}-2}x_5^{3.2^d-4}$\cr  $a_{d,131} = x_1x_2^{7}x_3^{2^{d+1}-5}x_4^{3.2^d-4}x_5^{2^{d+1}-2}$&$a_{d,132} = x_1x_2^{7}x_3^{2^{d+1}-5}x_4^{3.2^d-2}x_5^{2^{d+1}-4}$\cr  $a_{d,133} = x_1x_2^{2^{d+2}-2}x_3x_4^{2^d-2}x_5^{2^{d+1}-1}$&$a_{d,134} = x_1x_2^{2^{d+2}-2}x_3x_4^{2^d-1}x_5^{2^{d+1}-2}$\cr  $a_{d,135} = x_1x_2^{2^{d+2}-2}x_3x_4^{2^{d+1}-2}x_5^{2^d-1}$&$a_{d,136} = x_1x_2^{2^{d+2}-2}x_3x_4^{2^{d+1}-1}x_5^{2^d-2}$\cr  $a_{d,137} = x_1x_2^{2^{d+2}-2}x_3^{3}x_4^{2^d-3}x_5^{2^{d+1}-2}$&$a_{d,138} = x_1x_2^{2^{d+2}-2}x_3^{3}x_4^{2^{d+1}-3}x_5^{2^d-2}$\cr  $a_{d,139} = x_1x_2^{2^{d+2}-2}x_3^{2^d-1}x_4x_5^{2^{d+1}-2}$&$a_{d,140} = x_1x_2^{2^{d+2}-2}x_3^{2^{d+1}-1}x_4x_5^{2^d-2}$\cr  $a_{d,141} = x_1x_2^{2^d-2}x_3x_4^{2^{d+2}-2}x_5^{2^{d+1}-1}$&$a_{d,142} = x_1x_2^{2^d-2}x_3x_4^{2^{d+1}-1}x_5^{2^{d+2}-2}$\cr  $a_{d,143} = x_1x_2^{2^d-2}x_3^{3}x_4^{2^{d+2}-3}x_5^{2^{d+1}-2}$&$a_{d,144} = x_1x_2^{2^d-2}x_3^{3}x_4^{2^{d+1}-3}x_5^{2^{d+2}-2}$\cr  
\end{tabular}}
\centerline{\begin{tabular}{lll} 
$a_{d,145} = x_1x_2^{2^d-2}x_3^{2^{d+1}-1}x_4x_5^{2^{d+2}-2}$&$a_{d,146} = x_1x_2^{2^d-1}x_3x_4^{2^{d+2}-2}x_5^{2^{d+1}-2}$\cr  $a_{d,147} = x_1x_2^{2^d-1}x_3x_4^{2^{d+1}-2}x_5^{2^{d+2}-2}$&$a_{d,148} = x_1x_2^{2^d-1}x_3^{2}x_4^{2^{d+2}-4}x_5^{2^{d+1}-1}$\cr  $a_{d,149} = x_1x_2^{2^d-1}x_3^{2}x_4^{2^{d+2}-3}x_5^{2^{d+1}-2}$&$a_{d,150} = x_1x_2^{2^d-1}x_3^{2}x_4^{2^{d+1}-3}x_5^{2^{d+2}-2}$\cr  $a_{d,151} = x_1x_2^{2^d-1}x_3^{2}x_4^{2^{d+1}-1}x_5^{2^{d+2}-4}$&$a_{d,152} = x_1x_2^{2^d-1}x_3^{3}x_4^{2^{d+2}-4}x_5^{2^{d+1}-2}$\cr  $a_{d,153} = x_1x_2^{2^d-1}x_3^{3}x_4^{2^{d+2}-2}x_5^{2^{d+1}-4}$&$a_{d,154} = x_1x_2^{2^d-1}x_3^{3}x_4^{2^{d+1}-4}x_5^{2^{d+2}-2}$\cr  $a_{d,155} = x_1x_2^{2^d-1}x_3^{3}x_4^{2^{d+1}-2}x_5^{2^{d+2}-4}$&$a_{d,156} = x_1x_2^{2^d-1}x_3^{2^{d+2}-2}x_4x_5^{2^{d+1}-2}$\cr  $a_{d,157} = x_1x_2^{2^d-1}x_3^{2^{d+1}-2}x_4x_5^{2^{d+2}-2}$&$a_{d,158} = x_1x_2^{2^d-1}x_3^{2^{d+1}-1}x_4^{2}x_5^{2^{d+2}-4}$\cr  $a_{d,159} = x_1x_2^{2^{d+1}-2}x_3x_4^{2^{d+2}-2}x_5^{2^d-1}$&$a_{d,160} = x_1x_2^{2^{d+1}-2}x_3x_4^{2^d-1}x_5^{2^{d+2}-2}$\cr  $a_{d,161} = x_1x_2^{2^{d+1}-2}x_3x_4^{2^{d+1}-2}x_5^{3.2^d-1}$&$a_{d,162} = x_1x_2^{2^{d+1}-2}x_3x_4^{2^{d+1}-1}x_5^{3.2^d-2}$\cr  $a_{d,163} = x_1x_2^{2^{d+1}-2}x_3x_4^{3.2^d-2}x_5^{2^{d+1}-1}$&$a_{d,164} = x_1x_2^{2^{d+1}-2}x_3x_4^{3.2^d-1}x_5^{2^{d+1}-2}$\cr  $a_{d,165} = x_1x_2^{2^{d+1}-2}x_3^{3}x_4^{2^{d+2}-3}x_5^{2^d-2}$&$a_{d,166} = x_1x_2^{2^{d+1}-2}x_3^{3}x_4^{2^d-3}x_5^{2^{d+2}-2}$\cr  $a_{d,167} = x_1x_2^{2^{d+1}-2}x_3^{3}x_4^{2^{d+1}-3}x_5^{3.2^d-2}$&$a_{d,168} = x_1x_2^{2^{d+1}-2}x_3^{3}x_4^{3.2^d-3}x_5^{2^{d+1}-2}$\cr  $a_{d,169} = x_1x_2^{2^{d+1}-2}x_3^{2^d-1}x_4x_5^{2^{d+2}-2}$&$a_{d,170} = x_1x_2^{2^{d+1}-2}x_3^{2^{d+1}-1}x_4x_5^{3.2^d-2}$\cr  $a_{d,171} = x_1x_2^{2^{d+1}-2}x_3^{3.2^d-1}x_4x_5^{2^{d+1}-2}$&$a_{d,172} = x_1x_2^{2^{d+1}-1}x_3x_4^{2^{d+2}-2}x_5^{2^d-2}$\cr  $a_{d,173} = x_1x_2^{2^{d+1}-1}x_3x_4^{2^d-2}x_5^{2^{d+2}-2}$&$a_{d,174} = x_1x_2^{2^{d+1}-1}x_3x_4^{2^{d+1}-2}x_5^{3.2^d-2}$\cr  $a_{d,175} = x_1x_2^{2^{d+1}-1}x_3x_4^{3.2^d-2}x_5^{2^{d+1}-2}$&$a_{d,176} = x_1x_2^{2^{d+1}-1}x_3^{2}x_4^{2^{d+2}-4}x_5^{2^d-1}$\cr  $a_{d,177} = x_1x_2^{2^{d+1}-1}x_3^{2}x_4^{2^{d+2}-3}x_5^{2^d-2}$&$a_{d,178} = x_1x_2^{2^{d+1}-1}x_3^{2}x_4^{2^d-3}x_5^{2^{d+2}-2}$\cr  $a_{d,179} = x_1x_2^{2^{d+1}-1}x_3^{2}x_4^{2^d-1}x_5^{2^{d+2}-4}$&$a_{d,180} = x_1x_2^{2^{d+1}-1}x_3^{2}x_4^{2^{d+1}-4}x_5^{3.2^d-1}$\cr  $a_{d,181} = x_1x_2^{2^{d+1}-1}x_3^{2}x_4^{2^{d+1}-3}x_5^{3.2^d-2}$&$a_{d,182} = x_1x_2^{2^{d+1}-1}x_3^{2}x_4^{2^{d+1}-1}x_5^{3.2^d-4}$\cr  $a_{d,183} = x_1x_2^{2^{d+1}-1}x_3^{2}x_4^{3.2^d-4}x_5^{2^{d+1}-1}$&$a_{d,184} = x_1x_2^{2^{d+1}-1}x_3^{2}x_4^{3.2^d-3}x_5^{2^{d+1}-2}$\cr  $a_{d,185} = x_1x_2^{2^{d+1}-1}x_3^{2}x_4^{3.2^d-1}x_5^{2^{d+1}-4}$&$a_{d,186} = x_1x_2^{2^{d+1}-1}x_3^{3}x_4^{2^{d+2}-4}x_5^{2^d-2}$\cr  $a_{d,187} = x_1x_2^{2^{d+1}-1}x_3^{3}x_4^{2^{d+2}-2}x_5^{2^d-4}$&$a_{d,188} = x_1x_2^{2^{d+1}-1}x_3^{3}x_4^{2^d-4}x_5^{2^{d+2}-2}$\cr  $a_{d,189} = x_1x_2^{2^{d+1}-1}x_3^{3}x_4^{2^d-2}x_5^{2^{d+2}-4}$&$a_{d,190} = x_1x_2^{2^{d+1}-1}x_3^{3}x_4^{2^{d+1}-4}x_5^{3.2^d-2}$\cr  $a_{d,191} = x_1x_2^{2^{d+1}-1}x_3^{3}x_4^{2^{d+1}-2}x_5^{3.2^d-4}$&$a_{d,192} = x_1x_2^{2^{d+1}-1}x_3^{3}x_4^{3.2^d-4}x_5^{2^{d+1}-2}$\cr  $a_{d,193} = x_1x_2^{2^{d+1}-1}x_3^{3}x_4^{3.2^d-2}x_5^{2^{d+1}-4}$&$a_{d,194} = x_1x_2^{2^{d+1}-1}x_3^{2^{d+2}-2}x_4x_5^{2^d-2}$\cr  $a_{d,195} = x_1x_2^{2^{d+1}-1}x_3^{2^d-2}x_4x_5^{2^{d+2}-2}$&$a_{d,196} = x_1x_2^{2^{d+1}-1}x_3^{2^d-1}x_4^{2}x_5^{2^{d+2}-4}$\cr  $a_{d,197} = x_1x_2^{2^{d+1}-1}x_3^{2^{d+1}-2}x_4x_5^{3.2^d-2}$&$a_{d,198} = x_1x_2^{2^{d+1}-1}x_3^{2^{d+1}-1}x_4^{2}x_5^{3.2^d-4}$\cr  $a_{d,199} = x_1x_2^{2^{d+1}-1}x_3^{3.2^d-2}x_4x_5^{2^{d+1}-2}$&$a_{d,200} = x_1x_2^{2^{d+1}-1}x_3^{3.2^d-1}x_4^{2}x_5^{2^{d+1}-4}$\cr  $a_{d,201} = x_1^{3}x_2x_3^{2^{d+2}-4}x_4^{2^d-2}x_5^{2^{d+1}-1}$&$a_{d,202} = x_1^{3}x_2x_3^{2^{d+2}-4}x_4^{2^d-1}x_5^{2^{d+1}-2}$\cr  $a_{d,203} = x_1^{3}x_2x_3^{2^{d+2}-4}x_4^{2^{d+1}-2}x_5^{2^d-1}$&$a_{d,204} = x_1^{3}x_2x_3^{2^{d+2}-4}x_4^{2^{d+1}-1}x_5^{2^d-2}$\cr  $a_{d,205} = x_1^{3}x_2x_3^{2^{d+2}-3}x_4^{2^d-2}x_5^{2^{d+1}-2}$&$a_{d,206} = x_1^{3}x_2x_3^{2^{d+2}-3}x_4^{2^{d+1}-2}x_5^{2^d-2}$\cr  $a_{d,207} = x_1^{3}x_2x_3^{2^{d+2}-2}x_4^{2^d-4}x_5^{2^{d+1}-1}$&$a_{d,208} = x_1^{3}x_2x_3^{2^{d+2}-2}x_4^{2^d-3}x_5^{2^{d+1}-2}$\cr  $a_{d,209} = x_1^{3}x_2x_3^{2^{d+2}-2}x_4^{2^d-1}x_5^{2^{d+1}-4}$&$a_{d,210} = x_1^{3}x_2x_3^{2^{d+2}-2}x_4^{2^{d+1}-4}x_5^{2^d-1}$\cr  $a_{d,211} = x_1^{3}x_2x_3^{2^{d+2}-2}x_4^{2^{d+1}-3}x_5^{2^d-2}$&$a_{d,212} = x_1^{3}x_2x_3^{2^{d+2}-2}x_4^{2^{d+1}-1}x_5^{2^d-4}$\cr  $a_{d,213} = x_1^{3}x_2x_3^{2^d-4}x_4^{2^{d+2}-2}x_5^{2^{d+1}-1}$&$a_{d,214} = x_1^{3}x_2x_3^{2^d-4}x_4^{2^{d+1}-1}x_5^{2^{d+2}-2}$\cr  $a_{d,215} = x_1^{3}x_2x_3^{2^d-3}x_4^{2^{d+2}-2}x_5^{2^{d+1}-2}$&$a_{d,216} = x_1^{3}x_2x_3^{2^d-3}x_4^{2^{d+1}-2}x_5^{2^{d+2}-2}$\cr  $a_{d,217} = x_1^{3}x_2x_3^{2^d-2}x_4^{2^{d+2}-4}x_5^{2^{d+1}-1}$&$a_{d,218} = x_1^{3}x_2x_3^{2^d-2}x_4^{2^{d+2}-3}x_5^{2^{d+1}-2}$\cr  $a_{d,219} = x_1^{3}x_2x_3^{2^d-2}x_4^{2^{d+1}-3}x_5^{2^{d+2}-2}$&$a_{d,220} = x_1^{3}x_2x_3^{2^d-2}x_4^{2^{d+1}-1}x_5^{2^{d+2}-4}$\cr  $a_{d,221} = x_1^{3}x_2x_3^{2^d-1}x_4^{2^{d+2}-4}x_5^{2^{d+1}-2}$&$a_{d,222} = x_1^{3}x_2x_3^{2^d-1}x_4^{2^{d+2}-2}x_5^{2^{d+1}-4}$\cr  $a_{d,223} = x_1^{3}x_2x_3^{2^d-1}x_4^{2^{d+1}-4}x_5^{2^{d+2}-2}$&$a_{d,224} = x_1^{3}x_2x_3^{2^d-1}x_4^{2^{d+1}-2}x_5^{2^{d+2}-4}$\cr  
\end{tabular}}
\centerline{\begin{tabular}{lll} 
$a_{d,225} = x_1^{3}x_2x_3^{2^{d+1}-4}x_4^{2^{d+2}-2}x_5^{2^d-1}$&$a_{d,226} = x_1^{3}x_2x_3^{2^{d+1}-4}x_4^{2^d-1}x_5^{2^{d+2}-2}$\cr  $a_{d,227} = x_1^{3}x_2x_3^{2^{d+1}-4}x_4^{2^{d+1}-2}x_5^{3.2^d-1}$&$a_{d,228} = x_1^{3}x_2x_3^{2^{d+1}-4}x_4^{2^{d+1}-1}x_5^{3.2^d-2}$\cr  $a_{d,229} = x_1^{3}x_2x_3^{2^{d+1}-4}x_4^{3.2^d-2}x_5^{2^{d+1}-1}$&$a_{d,230} = x_1^{3}x_2x_3^{2^{d+1}-4}x_4^{3.2^d-1}x_5^{2^{d+1}-2}$\cr  $a_{d,231} = x_1^{3}x_2x_3^{2^{d+1}-3}x_4^{2^{d+2}-2}x_5^{2^d-2}$&$a_{d,232} = x_1^{3}x_2x_3^{2^{d+1}-3}x_4^{2^d-2}x_5^{2^{d+2}-2}$\cr  $a_{d,233} = x_1^{3}x_2x_3^{2^{d+1}-3}x_4^{2^{d+1}-2}x_5^{3.2^d-2}$&$a_{d,234} = x_1^{3}x_2x_3^{2^{d+1}-3}x_4^{3.2^d-2}x_5^{2^{d+1}-2}$\cr  $a_{d,235} = x_1^{3}x_2x_3^{2^{d+1}-2}x_4^{2^{d+2}-4}x_5^{2^d-1}$&$a_{d,236} = x_1^{3}x_2x_3^{2^{d+1}-2}x_4^{2^{d+2}-3}x_5^{2^d-2}$\cr  $a_{d,237} = x_1^{3}x_2x_3^{2^{d+1}-2}x_4^{2^d-3}x_5^{2^{d+2}-2}$&$a_{d,238} = x_1^{3}x_2x_3^{2^{d+1}-2}x_4^{2^d-1}x_5^{2^{d+2}-4}$\cr  $a_{d,239} = x_1^{3}x_2x_3^{2^{d+1}-2}x_4^{2^{d+1}-4}x_5^{3.2^d-1}$&$a_{d,240} = x_1^{3}x_2x_3^{2^{d+1}-2}x_4^{2^{d+1}-3}x_5^{3.2^d-2}$\cr  $a_{d,241} = x_1^{3}x_2x_3^{2^{d+1}-2}x_4^{2^{d+1}-1}x_5^{3.2^d-4}$&$a_{d,242} = x_1^{3}x_2x_3^{2^{d+1}-2}x_4^{3.2^d-4}x_5^{2^{d+1}-1}$\cr  $a_{d,243} = x_1^{3}x_2x_3^{2^{d+1}-2}x_4^{3.2^d-3}x_5^{2^{d+1}-2}$&$a_{d,244} = x_1^{3}x_2x_3^{2^{d+1}-2}x_4^{3.2^d-1}x_5^{2^{d+1}-4}$\cr  $a_{d,245} = x_1^{3}x_2x_3^{2^{d+1}-1}x_4^{2^{d+2}-4}x_5^{2^d-2}$&$a_{d,246} = x_1^{3}x_2x_3^{2^{d+1}-1}x_4^{2^{d+2}-2}x_5^{2^d-4}$\cr  $a_{d,247} = x_1^{3}x_2x_3^{2^{d+1}-1}x_4^{2^d-4}x_5^{2^{d+2}-2}$&$a_{d,248} = x_1^{3}x_2x_3^{2^{d+1}-1}x_4^{2^d-2}x_5^{2^{d+2}-4}$\cr  $a_{d,249} = x_1^{3}x_2x_3^{2^{d+1}-1}x_4^{2^{d+1}-4}x_5^{3.2^d-2}$&$a_{d,250} = x_1^{3}x_2x_3^{2^{d+1}-1}x_4^{2^{d+1}-2}x_5^{3.2^d-4}$\cr  $a_{d,251} = x_1^{3}x_2x_3^{2^{d+1}-1}x_4^{3.2^d-4}x_5^{2^{d+1}-2}$&$a_{d,252} = x_1^{3}x_2x_3^{2^{d+1}-1}x_4^{3.2^d-2}x_5^{2^{d+1}-4}$\cr  $a_{d,253} = x_1^{3}x_2^{3}x_3^{2^{d+2}-4}x_4^{2^d-3}x_5^{2^{d+1}-2}$&$a_{d,254} = x_1^{3}x_2^{3}x_3^{2^{d+2}-4}x_4^{2^{d+1}-3}x_5^{2^d-2}$\cr  $a_{d,255} = x_1^{3}x_2^{3}x_3^{2^{d+2}-3}x_4^{2^d-4}x_5^{2^{d+1}-2}$&$a_{d,256} = x_1^{3}x_2^{3}x_3^{2^{d+2}-3}x_4^{2^d-2}x_5^{2^{d+1}-4}$\cr  $a_{d,257} = x_1^{3}x_2^{3}x_3^{2^{d+2}-3}x_4^{2^{d+1}-4}x_5^{2^d-2}$&$a_{d,258} = x_1^{3}x_2^{3}x_3^{2^{d+2}-3}x_4^{2^{d+1}-2}x_5^{2^d-4}$\cr  $a_{d,259} = x_1^{3}x_2^{3}x_3^{2^d-4}x_4^{2^{d+2}-3}x_5^{2^{d+1}-2}$&$a_{d,260} = x_1^{3}x_2^{3}x_3^{2^d-4}x_4^{2^{d+1}-3}x_5^{2^{d+2}-2}$\cr  $a_{d,261} = x_1^{3}x_2^{3}x_3^{2^d-3}x_4^{2^{d+2}-4}x_5^{2^{d+1}-2}$&$a_{d,262} = x_1^{3}x_2^{3}x_3^{2^d-3}x_4^{2^{d+2}-2}x_5^{2^{d+1}-4}$\cr  $a_{d,263} = x_1^{3}x_2^{3}x_3^{2^d-3}x_4^{2^{d+1}-4}x_5^{2^{d+2}-2}$&$a_{d,264} = x_1^{3}x_2^{3}x_3^{2^d-3}x_4^{2^{d+1}-2}x_5^{2^{d+2}-4}$\cr  $a_{d,265} = x_1^{3}x_2^{3}x_3^{2^{d+1}-4}x_4^{2^{d+2}-3}x_5^{2^d-2}$&$a_{d,266} = x_1^{3}x_2^{3}x_3^{2^{d+1}-4}x_4^{2^d-3}x_5^{2^{d+2}-2}$\cr  $a_{d,267} = x_1^{3}x_2^{3}x_3^{2^{d+1}-4}x_4^{2^{d+1}-3}x_5^{3.2^d-2}$&$a_{d,268} = x_1^{3}x_2^{3}x_3^{2^{d+1}-4}x_4^{3.2^d-3}x_5^{2^{d+1}-2}$\cr  $a_{d,269} = x_1^{3}x_2^{3}x_3^{2^{d+1}-3}x_4^{2^{d+2}-4}x_5^{2^d-2}$&$a_{d,270} = x_1^{3}x_2^{3}x_3^{2^{d+1}-3}x_4^{2^{d+2}-2}x_5^{2^d-4}$\cr  $a_{d,271} = x_1^{3}x_2^{3}x_3^{2^{d+1}-3}x_4^{2^d-4}x_5^{2^{d+2}-2}$&$a_{d,272} = x_1^{3}x_2^{3}x_3^{2^{d+1}-3}x_4^{2^d-2}x_5^{2^{d+2}-4}$\cr  $a_{d,273} = x_1^{3}x_2^{3}x_3^{2^{d+1}-3}x_4^{2^{d+1}-4}x_5^{3.2^d-2}$&$a_{d,274} = x_1^{3}x_2^{3}x_3^{2^{d+1}-3}x_4^{2^{d+1}-2}x_5^{3.2^d-4}$\cr  $a_{d,275} = x_1^{3}x_2^{3}x_3^{2^{d+1}-3}x_4^{3.2^d-4}x_5^{2^{d+1}-2}$&$a_{d,276} = x_1^{3}x_2^{3}x_3^{2^{d+1}-3}x_4^{3.2^d-2}x_5^{2^{d+1}-4}$\cr  $a_{d,277} = x_1^{3}x_2^{4}x_3^{2^{d+2}-5}x_4^{2^d-3}x_5^{2^{d+1}-2}$&$a_{d,278} = x_1^{3}x_2^{4}x_3^{2^{d+2}-5}x_4^{2^{d+1}-3}x_5^{2^d-2}$\cr  $a_{d,279} = x_1^{3}x_2^{4}x_3^{2^d-5}x_4^{2^{d+2}-3}x_5^{2^{d+1}-2}$&$a_{d,280} = x_1^{3}x_2^{4}x_3^{2^d-5}x_4^{2^{d+1}-3}x_5^{2^{d+2}-2}$\cr  $a_{d,281} = x_1^{3}x_2^{4}x_3^{2^{d+1}-5}x_4^{2^{d+2}-3}x_5^{2^d-2}$&$a_{d,282} = x_1^{3}x_2^{4}x_3^{2^{d+1}-5}x_4^{2^d-3}x_5^{2^{d+2}-2}$\cr  $a_{d,283} = x_1^{3}x_2^{4}x_3^{2^{d+1}-5}x_4^{2^{d+1}-3}x_5^{3.2^d-2}$&$a_{d,284} = x_1^{3}x_2^{4}x_3^{2^{d+1}-5}x_4^{3.2^d-3}x_5^{2^{d+1}-2}$\cr  $a_{d,285} = x_1^{3}x_2^{5}x_3^{2^{d+2}-6}x_4^{2^d-4}x_5^{2^{d+1}-1}$&$a_{d,286} = x_1^{3}x_2^{5}x_3^{2^{d+2}-6}x_4^{2^d-3}x_5^{2^{d+1}-2}$\cr  $a_{d,287} = x_1^{3}x_2^{5}x_3^{2^{d+2}-6}x_4^{2^d-1}x_5^{2^{d+1}-4}$&$a_{d,288} = x_1^{3}x_2^{5}x_3^{2^{d+2}-6}x_4^{2^{d+1}-4}x_5^{2^d-1}$\cr  $a_{d,289} = x_1^{3}x_2^{5}x_3^{2^{d+2}-6}x_4^{2^{d+1}-3}x_5^{2^d-2}$&$a_{d,290} = x_1^{3}x_2^{5}x_3^{2^{d+2}-6}x_4^{2^{d+1}-1}x_5^{2^d-4}$\cr  $a_{d,291} = x_1^{3}x_2^{5}x_3^{2^{d+2}-5}x_4^{2^d-4}x_5^{2^{d+1}-2}$&$a_{d,292} = x_1^{3}x_2^{5}x_3^{2^{d+2}-5}x_4^{2^d-2}x_5^{2^{d+1}-4}$\cr  $a_{d,293} = x_1^{3}x_2^{5}x_3^{2^{d+2}-5}x_4^{2^{d+1}-4}x_5^{2^d-2}$&$a_{d,294} = x_1^{3}x_2^{5}x_3^{2^{d+2}-5}x_4^{2^{d+1}-2}x_5^{2^d-4}$\cr  $a_{d,295} = x_1^{3}x_2^{5}x_3^{2^d-6}x_4^{2^{d+2}-4}x_5^{2^{d+1}-1}$&$a_{d,296} = x_1^{3}x_2^{5}x_3^{2^d-6}x_4^{2^{d+2}-3}x_5^{2^{d+1}-2}$\cr  $a_{d,297} = x_1^{3}x_2^{5}x_3^{2^d-6}x_4^{2^{d+1}-3}x_5^{2^{d+2}-2}$&$a_{d,298} = x_1^{3}x_2^{5}x_3^{2^d-6}x_4^{2^{d+1}-1}x_5^{2^{d+2}-4}$\cr  $a_{d,299} = x_1^{3}x_2^{5}x_3^{2^d-5}x_4^{2^{d+2}-4}x_5^{2^{d+1}-2}$&$a_{d,300} = x_1^{3}x_2^{5}x_3^{2^d-5}x_4^{2^{d+2}-2}x_5^{2^{d+1}-4}$\cr $a_{d,301} = x_1^{3}x_2^{5}x_3^{2^d-5}x_4^{2^{d+1}-4}x_5^{2^{d+2}-2}$&$a_{d,302} = x_1^{3}x_2^{5}x_3^{2^d-5}x_4^{2^{d+1}-2}x_5^{2^{d+2}-4}$\cr  $a_{d,303} = x_1^{3}x_2^{5}x_3^{2^d-1}x_4^{2^{d+2}-6}x_5^{2^{d+1}-4}$&$a_{d,304} = x_1^{3}x_2^{5}x_3^{2^d-1}x_4^{2^{d+1}-6}x_5^{2^{d+2}-4}$\cr  
\end{tabular}}
\centerline{\begin{tabular}{lll} 
$a_{d,305} = x_1^{3}x_2^{5}x_3^{2^{d+1}-6}x_4^{2^{d+2}-4}x_5^{2^d-1}$&$a_{d,306} = x_1^{3}x_2^{5}x_3^{2^{d+1}-6}x_4^{2^{d+2}-3}x_5^{2^d-2}$\cr  $a_{d,307} = x_1^{3}x_2^{5}x_3^{2^{d+1}-6}x_4^{2^d-3}x_5^{2^{d+2}-2}$&$a_{d,308} = x_1^{3}x_2^{5}x_3^{2^{d+1}-6}x_4^{2^d-1}x_5^{2^{d+2}-4}$\cr  $a_{d,309} = x_1^{3}x_2^{5}x_3^{2^{d+1}-6}x_4^{2^{d+1}-4}x_5^{3.2^d-1}$&$a_{d,310} = x_1^{3}x_2^{5}x_3^{2^{d+1}-6}x_4^{2^{d+1}-3}x_5^{3.2^d-2}$\cr  $a_{d,311} = x_1^{3}x_2^{5}x_3^{2^{d+1}-6}x_4^{2^{d+1}-1}x_5^{3.2^d-4}$&$a_{d,312} = x_1^{3}x_2^{5}x_3^{2^{d+1}-6}x_4^{3.2^d-4}x_5^{2^{d+1}-1}$\cr  $a_{d,313} = x_1^{3}x_2^{5}x_3^{2^{d+1}-6}x_4^{3.2^d-3}x_5^{2^{d+1}-2}$&$a_{d,314} = x_1^{3}x_2^{5}x_3^{2^{d+1}-6}x_4^{3.2^d-1}x_5^{2^{d+1}-4}$\cr  $a_{d,315} = x_1^{3}x_2^{5}x_3^{2^{d+1}-5}x_4^{2^{d+2}-4}x_5^{2^d-2}$&$a_{d,316} = x_1^{3}x_2^{5}x_3^{2^{d+1}-5}x_4^{2^{d+2}-2}x_5^{2^d-4}$\cr  $a_{d,317} = x_1^{3}x_2^{5}x_3^{2^{d+1}-5}x_4^{2^d-4}x_5^{2^{d+2}-2}$&$a_{d,318} = x_1^{3}x_2^{5}x_3^{2^{d+1}-5}x_4^{2^d-2}x_5^{2^{d+2}-4}$\cr  $a_{d,319} = x_1^{3}x_2^{5}x_3^{2^{d+1}-5}x_4^{2^{d+1}-4}x_5^{3.2^d-2}$&$a_{d,320} = x_1^{3}x_2^{5}x_3^{2^{d+1}-5}x_4^{2^{d+1}-2}x_5^{3.2^d-4}$\cr  $a_{d,321} = x_1^{3}x_2^{5}x_3^{2^{d+1}-5}x_4^{3.2^d-4}x_5^{2^{d+1}-2}$&$a_{d,322} = x_1^{3}x_2^{5}x_3^{2^{d+1}-5}x_4^{3.2^d-2}x_5^{2^{d+1}-4}$\cr  $a_{d,323} = x_1^{3}x_2^{5}x_3^{2^{d+1}-1}x_4^{2^{d+2}-6}x_5^{2^d-4}$&$a_{d,324} = x_1^{3}x_2^{5}x_3^{2^{d+1}-1}x_4^{2^d-6}x_5^{2^{d+2}-4}$\cr  $a_{d,325} = x_1^{3}x_2^{5}x_3^{2^{d+1}-1}x_4^{2^{d+1}-6}x_5^{3.2^d-4}$&$a_{d,326} = x_1^{3}x_2^{5}x_3^{2^{d+1}-1}x_4^{3.2^d-6}x_5^{2^{d+1}-4}$\cr  $a_{d,327} = x_1^{3}x_2^{7}x_3^{2^{d+2}-7}x_4^{2^d-4}x_5^{2^{d+1}-2}$&$a_{d,328} = x_1^{3}x_2^{7}x_3^{2^{d+2}-7}x_4^{2^d-2}x_5^{2^{d+1}-4}$\cr  $a_{d,329} = x_1^{3}x_2^{7}x_3^{2^{d+2}-7}x_4^{2^{d+1}-4}x_5^{2^d-2}$&$a_{d,330} = x_1^{3}x_2^{7}x_3^{2^{d+2}-7}x_4^{2^{d+1}-2}x_5^{2^d-4}$\cr  $a_{d,331} = x_1^{3}x_2^{7}x_3^{2^{d+2}-3}x_4^{2^d-6}x_5^{2^{d+1}-4}$&$a_{d,332} = x_1^{3}x_2^{7}x_3^{2^{d+2}-3}x_4^{2^{d+1}-6}x_5^{2^d-4}$\cr  $a_{d,333} = x_1^{3}x_2^{7}x_3^{2^d-7}x_4^{2^{d+2}-4}x_5^{2^{d+1}-2}$&$a_{d,334} = x_1^{3}x_2^{7}x_3^{2^d-7}x_4^{2^{d+2}-2}x_5^{2^{d+1}-4}$\cr  $a_{d,335} = x_1^{3}x_2^{7}x_3^{2^d-7}x_4^{2^{d+1}-4}x_5^{2^{d+2}-2}$&$a_{d,336} = x_1^{3}x_2^{7}x_3^{2^d-7}x_4^{2^{d+1}-2}x_5^{2^{d+2}-4}$\cr  $a_{d,337} = x_1^{3}x_2^{7}x_3^{2^d-3}x_4^{2^{d+2}-6}x_5^{2^{d+1}-4}$&$a_{d,338} = x_1^{3}x_2^{7}x_3^{2^d-3}x_4^{2^{d+1}-6}x_5^{2^{d+2}-4}$\cr  $a_{d,339} = x_1^{3}x_2^{7}x_3^{2^{d+1}-7}x_4^{2^{d+2}-4}x_5^{2^d-2}$&$a_{d,340} = x_1^{3}x_2^{7}x_3^{2^{d+1}-7}x_4^{2^{d+2}-2}x_5^{2^d-4}$\cr  $a_{d,341} = x_1^{3}x_2^{7}x_3^{2^{d+1}-7}x_4^{2^d-4}x_5^{2^{d+2}-2}$&$a_{d,342} = x_1^{3}x_2^{7}x_3^{2^{d+1}-7}x_4^{2^d-2}x_5^{2^{d+2}-4}$\cr  $a_{d,343} = x_1^{3}x_2^{7}x_3^{2^{d+1}-7}x_4^{2^{d+1}-4}x_5^{3.2^d-2}$&$a_{d,344} = x_1^{3}x_2^{7}x_3^{2^{d+1}-7}x_4^{2^{d+1}-2}x_5^{3.2^d-4}$\cr  $a_{d,345} = x_1^{3}x_2^{7}x_3^{2^{d+1}-7}x_4^{3.2^d-4}x_5^{2^{d+1}-2}$&$a_{d,346} = x_1^{3}x_2^{7}x_3^{2^{d+1}-7}x_4^{3.2^d-2}x_5^{2^{d+1}-4}$\cr  $a_{d,347} = x_1^{3}x_2^{7}x_3^{2^{d+1}-3}x_4^{2^{d+2}-6}x_5^{2^d-4}$&$a_{d,348} = x_1^{3}x_2^{7}x_3^{2^{d+1}-3}x_4^{2^d-6}x_5^{2^{d+2}-4}$\cr  $a_{d,349} = x_1^{3}x_2^{7}x_3^{2^{d+1}-3}x_4^{2^{d+1}-6}x_5^{3.2^d-4}$&$a_{d,350} = x_1^{3}x_2^{7}x_3^{2^{d+1}-3}x_4^{3.2^d-6}x_5^{2^{d+1}-4}$\cr  $a_{d,351} = x_1^{3}x_2^{2^{d+2}-3}x_3x_4^{2^d-2}x_5^{2^{d+1}-2}$&$a_{d,352} = x_1^{3}x_2^{2^{d+2}-3}x_3x_4^{2^{d+1}-2}x_5^{2^d-2}$\cr  $a_{d,353} = x_1^{3}x_2^{2^{d+2}-3}x_3^{2}x_4^{2^d-4}x_5^{2^{d+1}-1}$&$a_{d,354} = x_1^{3}x_2^{2^{d+2}-3}x_3^{2}x_4^{2^d-3}x_5^{2^{d+1}-2}$\cr  $a_{d,355} = x_1^{3}x_2^{2^{d+2}-3}x_3^{2}x_4^{2^d-1}x_5^{2^{d+1}-4}$&$a_{d,356} = x_1^{3}x_2^{2^{d+2}-3}x_3^{2}x_4^{2^{d+1}-4}x_5^{2^d-1}$\cr  $a_{d,357} = x_1^{3}x_2^{2^{d+2}-3}x_3^{2}x_4^{2^{d+1}-3}x_5^{2^d-2}$&$a_{d,358} = x_1^{3}x_2^{2^{d+2}-3}x_3^{2}x_4^{2^{d+1}-1}x_5^{2^d-4}$\cr  $a_{d,359} = x_1^{3}x_2^{2^{d+2}-3}x_3^{3}x_4^{2^d-4}x_5^{2^{d+1}-2}$&$a_{d,360} = x_1^{3}x_2^{2^{d+2}-3}x_3^{3}x_4^{2^d-2}x_5^{2^{d+1}-4}$\cr  $a_{d,361} = x_1^{3}x_2^{2^{d+2}-3}x_3^{3}x_4^{2^{d+1}-4}x_5^{2^d-2}$&$a_{d,362} = x_1^{3}x_2^{2^{d+2}-3}x_3^{3}x_4^{2^{d+1}-2}x_5^{2^d-4}$\cr  $a_{d,363} = x_1^{3}x_2^{2^{d+2}-3}x_3^{2^d-2}x_4x_5^{2^{d+1}-2}$&$a_{d,364} = x_1^{3}x_2^{2^{d+2}-3}x_3^{2^d-1}x_4^{2}x_5^{2^{d+1}-4}$\cr  $a_{d,365} = x_1^{3}x_2^{2^{d+2}-3}x_3^{2^{d+1}-2}x_4x_5^{2^d-2}$&$a_{d,366} = x_1^{3}x_2^{2^{d+2}-3}x_3^{2^{d+1}-1}x_4^{2}x_5^{2^d-4}$\cr  $a_{d,367} = x_1^{3}x_2^{2^d-3}x_3x_4^{2^{d+2}-2}x_5^{2^{d+1}-2}$&$a_{d,368} = x_1^{3}x_2^{2^d-3}x_3x_4^{2^{d+1}-2}x_5^{2^{d+2}-2}$\cr  $a_{d,369} = x_1^{3}x_2^{2^d-3}x_3^{2}x_4^{2^{d+2}-4}x_5^{2^{d+1}-1}$&$a_{d,370} = x_1^{3}x_2^{2^d-3}x_3^{2}x_4^{2^{d+2}-3}x_5^{2^{d+1}-2}$\cr  $a_{d,371} = x_1^{3}x_2^{2^d-3}x_3^{2}x_4^{2^{d+1}-3}x_5^{2^{d+2}-2}$&$a_{d,372} = x_1^{3}x_2^{2^d-3}x_3^{2}x_4^{2^{d+1}-1}x_5^{2^{d+2}-4}$\cr  $a_{d,373} = x_1^{3}x_2^{2^d-3}x_3^{3}x_4^{2^{d+2}-4}x_5^{2^{d+1}-2}$&$a_{d,374} = x_1^{3}x_2^{2^d-3}x_3^{3}x_4^{2^{d+2}-2}x_5^{2^{d+1}-4}$\cr  $a_{d,375} = x_1^{3}x_2^{2^d-3}x_3^{3}x_4^{2^{d+1}-4}x_5^{2^{d+2}-2}$&$a_{d,376} = x_1^{3}x_2^{2^d-3}x_3^{3}x_4^{2^{d+1}-2}x_5^{2^{d+2}-4}$\cr  $a_{d,377} = x_1^{3}x_2^{2^d-3}x_3^{2^{d+2}-2}x_4x_5^{2^{d+1}-2}$&$a_{d,378} = x_1^{3}x_2^{2^d-3}x_3^{2^{d+1}-2}x_4x_5^{2^{d+2}-2}$\cr  $a_{d,379} = x_1^{3}x_2^{2^d-3}x_3^{2^{d+1}-1}x_4^{2}x_5^{2^{d+2}-4}$&$a_{d,380} = x_1^{3}x_2^{2^d-1}x_3x_4^{2^{d+2}-4}x_5^{2^{d+1}-2}$\cr  $a_{d,381} = x_1^{3}x_2^{2^d-1}x_3x_4^{2^{d+2}-2}x_5^{2^{d+1}-4}$&$a_{d,382} = x_1^{3}x_2^{2^d-1}x_3x_4^{2^{d+1}-4}x_5^{2^{d+2}-2}$\cr  $a_{d,383} = x_1^{3}x_2^{2^d-1}x_3x_4^{2^{d+1}-2}x_5^{2^{d+2}-4}$&$a_{d,384} = x_1^{3}x_2^{2^d-1}x_3^{5}x_4^{2^{d+2}-6}x_5^{2^{d+1}-4}$\cr  
\end{tabular}}
\centerline{\begin{tabular}{lll} 
$a_{d,385} = x_1^{3}x_2^{2^d-1}x_3^{5}x_4^{2^{d+1}-6}x_5^{2^{d+2}-4}$&$a_{d,386} = x_1^{3}x_2^{2^d-1}x_3^{2^{d+2}-3}x_4^{2}x_5^{2^{d+1}-4}$\cr  $a_{d,387} = x_1^{3}x_2^{2^d-1}x_3^{2^{d+1}-3}x_4^{2}x_5^{2^{d+2}-4}$&$a_{d,388} = x_1^{3}x_2^{2^{d+1}-3}x_3x_4^{2^{d+2}-2}x_5^{2^d-2}$\cr  $a_{d,389} = x_1^{3}x_2^{2^{d+1}-3}x_3x_4^{2^d-2}x_5^{2^{d+2}-2}$&$a_{d,390} = x_1^{3}x_2^{2^{d+1}-3}x_3x_4^{2^{d+1}-2}x_5^{3.2^d-2}$\cr  $a_{d,391} = x_1^{3}x_2^{2^{d+1}-3}x_3x_4^{3.2^d-2}x_5^{2^{d+1}-2}$&$a_{d,392} = x_1^{3}x_2^{2^{d+1}-3}x_3^{2}x_4^{2^{d+2}-4}x_5^{2^d-1}$\cr  $a_{d,393} = x_1^{3}x_2^{2^{d+1}-3}x_3^{2}x_4^{2^{d+2}-3}x_5^{2^d-2}$&$a_{d,394} = x_1^{3}x_2^{2^{d+1}-3}x_3^{2}x_4^{2^d-3}x_5^{2^{d+2}-2}$\cr  $a_{d,395} = x_1^{3}x_2^{2^{d+1}-3}x_3^{2}x_4^{2^d-1}x_5^{2^{d+2}-4}$&$a_{d,396} = x_1^{3}x_2^{2^{d+1}-3}x_3^{2}x_4^{2^{d+1}-4}x_5^{3.2^d-1}$\cr  $a_{d,397} = x_1^{3}x_2^{2^{d+1}-3}x_3^{2}x_4^{2^{d+1}-3}x_5^{3.2^d-2}$&$a_{d,398} = x_1^{3}x_2^{2^{d+1}-3}x_3^{2}x_4^{2^{d+1}-1}x_5^{3.2^d-4}$\cr  $a_{d,399} = x_1^{3}x_2^{2^{d+1}-3}x_3^{2}x_4^{3.2^d-4}x_5^{2^{d+1}-1}$&$a_{d,400} = x_1^{3}x_2^{2^{d+1}-3}x_3^{2}x_4^{3.2^d-3}x_5^{2^{d+1}-2}$\cr  $a_{d,401} = x_1^{3}x_2^{2^{d+1}-3}x_3^{2}x_4^{3.2^d-1}x_5^{2^{d+1}-4}$&$a_{d,402} = x_1^{3}x_2^{2^{d+1}-3}x_3^{3}x_4^{2^{d+2}-4}x_5^{2^d-2}$\cr  $a_{d,403} = x_1^{3}x_2^{2^{d+1}-3}x_3^{3}x_4^{2^{d+2}-2}x_5^{2^d-4}$&$a_{d,404} = x_1^{3}x_2^{2^{d+1}-3}x_3^{3}x_4^{2^d-4}x_5^{2^{d+2}-2}$\cr  $a_{d,405} = x_1^{3}x_2^{2^{d+1}-3}x_3^{3}x_4^{2^d-2}x_5^{2^{d+2}-4}$&$a_{d,406} = x_1^{3}x_2^{2^{d+1}-3}x_3^{3}x_4^{2^{d+1}-4}x_5^{3.2^d-2}$\cr  $a_{d,407} = x_1^{3}x_2^{2^{d+1}-3}x_3^{3}x_4^{2^{d+1}-2}x_5^{3.2^d-4}$&$a_{d,408} = x_1^{3}x_2^{2^{d+1}-3}x_3^{3}x_4^{3.2^d-4}x_5^{2^{d+1}-2}$\cr  $a_{d,409} = x_1^{3}x_2^{2^{d+1}-3}x_3^{3}x_4^{3.2^d-2}x_5^{2^{d+1}-4}$&$a_{d,410} = x_1^{3}x_2^{2^{d+1}-3}x_3^{2^{d+2}-2}x_4x_5^{2^d-2}$\cr  $a_{d,411} = x_1^{3}x_2^{2^{d+1}-3}x_3^{2^d-2}x_4x_5^{2^{d+2}-2}$&$a_{d,412} = x_1^{3}x_2^{2^{d+1}-3}x_3^{2^d-1}x_4^{2}x_5^{2^{d+2}-4}$\cr  $a_{d,413} = x_1^{3}x_2^{2^{d+1}-3}x_3^{2^{d+1}-2}x_4x_5^{3.2^d-2}$&$a_{d,414} = x_1^{3}x_2^{2^{d+1}-3}x_3^{2^{d+1}-1}x_4^{2}x_5^{3.2^d-4}$\cr  $a_{d,415} = x_1^{3}x_2^{2^{d+1}-3}x_3^{3.2^d-2}x_4x_5^{2^{d+1}-2}$&$a_{d,416} = x_1^{3}x_2^{2^{d+1}-3}x_3^{3.2^d-1}x_4^{2}x_5^{2^{d+1}-4}$\cr  $a_{d,417} = x_1^{3}x_2^{2^{d+1}-1}x_3x_4^{2^{d+2}-4}x_5^{2^d-2}$&$a_{d,418} = x_1^{3}x_2^{2^{d+1}-1}x_3x_4^{2^{d+2}-2}x_5^{2^d-4}$\cr  $a_{d,419} = x_1^{3}x_2^{2^{d+1}-1}x_3x_4^{2^d-4}x_5^{2^{d+2}-2}$&$a_{d,420} = x_1^{3}x_2^{2^{d+1}-1}x_3x_4^{2^d-2}x_5^{2^{d+2}-4}$\cr  $a_{d,421} = x_1^{3}x_2^{2^{d+1}-1}x_3x_4^{2^{d+1}-4}x_5^{3.2^d-2}$&$a_{d,422} = x_1^{3}x_2^{2^{d+1}-1}x_3x_4^{2^{d+1}-2}x_5^{3.2^d-4}$\cr  $a_{d,423} = x_1^{3}x_2^{2^{d+1}-1}x_3x_4^{3.2^d-4}x_5^{2^{d+1}-2}$&$a_{d,424} = x_1^{3}x_2^{2^{d+1}-1}x_3x_4^{3.2^d-2}x_5^{2^{d+1}-4}$\cr  $a_{d,425} = x_1^{3}x_2^{2^{d+1}-1}x_3^{5}x_4^{2^{d+2}-6}x_5^{2^d-4}$&$a_{d,426} = x_1^{3}x_2^{2^{d+1}-1}x_3^{5}x_4^{2^d-6}x_5^{2^{d+2}-4}$\cr  $a_{d,427} = x_1^{3}x_2^{2^{d+1}-1}x_3^{5}x_4^{2^{d+1}-6}x_5^{3.2^d-4}$&$a_{d,428} = x_1^{3}x_2^{2^{d+1}-1}x_3^{5}x_4^{3.2^d-6}x_5^{2^{d+1}-4}$\cr  $a_{d,429} = x_1^{3}x_2^{2^{d+1}-1}x_3^{2^{d+2}-3}x_4^{2}x_5^{2^d-4}$&$a_{d,430} = x_1^{3}x_2^{2^{d+1}-1}x_3^{2^d-3}x_4^{2}x_5^{2^{d+2}-4}$\cr  $a_{d,431} = x_1^{3}x_2^{2^{d+1}-1}x_3^{2^{d+1}-3}x_4^{2}x_5^{3.2^d-4}$&$a_{d,432} = x_1^{3}x_2^{2^{d+1}-1}x_3^{3.2^d-3}x_4^{2}x_5^{2^{d+1}-4}$\cr  $a_{d,433} = x_1^{7}x_2x_3^{2^{d+2}-6}x_4^{2^d-3}x_5^{2^{d+1}-2}$&$a_{d,434} = x_1^{7}x_2x_3^{2^{d+2}-6}x_4^{2^{d+1}-3}x_5^{2^d-2}$\cr  $a_{d,435} = x_1^{7}x_2x_3^{2^{d+2}-5}x_4^{2^d-4}x_5^{2^{d+1}-2}$&$a_{d,436} = x_1^{7}x_2x_3^{2^{d+2}-5}x_4^{2^d-2}x_5^{2^{d+1}-4}$\cr  $a_{d,437} = x_1^{7}x_2x_3^{2^{d+2}-5}x_4^{2^{d+1}-4}x_5^{2^d-2}$&$a_{d,438} = x_1^{7}x_2x_3^{2^{d+2}-5}x_4^{2^{d+1}-2}x_5^{2^d-4}$\cr  $a_{d,439} = x_1^{7}x_2x_3^{2^d-6}x_4^{2^{d+2}-3}x_5^{2^{d+1}-2}$&$a_{d,440} = x_1^{7}x_2x_3^{2^d-6}x_4^{2^{d+1}-3}x_5^{2^{d+2}-2}$\cr  $a_{d,441} = x_1^{7}x_2x_3^{2^d-5}x_4^{2^{d+2}-4}x_5^{2^{d+1}-2}$&$a_{d,442} = x_1^{7}x_2x_3^{2^d-5}x_4^{2^{d+2}-2}x_5^{2^{d+1}-4}$\cr  $a_{d,443} = x_1^{7}x_2x_3^{2^d-5}x_4^{2^{d+1}-4}x_5^{2^{d+2}-2}$&$a_{d,444} = x_1^{7}x_2x_3^{2^d-5}x_4^{2^{d+1}-2}x_5^{2^{d+2}-4}$\cr  $a_{d,445} = x_1^{7}x_2x_3^{2^{d+1}-6}x_4^{2^{d+2}-3}x_5^{2^d-2}$&$a_{d,446} = x_1^{7}x_2x_3^{2^{d+1}-6}x_4^{2^d-3}x_5^{2^{d+2}-2}$\cr  $a_{d,447} = x_1^{7}x_2x_3^{2^{d+1}-6}x_4^{2^{d+1}-3}x_5^{3.2^d-2}$&$a_{d,448} = x_1^{7}x_2x_3^{2^{d+1}-6}x_4^{3.2^d-3}x_5^{2^{d+1}-2}$\cr  $a_{d,449} = x_1^{7}x_2x_3^{2^{d+1}-5}x_4^{2^{d+2}-4}x_5^{2^d-2}$&$a_{d,450} = x_1^{7}x_2x_3^{2^{d+1}-5}x_4^{2^{d+2}-2}x_5^{2^d-4}$\cr  $a_{d,451} = x_1^{7}x_2x_3^{2^{d+1}-5}x_4^{2^d-4}x_5^{2^{d+2}-2}$&$a_{d,452} = x_1^{7}x_2x_3^{2^{d+1}-5}x_4^{2^d-2}x_5^{2^{d+2}-4}$\cr  $a_{d,453} = x_1^{7}x_2x_3^{2^{d+1}-5}x_4^{2^{d+1}-4}x_5^{3.2^d-2}$&$a_{d,454} = x_1^{7}x_2x_3^{2^{d+1}-5}x_4^{2^{d+1}-2}x_5^{3.2^d-4}$\cr  $a_{d,455} = x_1^{7}x_2x_3^{2^{d+1}-5}x_4^{3.2^d-4}x_5^{2^{d+1}-2}$&$a_{d,456} = x_1^{7}x_2x_3^{2^{d+1}-5}x_4^{3.2^d-2}x_5^{2^{d+1}-4}$\cr  $a_{d,457} = x_1^{7}x_2^{3}x_3^{2^{d+2}-7}x_4^{2^d-4}x_5^{2^{d+1}-2}$&$a_{d,458} = x_1^{7}x_2^{3}x_3^{2^{d+2}-7}x_4^{2^d-2}x_5^{2^{d+1}-4}$\cr  $a_{d,459} = x_1^{7}x_2^{3}x_3^{2^{d+2}-7}x_4^{2^{d+1}-4}x_5^{2^d-2}$&$a_{d,460} = x_1^{7}x_2^{3}x_3^{2^{d+2}-7}x_4^{2^{d+1}-2}x_5^{2^d-4}$\cr  $a_{d,461} = x_1^{7}x_2^{3}x_3^{2^{d+2}-3}x_4^{2^d-6}x_5^{2^{d+1}-4}$&$a_{d,462} = x_1^{7}x_2^{3}x_3^{2^{d+2}-3}x_4^{2^{d+1}-6}x_5^{2^d-4}$\cr  $a_{d,463} = x_1^{7}x_2^{3}x_3^{2^d-7}x_4^{2^{d+2}-4}x_5^{2^{d+1}-2}$&$a_{d,464} = x_1^{7}x_2^{3}x_3^{2^d-7}x_4^{2^{d+2}-2}x_5^{2^{d+1}-4}$\cr  
\end{tabular}}
\centerline{\begin{tabular}{lll} 
$a_{d,465} = x_1^{7}x_2^{3}x_3^{2^d-7}x_4^{2^{d+1}-4}x_5^{2^{d+2}-2}$&$a_{d,466} = x_1^{7}x_2^{3}x_3^{2^d-7}x_4^{2^{d+1}-2}x_5^{2^{d+2}-4}$\cr  $a_{d,467} = x_1^{7}x_2^{3}x_3^{2^d-3}x_4^{2^{d+2}-6}x_5^{2^{d+1}-4}$&$a_{d,468} = x_1^{7}x_2^{3}x_3^{2^d-3}x_4^{2^{d+1}-6}x_5^{2^{d+2}-4}$\cr  $a_{d,469} = x_1^{7}x_2^{3}x_3^{2^{d+1}-7}x_4^{2^{d+2}-4}x_5^{2^d-2}$&$a_{d,470} = x_1^{7}x_2^{3}x_3^{2^{d+1}-7}x_4^{2^{d+2}-2}x_5^{2^d-4}$\cr  $a_{d,471} = x_1^{7}x_2^{3}x_3^{2^{d+1}-7}x_4^{2^d-4}x_5^{2^{d+2}-2}$&$a_{d,472} = x_1^{7}x_2^{3}x_3^{2^{d+1}-7}x_4^{2^d-2}x_5^{2^{d+2}-4}$\cr  $a_{d,473} = x_1^{7}x_2^{3}x_3^{2^{d+1}-7}x_4^{2^{d+1}-4}x_5^{3.2^d-2}$&$a_{d,474} = x_1^{7}x_2^{3}x_3^{2^{d+1}-7}x_4^{2^{d+1}-2}x_5^{3.2^d-4}$\cr  $a_{d,475} = x_1^{7}x_2^{3}x_3^{2^{d+1}-7}x_4^{3.2^d-4}x_5^{2^{d+1}-2}$&$a_{d,476} = x_1^{7}x_2^{3}x_3^{2^{d+1}-7}x_4^{3.2^d-2}x_5^{2^{d+1}-4}$\cr  $a_{d,477} = x_1^{7}x_2^{3}x_3^{2^{d+1}-3}x_4^{2^{d+2}-6}x_5^{2^d-4}$&$a_{d,478} = x_1^{7}x_2^{3}x_3^{2^{d+1}-3}x_4^{2^d-6}x_5^{2^{d+2}-4}$\cr  $a_{d,479} = x_1^{7}x_2^{3}x_3^{2^{d+1}-3}x_4^{2^{d+1}-6}x_5^{3.2^d-4}$&$a_{d,480} = x_1^{7}x_2^{3}x_3^{2^{d+1}-3}x_4^{3.2^d-6}x_5^{2^{d+1}-4}$\cr  $a_{d,481} = x_1^{7}x_2^{11}x_3^{2^{d+2}-11}x_4^{2^d-6}x_5^{2^{d+1}-4}$&$a_{d,482} = x_1^{7}x_2^{11}x_3^{2^{d+2}-11}x_4^{2^{d+1}-6}x_5^{2^d-4}$\cr  $a_{d,483} = x_1^{7}x_2^{11}x_3^{2^{d+1}-11}x_4^{2^{d+2}-6}x_5^{2^d-4}$&$a_{d,484} = x_1^{7}x_2^{11}x_3^{2^{d+1}-11}x_4^{2^d-6}x_5^{2^{d+2}-4}$\cr  $a_{d,485} = x_1^{7}x_2^{11}x_3^{2^{d+1}-11}x_4^{2^{d+1}-6}x_5^{3.2^d-4}$&$a_{d,486} = x_1^{7}x_2^{11}x_3^{2^{d+1}-11}x_4^{3.2^d-6}x_5^{2^{d+1}-4}$\cr  $a_{d,487} = x_1^{7}x_2^{2^{d+2}-5}x_3x_4^{2^d-4}x_5^{2^{d+1}-2}$&$a_{d,488} = x_1^{7}x_2^{2^{d+2}-5}x_3x_4^{2^d-2}x_5^{2^{d+1}-4}$\cr  $a_{d,489} = x_1^{7}x_2^{2^{d+2}-5}x_3x_4^{2^{d+1}-4}x_5^{2^d-2}$&$a_{d,490} = x_1^{7}x_2^{2^{d+2}-5}x_3x_4^{2^{d+1}-2}x_5^{2^d-4}$\cr  $a_{d,491} = x_1^{7}x_2^{2^{d+2}-5}x_3^{5}x_4^{2^d-6}x_5^{2^{d+1}-4}$&$a_{d,492} = x_1^{7}x_2^{2^{d+2}-5}x_3^{5}x_4^{2^{d+1}-6}x_5^{2^d-4}$\cr  $a_{d,493} = x_1^{7}x_2^{2^{d+2}-5}x_3^{2^d-3}x_4^{2}x_5^{2^{d+1}-4}$&$a_{d,494} = x_1^{7}x_2^{2^{d+2}-5}x_3^{2^{d+1}-3}x_4^{2}x_5^{2^d-4}$\cr  $a_{d,495} = x_1^{7}x_2^{2^d-5}x_3x_4^{2^{d+2}-4}x_5^{2^{d+1}-2}$&$a_{d,496} = x_1^{7}x_2^{2^d-5}x_3x_4^{2^{d+2}-2}x_5^{2^{d+1}-4}$\cr  $a_{d,497} = x_1^{7}x_2^{2^d-5}x_3x_4^{2^{d+1}-4}x_5^{2^{d+2}-2}$&$a_{d,498} = x_1^{7}x_2^{2^d-5}x_3x_4^{2^{d+1}-2}x_5^{2^{d+2}-4}$\cr  $a_{d,499} = x_1^{7}x_2^{2^d-5}x_3^{5}x_4^{2^{d+2}-6}x_5^{2^{d+1}-4}$&$a_{d,500} = x_1^{7}x_2^{2^d-5}x_3^{5}x_4^{2^{d+1}-6}x_5^{2^{d+2}-4}$\cr  $a_{d,501} = x_1^{7}x_2^{2^d-5}x_3^{2^{d+2}-3}x_4^{2}x_5^{2^{d+1}-4}$&$a_{d,502} = x_1^{7}x_2^{2^d-5}x_3^{2^{d+1}-3}x_4^{2}x_5^{2^{d+2}-4}$\cr  $a_{d,503} = x_1^{7}x_2^{2^{d+1}-5}x_3x_4^{2^{d+2}-4}x_5^{2^d-2}$&$a_{d,504} = x_1^{7}x_2^{2^{d+1}-5}x_3x_4^{2^{d+2}-2}x_5^{2^d-4}$\cr  $a_{d,505} = x_1^{7}x_2^{2^{d+1}-5}x_3x_4^{2^d-4}x_5^{2^{d+2}-2}$&$a_{d,506} = x_1^{7}x_2^{2^{d+1}-5}x_3x_4^{2^d-2}x_5^{2^{d+2}-4}$\cr  $a_{d,507} = x_1^{7}x_2^{2^{d+1}-5}x_3x_4^{2^{d+1}-4}x_5^{3.2^d-2}$&$a_{d,508} = x_1^{7}x_2^{2^{d+1}-5}x_3x_4^{2^{d+1}-2}x_5^{3.2^d-4}$\cr  $a_{d,509} = x_1^{7}x_2^{2^{d+1}-5}x_3x_4^{3.2^d-4}x_5^{2^{d+1}-2}$&$a_{d,510} = x_1^{7}x_2^{2^{d+1}-5}x_3x_4^{3.2^d-2}x_5^{2^{d+1}-4}$\cr  $a_{d,511} = x_1^{7}x_2^{2^{d+1}-5}x_3^{5}x_4^{2^{d+2}-6}x_5^{2^d-4}$&$a_{d,512} = x_1^{7}x_2^{2^{d+1}-5}x_3^{5}x_4^{2^d-6}x_5^{2^{d+2}-4}$\cr  $a_{d,513} = x_1^{7}x_2^{2^{d+1}-5}x_3^{5}x_4^{2^{d+1}-6}x_5^{3.2^d-4}$&$a_{d,514} = x_1^{7}x_2^{2^{d+1}-5}x_3^{5}x_4^{3.2^d-6}x_5^{2^{d+1}-4}$\cr  $a_{d,515} = x_1^{7}x_2^{2^{d+1}-5}x_3^{2^{d+2}-3}x_4^{2}x_5^{2^d-4}$&$a_{d,516} = x_1^{7}x_2^{2^{d+1}-5}x_3^{2^d-3}x_4^{2}x_5^{2^{d+2}-4}$\cr  $a_{d,517} = x_1^{7}x_2^{2^{d+1}-5}x_3^{2^{d+1}-3}x_4^{2}x_5^{3.2^d-4}$&$a_{d,518} = x_1^{7}x_2^{2^{d+1}-5}x_3^{3.2^d-3}x_4^{2}x_5^{2^{d+1}-4}$\cr  $a_{d,519} = x_1^{2^d-1}x_2x_3x_4^{2^{d+2}-2}x_5^{2^{d+1}-2}$&$a_{d,520} = x_1^{2^d-1}x_2x_3x_4^{2^{d+1}-2}x_5^{2^{d+2}-2}$\cr  $a_{d,521} = x_1^{2^d-1}x_2x_3^{2}x_4^{2^{d+2}-4}x_5^{2^{d+1}-1}$&$a_{d,522} = x_1^{2^d-1}x_2x_3^{2}x_4^{2^{d+2}-3}x_5^{2^{d+1}-2}$\cr  $a_{d,523} = x_1^{2^d-1}x_2x_3^{2}x_4^{2^{d+1}-3}x_5^{2^{d+2}-2}$&$a_{d,524} = x_1^{2^d-1}x_2x_3^{2}x_4^{2^{d+1}-1}x_5^{2^{d+2}-4}$\cr  $a_{d,525} = x_1^{2^d-1}x_2x_3^{3}x_4^{2^{d+2}-4}x_5^{2^{d+1}-2}$&$a_{d,526} = x_1^{2^d-1}x_2x_3^{3}x_4^{2^{d+2}-2}x_5^{2^{d+1}-4}$\cr  $a_{d,527} = x_1^{2^d-1}x_2x_3^{3}x_4^{2^{d+1}-4}x_5^{2^{d+2}-2}$&$a_{d,528} = x_1^{2^d-1}x_2x_3^{3}x_4^{2^{d+1}-2}x_5^{2^{d+2}-4}$\cr  $a_{d,529} = x_1^{2^d-1}x_2x_3^{2^{d+2}-2}x_4x_5^{2^{d+1}-2}$&$a_{d,530} = x_1^{2^d-1}x_2x_3^{2^{d+1}-2}x_4x_5^{2^{d+2}-2}$\cr  $a_{d,531} = x_1^{2^d-1}x_2x_3^{2^{d+1}-1}x_4^{2}x_5^{2^{d+2}-4}$&$a_{d,532} = x_1^{2^d-1}x_2^{3}x_3x_4^{2^{d+2}-4}x_5^{2^{d+1}-2}$\cr  $a_{d,533} = x_1^{2^d-1}x_2^{3}x_3x_4^{2^{d+2}-2}x_5^{2^{d+1}-4}$&$a_{d,534} = x_1^{2^d-1}x_2^{3}x_3x_4^{2^{d+1}-4}x_5^{2^{d+2}-2}$\cr  $a_{d,535} = x_1^{2^d-1}x_2^{3}x_3x_4^{2^{d+1}-2}x_5^{2^{d+2}-4}$&$a_{d,536} = x_1^{2^d-1}x_2^{3}x_3^{5}x_4^{2^{d+2}-6}x_5^{2^{d+1}-4}$\cr  $a_{d,537} = x_1^{2^d-1}x_2^{3}x_3^{5}x_4^{2^{d+1}-6}x_5^{2^{d+2}-4}$&$a_{d,538} = x_1^{2^d-1}x_2^{3}x_3^{2^{d+2}-3}x_4^{2}x_5^{2^{d+1}-4}$\cr  $a_{d,539} = x_1^{2^d-1}x_2^{3}x_3^{2^{d+1}-3}x_4^{2}x_5^{2^{d+2}-4}$&$a_{d,540} = x_1^{2^d-1}x_2^{2^{d+1}-1}x_3x_4^{2}x_5^{2^{d+2}-4}$\cr  $a_{d,541} = x_1^{2^{d+1}-1}x_2x_3x_4^{2^{d+2}-2}x_5^{2^d-2}$&$a_{d,542} = x_1^{2^{d+1}-1}x_2x_3x_4^{2^d-2}x_5^{2^{d+2}-2}$\cr  $a_{d,543} = x_1^{2^{d+1}-1}x_2x_3x_4^{2^{d+1}-2}x_5^{3.2^d-2}$&$a_{d,544} = x_1^{2^{d+1}-1}x_2x_3x_4^{3.2^d-2}x_5^{2^{d+1}-2}$\cr  
\end{tabular}}
\centerline{\begin{tabular}{lll} 
$a_{d,545} = x_1^{2^{d+1}-1}x_2x_3^{2}x_4^{2^{d+2}-4}x_5^{2^d-1}$&$a_{d,546} = x_1^{2^{d+1}-1}x_2x_3^{2}x_4^{2^{d+2}-3}x_5^{2^d-2}$\cr  $a_{d,547} = x_1^{2^{d+1}-1}x_2x_3^{2}x_4^{2^d-3}x_5^{2^{d+2}-2}$&$a_{d,548} = x_1^{2^{d+1}-1}x_2x_3^{2}x_4^{2^d-1}x_5^{2^{d+2}-4}$\cr  $a_{d,549} = x_1^{2^{d+1}-1}x_2x_3^{2}x_4^{2^{d+1}-4}x_5^{3.2^d-1}$&$a_{d,550} = x_1^{2^{d+1}-1}x_2x_3^{2}x_4^{2^{d+1}-3}x_5^{3.2^d-2}$\cr  $a_{d,551} = x_1^{2^{d+1}-1}x_2x_3^{2}x_4^{2^{d+1}-1}x_5^{3.2^d-4}$&$a_{d,552} = x_1^{2^{d+1}-1}x_2x_3^{2}x_4^{3.2^d-4}x_5^{2^{d+1}-1}$\cr  $a_{d,553} = x_1^{2^{d+1}-1}x_2x_3^{2}x_4^{3.2^d-3}x_5^{2^{d+1}-2}$&$a_{d,554} = x_1^{2^{d+1}-1}x_2x_3^{2}x_4^{3.2^d-1}x_5^{2^{d+1}-4}$\cr  $a_{d,555} = x_1^{2^{d+1}-1}x_2x_3^{3}x_4^{2^{d+2}-4}x_5^{2^d-2}$&$a_{d,556} = x_1^{2^{d+1}-1}x_2x_3^{3}x_4^{2^{d+2}-2}x_5^{2^d-4}$\cr  $a_{d,557} = x_1^{2^{d+1}-1}x_2x_3^{3}x_4^{2^d-4}x_5^{2^{d+2}-2}$&$a_{d,558} = x_1^{2^{d+1}-1}x_2x_3^{3}x_4^{2^d-2}x_5^{2^{d+2}-4}$\cr  $a_{d,559} = x_1^{2^{d+1}-1}x_2x_3^{3}x_4^{2^{d+1}-4}x_5^{3.2^d-2}$&$a_{d,560} = x_1^{2^{d+1}-1}x_2x_3^{3}x_4^{2^{d+1}-2}x_5^{3.2^d-4}$\cr  $a_{d,561} = x_1^{2^{d+1}-1}x_2x_3^{3}x_4^{3.2^d-4}x_5^{2^{d+1}-2}$&$a_{d,562} = x_1^{2^{d+1}-1}x_2x_3^{3}x_4^{3.2^d-2}x_5^{2^{d+1}-4}$\cr  $a_{d,563} = x_1^{2^{d+1}-1}x_2x_3^{2^{d+2}-2}x_4x_5^{2^d-2}$&$a_{d,564} = x_1^{2^{d+1}-1}x_2x_3^{2^d-2}x_4x_5^{2^{d+2}-2}$\cr  $a_{d,565} = x_1^{2^{d+1}-1}x_2x_3^{2^d-1}x_4^{2}x_5^{2^{d+2}-4}$&$a_{d,566} = x_1^{2^{d+1}-1}x_2x_3^{2^{d+1}-2}x_4x_5^{3.2^d-2}$\cr  $a_{d,567} = x_1^{2^{d+1}-1}x_2x_3^{2^{d+1}-1}x_4^{2}x_5^{3.2^d-4}$&$a_{d,568} = x_1^{2^{d+1}-1}x_2x_3^{3.2^d-2}x_4x_5^{2^{d+1}-2}$\cr  $a_{d,569} = x_1^{2^{d+1}-1}x_2x_3^{3.2^d-1}x_4^{2}x_5^{2^{d+1}-4}$&$a_{d,570} = x_1^{2^{d+1}-1}x_2^{3}x_3x_4^{2^{d+2}-4}x_5^{2^d-2}$\cr  $a_{d,571} = x_1^{2^{d+1}-1}x_2^{3}x_3x_4^{2^{d+2}-2}x_5^{2^d-4}$&$a_{d,572} = x_1^{2^{d+1}-1}x_2^{3}x_3x_4^{2^d-4}x_5^{2^{d+2}-2}$\cr  $a_{d,573} = x_1^{2^{d+1}-1}x_2^{3}x_3x_4^{2^d-2}x_5^{2^{d+2}-4}$&$a_{d,574} = x_1^{2^{d+1}-1}x_2^{3}x_3x_4^{2^{d+1}-4}x_5^{3.2^d-2}$\cr  $a_{d,575} = x_1^{2^{d+1}-1}x_2^{3}x_3x_4^{2^{d+1}-2}x_5^{3.2^d-4}$&$a_{d,576} = x_1^{2^{d+1}-1}x_2^{3}x_3x_4^{3.2^d-4}x_5^{2^{d+1}-2}$\cr  $a_{d,577} = x_1^{2^{d+1}-1}x_2^{3}x_3x_4^{3.2^d-2}x_5^{2^{d+1}-4}$&$a_{d,578} = x_1^{2^{d+1}-1}x_2^{3}x_3^{5}x_4^{2^{d+2}-6}x_5^{2^d-4}$\cr  $a_{d,579} = x_1^{2^{d+1}-1}x_2^{3}x_3^{5}x_4^{2^d-6}x_5^{2^{d+2}-4}$&$a_{d,580} = x_1^{2^{d+1}-1}x_2^{3}x_3^{5}x_4^{2^{d+1}-6}x_5^{3.2^d-4}$\cr  $a_{d,581} = x_1^{2^{d+1}-1}x_2^{3}x_3^{5}x_4^{3.2^d-6}x_5^{2^{d+1}-4}$&$a_{d,582} = x_1^{2^{d+1}-1}x_2^{3}x_3^{2^{d+2}-3}x_4^{2}x_5^{2^d-4}$\cr  $a_{d,583} = x_1^{2^{d+1}-1}x_2^{3}x_3^{2^d-3}x_4^{2}x_5^{2^{d+2}-4}$&$a_{d,584} = x_1^{2^{d+1}-1}x_2^{3}x_3^{2^{d+1}-3}x_4^{2}x_5^{3.2^d-4}$\cr  $a_{d,585} = x_1^{2^{d+1}-1}x_2^{3}x_3^{3.2^d-3}x_4^{2}x_5^{2^{d+1}-4}$&$a_{d,586} = x_1^{2^{d+1}-1}x_2^{2^d-1}x_3x_4^{2}x_5^{2^{d+2}-4}$\cr  $a_{d,587} = x_1^{2^{d+1}-1}x_2^{2^{d+1}-1}x_3x_4^{2}x_5^{3.2^d-4}$&$a_{d,588} = x_1^{2^{d+1}-1}x_2^{3.2^d-1}x_3x_4^{2}x_5^{2^{d+1}-4}$\cr     
\end{tabular}}

\medskip
For $d = 4$,\ $a_{4,589} =  x_1^{7}x_2^{11}x_3^{13}x_4^{18}x_5^{60}$,\ $a_{4,590} =  x_1^{7}x_2^{11}x_3^{13}x_4^{50}x_5^{28}$.

\medskip
For $d \geqslant 5$, 
$$a_{d,589} = x_1^{7}x_2^{11}x_3^{2^d-11}x_4^{2^{d+1}-6}x_5^{2^{d+2}-4}, \quad a_{d,590} = x_1^{7}x_2^{11}x_3^{2^d-11}x_4^{2^{d+2}-6}x_5^{2^{d+1}-4}.$$

\medskip
Thus, we obtain $|B_5((3)|^{d}|(2)|(1))| = 520 + 130 + 590 = 1240$.

\medskip

\medskip
\noindent {\bf Acknowledgments} 

\medskip
This work belongs to the project grant No: T2025-126 funded by Ho Chi Minh City University of Technology and Engineering (HCM-UTE), Vietnam.

\medskip
\noindent {\bf Conflict of Interest} 

\medskip
The authors declare no conflict of interest.

\medskip
\noindent {\bf Data Availability Statement} 

\medskip
The data that support the findings of this study are available from the corresponding author upon reasonable request.

{}

\end{document}